\documentclass[a4paper,11pt]{article}
\usepackage[
hmarginratio={1:1},
vmarginratio={1:1},
textwidth=16.5cm,
textheight=21.66cm,
heightrounded
]{geometry}

\usepackage[utf8]{inputenc}
\usepackage{amsfonts, amstext, amsmath, amsthm, amssymb}
\usepackage[sc]{mathpazo}
\usepackage{url}
\usepackage{enumitem}
\usepackage{xcolor}
\usepackage{booktabs,graphicx,array,colortbl}
\usepackage{tikz}
\usetikzlibrary{arrows.meta,bending,positioning,calc,backgrounds,fit,
  decorations.pathreplacing,decorations.markings,shapes.misc}

\definecolor{diagblue}{HTML}{245C75}
\definecolor{diagteal}{HTML}{286F67}
\definecolor{diagamber}{HTML}{995B19}
\definecolor{diaggray}{HTML}{535B63}
\definecolor{diagplum}{HTML}{6B4A7A}
\tikzset{
  manuscript diagram/.style={font=\small,>=Latex,semithick,
    every node/.style={align=flush center}},
  dbox/.style={draw=diagblue,fill=diagblue!5,rounded corners=2pt,
    inner xsep=7pt,inner ysep=5pt,minimum height=8mm},
  dresult/.style={dbox,draw=diagteal,fill=diagteal!8},
  dopen/.style={dbox,draw=diagamber,fill=diagamber!7,dashed},
  darr/.style={-{Latex[length=2mm]},draw=diagblue},
  dtangent/.style args={#1/#2}{postaction={decorate},
    decoration={markings,mark=at position #1 with
      {\arrow{Latex[length=#2]}}}},
  dthin/.style={draw=diaggray,thin},
  dnote/.style={font=\footnotesize,text=diaggray},
  dtitle/.style={font=\small\bfseries,text=diagblue},
  dpanel/.style={font=\small\bfseries,text=diaggray},
  dband/.style={rounded corners=5pt,draw=#1!35,fill=#1!5,thin},
  dband/.default=diagblue,
  dbandlabel/.style={font=\footnotesize\itshape,text=#1},
  dbandlabel/.default=diaggray,
  dtile/.style={draw=#1,fill=#1!13,rounded corners=1.5pt,minimum height=6.6mm,
    minimum width=11mm,inner xsep=3pt,inner ysep=2pt},
  dtile/.default=diagblue,
  dsurf/.style={draw=diagblue,fill=diagblue!9,line join=round},
  ddot/.style={circle,fill=#1,draw=white,line width=0.5pt,inner sep=0pt,
    minimum size=4.6pt},
  ddot/.default=diagblue,
  dsaddle/.style={cross out,draw=diaggray,thick,inner sep=0pt,minimum size=4.2pt},
  ddotarr/.style={-{Latex[length=2mm]},draw=diagamber,densely dotted,thick}
}

\newcommand{\dTipStep}[4]{%
  \pgfmathsetmacro{\dTipM}{#3-(#4)*\dTipD/2}%
  \pgfmathsetmacro{\dTipD}{2*asin(min(1,\dTipL/(2*sqrt(((#1)*sin(\dTipM))^2
    +((#2)*cos(\dTipM))^2))))}}
\newcommand{\dellipsetip}[8]{%
  \pgfmathsetmacro{\dTipL}{(#8)/1cm}%
  \pgfmathsetmacro{\dTipD}{0}%
  \def\dTipFour{\dTipStep{#3}{#4}{#5}{#6}\dTipStep{#3}{#4}{#5}{#6}%
    \dTipStep{#3}{#4}{#5}{#6}\dTipStep{#3}{#4}{#5}{#6}}%
  \dTipFour\dTipFour
  \pgfmathsetmacro{\dTipM}{#5-(#6)*\dTipD/2}%
  \begin{scope}[shift={({#1+(#3)*cos(#5)},{#2+(#4)*sin(#5)})},
    rotate={atan2((#6)*(#4)*cos(\dTipM),-(#6)*(#3)*sin(\dTipM))},color=#7]
    \pgfarrowdraw{Latex[length=#8]}%
  \end{scope}}

\numberwithin{equation}{section}
\newcommand{\Z}{\mathbb Z}
\newcommand{\ust}{u_{st}}
\newcommand{\ucw}{u_{CW}}
\newcommand{\algst}{\operatorname{alg}_{st}}
\newcommand{\algcw}{\operatorname{alg}_{CW}}
\newcommand{\utop}{u^{\mathrm{top}}_{st}}
\newcommand{\Ncl}[2]{\mathcal N_{#1}(#2)}
\DeclareMathOperator{\wt}{w}
\DeclareMathOperator{\Aut}{Aut}
\DeclareMathOperator{\Ann}{Ann}
\DeclareMathOperator{\fus}{fus}

\theoremstyle{plain}
\newtheorem{theorem}{Theorem}[section]
\newtheorem{proposition}[theorem]{Proposition}
\newtheorem{lemma}[theorem]{Lemma}
\newtheorem{corollary}[theorem]{Corollary}
\newtheorem{conjecture}[theorem]{Conjecture}
\newtheorem{mainthm}{Theorem}

\theoremstyle{definition}
\newtheorem{definition}[theorem]{Definition}
\newtheorem{example}[theorem]{Example}
\newtheorem{remark}[theorem]{Remark}
\newtheorem{question}[theorem]{Question}

\usepackage[pagebackref=true,colorlinks,hypertexnames=false]{hyperref}

\renewcommand*{\backref}[1]{}
\renewcommand*{\backrefalt}[4]{%
	\ifcase #1 %
	\relax%
	\or
	(#2)%
	\else
	(#2)%
	\fi%
}

\definecolor{newblue}{rgb}{0.27, 0.32, 0.86}
\definecolor{newred}{rgb}{0.86, 0.32, 0.27}
\hypersetup{
    pdftitle={Topological stabilization and algebraic unknotting numbers of 2-knots},
    pdfauthor={Micha\l\ Jab\l onowski},
    pdfsubject={Stabilization and Casson--Whitney numbers of 2-knots (B v32)},
    bookmarksnumbered=true,
	colorlinks=true,
	linkcolor=newred,
	citecolor=newblue,
	filecolor=magenta,
	urlcolor=newblue
}

\usepackage{authblk}
\newcommand{\pubdoi}[1]{\url{https://doi.org/#1}}
\newcommand*{\email}[1]{%
	\normalsize\href{mailto:#1}{#1}\par
}

\makeatletter
\newcommand{\subjclass}[2][2020]{%
	\let\@oldtitle\@title%
	\gdef\@title{\@oldtitle\footnotetext{#1 \emph{Mathematics Subject Classification.} #2}}%
}
\makeatother

\title{Topological stabilization and algebraic\\
  unknotting numbers of $2$-knots}
\author{Micha\l \;Jab\l onowski}
\affil{\small Institute of Mathematics, Faculty of Mathematics, Physics and Informatics,\\ University of Gda\'nsk, 80-308 Gda\'nsk, Poland\\ \email{michal.jablonowski@gmail.com}}
\date{20 December 2026}

\begin{document}

\maketitle

\begin{abstract}
We construct two-knots with isomorphic nonzero finite Alexander modules and
equal Ma--Qiu indices but different topological stabilization numbers. In each
knot group, the square of a meridian is central. We distinguish the
stabilization numbers by studying normal generation in the fundamental groups
of cyclic branched covers. For two families of spun knots, we prove the smooth
stabilization number is two. We construct infinitely many fibered classical
knots and their spins with Ma--Qiu index two and Nakanishi index one. For
every two-knot with a finite nontrivial commutator subgroup, we find two
meridians such that either equating them or making them commute yields an
infinite cyclic group. For connected sums with pairwise coprime monodromy
orders, we compute the complement group after attaching a handle along a
product of prescribed chords. A conjecture on normal generation by squares in
free products would imply arbitrarily large gaps between the Casson--Whitney
and smooth stabilization numbers.
\end{abstract}
\par\medskip

\section{Introduction}\label{sec:intro}

\subsection{Setting and known results}
We work in the smooth category unless stated otherwise. A \emph{$2$-knot} is a
smoothly embedded oriented $2$-sphere $F\subset S^4$. Let $\nu(F)$ be an open
tubular neighborhood of the knot. Write $X_F=S^4\setminus\nu(F)$ for the compact
exterior of the knot and put $G(F)=\pi_1(X_F)$. A \emph{positive meridian} is
represented by a positively oriented normal circle joined to the base point by a
path in $X_F$. Positive meridians form a single conjugacy class
\cite[Section~2.3]{JKRS21}. Each normally generates $G(F)$ and maps to the
positive generator of $G(F)_{\rm ab}\cong\Z$. The group $G(F)$ satisfies
Kervaire's necessary conditions. It is finitely presented, has weight one, and
satisfies $H_1(G(F);\Z)\cong\Z$ and $H_2(G(F);\Z)=0$ \cite[Chapter~I,
pp.~227--229]{Kervaire65}.

Fix a positive meridian $t$ and put $H=G(F)'$ and $\varphi(h)=tht^{-1}$, so that
$G(F)=H\rtimes_\varphi\langle t\rangle$. We write $x^w=w^{-1}xw$ and
$[x,y]=xyx^{-1}y^{-1}$. Every positive meridian has the form $t^h$ for some
$h\in H$. Indeed, if $\ell\colon G(F)\to\Z$ is the abelianization with
$\ell(t)=1$, then $t^w=t^h$ for $h=t^{-\ell(w)}w\in H$.

Following Joseph, Klug, Ruppik, and Schwartz \cite{JKRS21}, we compare several
invariants of a $2$-knot $F$. Let $U_k$ denote the standard unknotted surface of
genus $k$, the boundary of a standard genus-$k$ handlebody in $S^3\subset S^4$.
Take the handlebody to be a symmetric thickening of a planar spine. A half-turn
in the two directions normal to the plane of the spine in $\mathbb R^4$ gives an
ambient isotopy that reverses the orientation of $U_k$.

A $1$-handle $B\cong D^1\times D^2$ meets $F$ cleanly in its two attaching disks
$\partial D^1\times D^2$. We obtain $F_B$ by replacing the attaching disks with
the annulus $D^1\times\partial D^2$ and smoothing the corners. The handle is
\emph{coherent} if the orientation of the remaining surface extends over this
annulus.
\begin{itemize}[leftmargin=1.6em]
\item The \emph{stabilization number} $\ust(F)$ is the least $k\ge0$ such that
attaching $k$ pairwise disjoint coherent $1$-handles to $F$ yields a surface
smoothly isotopic to $U_k$ \cite[Definitions~2.1--2.3]{JKRS21}. This number is
finite by \cite[Section~2.1]{JKRS21}. For the locally flat PL case, see
\cite[Theorem~2.3]{HosokawaKawauchi79}.
\item The \emph{Casson--Whitney number} $\ucw(F)$ is the least number of Whitney
moves in a generic regular homotopy from $F$ to $U_0$ \cite[Section~2.2,
Definition~2.6]{JKRS21}. Since $\pi_2(S^4)=0$ and both normal Euler numbers
vanish, the classification recalled there guarantees the existence of such a
homotopy. Each finger move creates a pair of double points, and each Whitney
move removes a pair. Since both endpoints are embeddings, the two types of moves
occur equally often.
\item The \emph{algebraic stabilization number} $\algst(F)$ and the
\emph{algebraic Casson--Whitney number} $\algcw(F)$ are the least numbers of
meridional relations of the forms $x=y$ and $[x,y]=1$, respectively, needed to
make $G(F)$ infinite cyclic \cite[Definitions~2.13 and~2.15]{JKRS21}. Kanenobu
had already studied $\algst$ under the name \emph{weak unknotting number}
\cite{Kan96} (see also \cite[Section~5.1]{JKRS21} and \cite[Remark~4.11]{JP25}).
\item The \emph{Ma--Qiu index} $a(F)$ is the least number of elements of $H$
whose normal closure in $G(F)$ is $H$ \cite[Section~5.1]{JKRS21}. This extends
the classical definition \cite{MaQiu06}. For finitely generated groups with
isomorphic abelianizations, Ito bounds the absolute difference between their
Ma--Qiu indices by the presentation distance, the minimum number of
null-homologous relator replacements \cite[Definition~3 and Corollary~4 of
arXiv v1]{Ito25}.
\item Following the convention of \cite[Section~2]{KadokamiYang10}, we define
the \emph{Nakanishi index} $d_A(F)$ to be the minimum number of generators of
the Alexander module $A(F)=H/H'=G(F)'/G(F)''$ over $\Lambda=\Z[t^{\pm1}]$. The
action of $t$ is induced by $\varphi$. Explicitly, $t\cdot(hH')=\varphi(h)H'$.
For classical knots, Nakanishi originally defined the index in terms of the
minimum size of a square presentation matrix of the Alexander module
\cite[p.~101]{Nakanishi81}.
\item The \emph{meridional rank} $\mu(F)$ is the least number of meridians generating $G(F)$, and the \emph{bridge number} $\beta(F)$ is the least number of local minima of the height function over all Morse positions of $F$ \cite[Section~4.1]{JP25}.
\end{itemize}
In defining the algebraic invariants, we may restrict attention to positive
meridians. Indeed, a relation $x=y$ between meridians of opposite signs makes
the abelianization of the resulting group a quotient of $\Z/2$. An equality
between two negative meridians is equivalent to the corresponding equality
between their inverses. The relation $[x,y]=1$ is unchanged if we invert $x$ or
$y$. All relators between positive meridians lie in $H$, so every such quotient
has abelianization $\Z$.

\begin{figure}[tbp]
\centering
\begin{tikzpicture}[manuscript diagram]
% An irregular blob standing for a (possibly knotted) 2-sphere.
\def\blobpath{plot[smooth cycle,tension=0.8] coordinates {(1,0.05) (0.72,0.74) (0.02,1.04)
  (-0.74,0.72) (-1.04,0.02) (-0.72,-0.78) (0.08,-1.0) (0.8,-0.66)}}
% ================= (a) stabilization =================
\node[dpanel,anchor=base west] at (-0.35,4.85) {(a)};
\node[dtitle,anchor=base west] at (0.2,4.85) {stabilization by coherent $1$-handles};
\begin{scope}[shift={(1.1,2.6)}]
  % tubes first, so that the surface covers their feet
  \fill[diagteal!16] (-0.62,0.82) .. controls (-0.9,2.05) and (0.62,2.12) .. (0.5,0.93)
    -- (0.22,1.0) .. controls (0.3,1.62) and (-0.52,1.62) .. (-0.32,0.97) -- cycle;
  \draw[diagteal,thick] (-0.62,0.82) .. controls (-0.9,2.05) and (0.62,2.12) .. (0.5,0.93);
  \draw[diagteal,thick] (-0.32,0.97) .. controls (-0.52,1.62) and (0.3,1.62) .. (0.22,1.0);
  \fill[diagteal!16] (0.96,0.38) .. controls (2.2,0.55) and (2.1,-0.95) .. (0.84,-0.55)
    -- (0.98,-0.25) .. controls (1.62,-0.45) and (1.68,0.22) .. (1.0,0.14) -- cycle;
  \draw[diagteal,thick] (0.96,0.38) .. controls (2.2,0.55) and (2.1,-0.95) .. (0.84,-0.55);
  \draw[diagteal,thick] (1.0,0.14) .. controls (1.68,0.22) and (1.62,-0.45) .. (0.98,-0.25);
  \draw[dsurf,thick] \blobpath;
  \draw[diagblue,thin,densely dashed] (-1.02,0.02) .. controls (-0.6,0.32) and (0.6,0.36) .. (1.0,0.06);
  \draw[diagblue,thin] (-1.02,0.02) .. controls (-0.6,-0.3) and (0.6,-0.28) .. (1.0,0.06);
  \node[text=diagblue,font=\footnotesize] at (0,-.52) {$F_{B_1\cup B_2}$};
  \node[text=diagteal,font=\footnotesize] at (-0.95,1.62) {$B_1$};
  \node[text=diagteal,font=\footnotesize] at (1.55,-0.98) {$B_2$};
\end{scope}
\draw[darr,thick] (3.6,2.6) -- node[above,font=\footnotesize] {isotopy} (4.95,2.6);
\node[dnote,align=center] at (4.25,2.0) {$\ust$: smooth\\ $\utop$: topological};
% the standard genus-two surface U_2
\begin{scope}[shift={(7.3,2.6)},xscale=0.94]
  \draw[dsurf,thick] plot[smooth cycle,tension=0.72] coordinates {(-1.78,0) (-1.45,0.64)
    (-0.62,0.72) (0,0.52) (0.62,0.72) (1.45,0.64) (1.78,0) (1.45,-0.64) (0.62,-0.72)
    (0,-0.52) (-0.62,-0.72) (-1.45,-0.64)};
  \foreach \c in {-0.85,0.85} {
    \fill[white] (\c-0.37,0.04) .. controls (\c-0.15,-0.2) and (\c+0.15,-0.2) .. (\c+0.37,0.04)
      .. controls (\c+0.15,0.17) and (\c-0.15,0.17) .. cycle;
    \draw[diagblue,thick] (\c-0.45,0.09) .. controls (\c-0.2,-0.22) and (\c+0.2,-0.22) .. (\c+0.45,0.09);
    \draw[diagblue,thick] (\c-0.33,0.0) .. controls (\c-0.15,0.17) and (\c+0.15,0.17) .. (\c+0.33,0.0);
  }
  \node[text=diagblue] at (0,-1.0) {$U_2$};
\end{scope}
\node[dbox,anchor=west,text width=5.95cm,align=flush left,font=\footnotesize] at (9.6,2.75) {%
  Each handle $B_i$ imposes the equality $x_i=y_i$ of the positive meridians at its two feet
  (Lemma~\ref{lem:handles} and Figure~\ref{fig:handle}). If the result is isotopic to $U_k$, then
  $G(F)/\langle\!\langle x_1y_1^{-1},\dots,x_ky_k^{-1}\rangle\!\rangle$ is $\pi_1(S^4\setminus U_k)\cong\Z$,
  so that $\algst(F)\le\utop(F)\le\ust(F)$.};
% ================= (b) finger and Whitney moves =================
\node[dpanel,anchor=base west] at (-0.35,0.75) {(b)};
\node[dtitle,anchor=base west] at (0.2,0.75) {finger moves and Whitney moves};
% F
\begin{scope}[shift={(0.8,-0.9)},scale=0.72]
  \draw[dsurf,thick] \blobpath;
  \node[text=diagblue] at (0,-0.15) {$F$};
\end{scope}
\draw[darr,thick] (1.75,-0.9) -- node[above,font=\footnotesize] {$k$ finger} node[below,font=\footnotesize] {moves} (2.85,-0.9);
% the immersed sphere F': a finger of the surface pushed through the surface
\begin{scope}[shift={(4.6,-0.9)},scale=0.72]
  \def\fingerpath{(0.3,0.9) .. controls (0.55,2.25) and (-2.05,2.15) .. (-1.9,0.8)
    .. controls (-1.82,0.15) and (-1.4,0.0) .. (-1.02,0.0) -- (-0.42,0.0)}
  \fill[diagblue!9] \blobpath;
  % the part of the finger outside F
  \begin{scope}[even odd rule]
    \clip (-3,-2) rectangle (3,3) \blobpath;
    \draw[diagblue,line width=0.36cm,line cap=round] \fingerpath;
    \draw[diagblue!9,line width=0.29cm,line cap=round] \fingerpath;
  \end{scope}
  % the part of the finger inside F, seen through the surface
  \begin{scope}
    \clip \blobpath;
    \draw[diagblue,thick,densely dashed,fill=diagblue!5] (-1.2,0.236) -- (-0.42,0.236)
      arc[start angle=90,end angle=-90,radius=0.236] -- (-1.2,-0.236);
  \end{scope}
  \draw[diagblue,thick] \blobpath;
  \node[ddot=diagamber] at (-1.002,0.236) {};
  \node[ddot=diagamber] at (-1.01,-0.236) {};
  \node[text=diagblue] at (0.25,-0.3) {$F'$};
\end{scope}
\node[font=\footnotesize,text=diagamber,anchor=east] at (3.55,-1.85) {$2k$ double points};
\draw[diagamber,thin] (3.57,-1.75) -- (3.83,-1.07);
% U_0
\begin{scope}[shift={(7.95,-0.9)}]
  \draw[dsurf,thick] (0,0) circle (0.72);
  \draw[diagblue,thin,densely dashed] (-0.72,0) arc[start angle=180,end angle=0,x radius=0.72,y radius=0.2];
  \draw[diagblue,thin] (-0.72,0) arc[start angle=180,end angle=360,x radius=0.72,y radius=0.2];
  \node[text=diagblue] at (0,-0.4) {$U_0$};
\end{scope}
\draw[darr,thick] (7.1,-0.9) -- node[above,font=\footnotesize] {$k$ finger} node[below,font=\footnotesize] {moves} (5.85,-0.9);
\node[dbox,anchor=north,text width=8.1cm,align=flush left,font=\footnotesize] at (4.15,-2.25) {%
  Each finger move imposes a relation $[x_i,y_i]=1$ between positive meridians of the two sheets. Thus\\[2pt]
  \hspace*{1.2em}$G(F)/\langle\!\langle[x_1,y_1],\dots,[x_k,y_k]\rangle\!\rangle\cong\pi_1(S^4\setminus F')$\\[1pt]
  \hspace*{6.2em}$\cong\pi_1(S^4\setminus U_0)/\langle\!\langle\cdots\rangle\!\rangle\cong\Z$,\\[2pt]
  which gives $\algcw(F)\le\ucw(F)$.};
% ---- local model of one finger move
\node[dtitle,anchor=base west] at (10.15,0.75) {local model of one finger move};
\begin{scope}[shift={(12.8,-1.35)}]
  % Whitney disk, partly seen through the translucent sheet A
  \fill[diagamber!22] (-0.9,0.0) -- (-0.865,-0.5)
    .. controls (-0.72,-1.22) and (0.72,-1.22) .. (0.865,-0.5)
    -- (0.9,0.0) -- cycle;
  \fill[diagblue!9,fill opacity=0.82,rounded corners=3pt] (-2.3,-0.5) -- (1.8,-0.5) -- (2.4,0.42) -- (-1.7,0.42) -- cycle;
  \draw[diagblue,thick,rounded corners=3pt] (-2.3,-0.5) -- (1.8,-0.5) -- (2.4,0.42) -- (-1.7,0.42) -- cycle;
  \node[text=diagblue] at (1.95,0.12) {$A$};
  % back half of the meridian y of B
  \draw[diagteal,thick,densely dashed] (-0.90,0.96) arc[start angle=0,end angle=180,x radius=0.24,y radius=0.08];
  % sheet B (a one-dimensional slice of it), pushed through A
  \draw[diagamber,very thick] (-1.62,1.8) .. controls (-1.27,1.25) and (-0.94,0.7) .. (-0.9,0.0);
  \draw[diagamber,very thick] (0.9,0.0) .. controls (0.94,0.7) and (1.27,1.25) .. (1.62,1.8);
  \draw[diagamber,very thick,densely dashed] (-0.9,0.0) -- (-0.865,-0.5);
  \draw[diagamber,very thick,densely dashed] (0.9,0.0) -- (0.865,-0.5);
  \draw[diagamber,very thick] (-0.865,-0.5) .. controls (-0.72,-1.22) and (0.72,-1.22) .. (0.865,-0.5);
  \node[text=diagamber] at (1.85,1.55) {$B$};
  % front half of the meridian y
  \draw[diagteal,thick] (-1.38,0.96) arc[start angle=180,end angle=360,x radius=0.24,y radius=0.08];
  % Tip on the front arc of the meridian.
  \dellipsetip{-1.14}{0.96}{0.24}{0.08}{262}{1}{diagteal}{1.5mm}
  \node[text=diagteal,font=\footnotesize] at (-1.72,1.06) {$y$};
  % boundary arc of W on A
  \draw[diagamber,thick] (-0.9,0.0) -- (0.9,0.0);
  \node[text=diagamber!80!black,font=\footnotesize] at (0,-0.7) {$W$};
  % the double points
  \node[ddot=diagamber,label={[font=\footnotesize,text=diagamber,inner sep=1pt]above right:$p_+$}] at (-0.9,0.0) {};
  \node[ddot=diagamber,label={[font=\footnotesize,text=diagamber,inner sep=1pt]above left:$p_-$}] at (0.9,0.0) {};
  % the meridian x of A near p_+
  \draw[diagteal,thick,densely dashed] (-1.38,-0.05) arc[start angle=0,end angle=-180,x radius=0.09,y radius=0.24];
  \draw[diagteal,thick] (-1.56,-0.05) arc[start angle=180,end angle=0,x radius=0.09,y radius=0.24];
  % tip on the flank of the loop, not at its top, where the radius of
  % curvature (0.3mm) is much smaller than the tip
  \dellipsetip{-1.47}{-0.05}{0.09}{0.24}{22}{-1}{diagteal}{1.2mm}
  \node[text=diagteal,font=\footnotesize] at (-1.78,-0.1) {$x$};
  % Whitney move
  \draw[-{Latex[length=2mm]},diaggray,thick] (0,-1.14) -- (0,-1.5);
  \node[dnote,anchor=north,align=center] at (0,-1.5) {a Whitney move along $W$ removes $p_\pm$;\\ a finger move creates such a pair};
\end{scope}
\end{tikzpicture}
\caption{Meridional relations in two unknotting procedures. (a) Attaching $k$
coherent handles (here $k=2$) unknots the surface. (b) After we reorder the
moves in a regular homotopy, we can reach the same immersion $F'$ up to isotopy
by performing $k$ finger moves from either end. The two panels may use different
values of $k$. Reversing the arrow from $U_0$ gives the Whitney moves, which may
pair the double points differently. The finger moves from $U_0$ impose
commutator relations in $\Z$, so $\pi_1(S^4\setminus F')\cong\Z$. The local
picture shows a canceling pair of double points, sheet $A$, a slice of sheet
$B$, and a Whitney disk $W$. The meridians $x,y$, drawn apart for clarity,
represent the two circle factors of a small linking torus at $p_+$. They commute
when based using the same whisker.}
\label{fig:moves}
\end{figure}
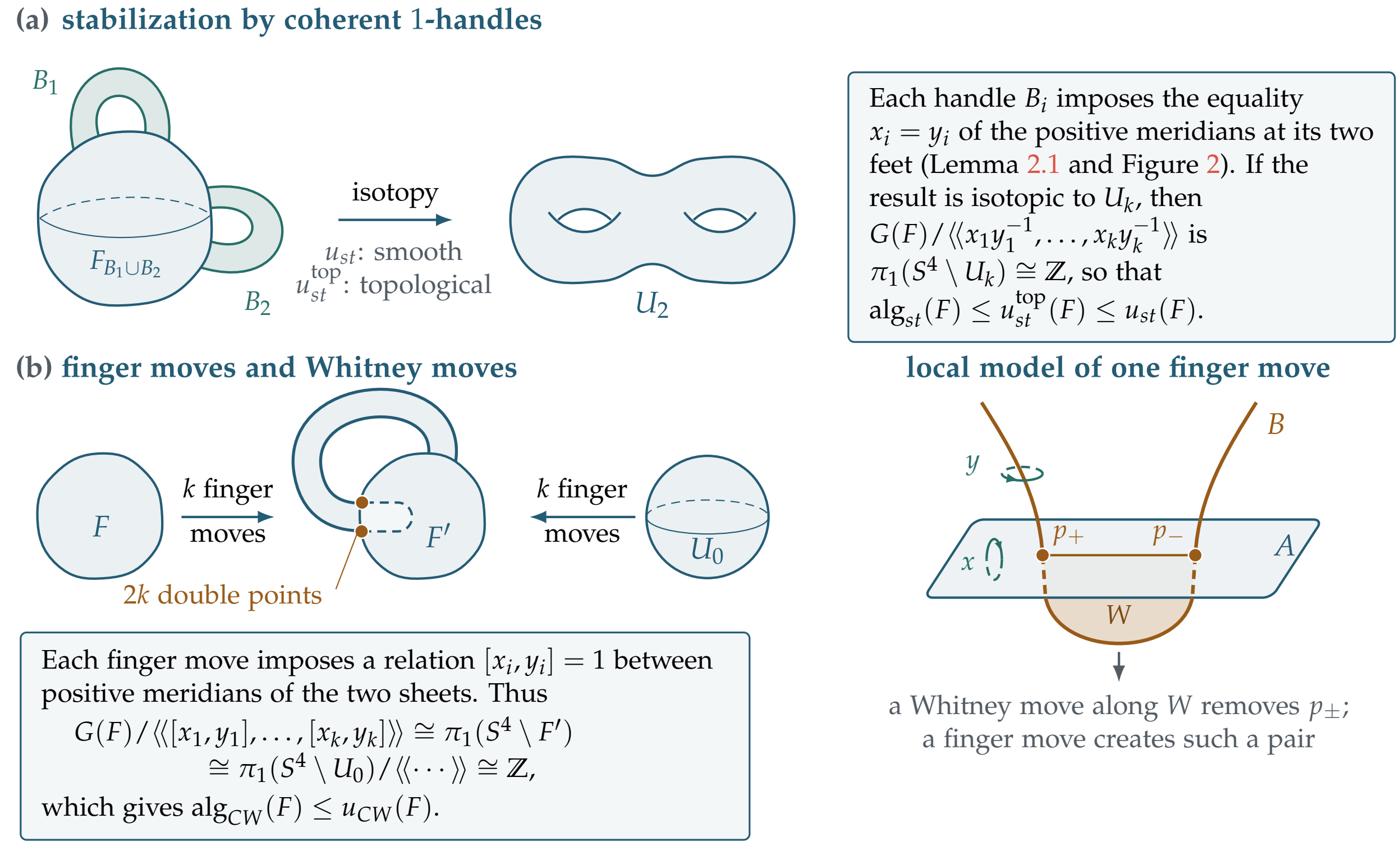

Figure~\ref{fig:moves} illustrates the two geometric operations and the
relations they impose. A coherent $1$-handle identifies two positive meridians,
and a finger move makes two positive meridians commute \cite[Lemmas~2.12
and~2.14]{JKRS21}. These relations yield the inequalities $\algst\le\ust$ and
$\algcw\le\ucw$ below. In computing $\ucw$, we may arrange for all finger moves
to precede all Whitney moves without increasing the number of moves
\cite[Section~2.2, preceding Definition~2.6]{JKRS21}.

By \cite[Propositions~2.16, 5.1 and~5.2]{JKRS21} and \cite[Proposition~4.1 and Remark~4.11]{JP25}, these invariants satisfy
\begin{equation}\label{eq:known}
\begin{gathered}
 d_A\le a\le\algst\le\algcw\le\mu-1\le\beta-1,\\
 \algst\le\ust,\qquad \algcw\le\ucw.
\end{gathered}
\end{equation}
In the locally flat PL category, lower bounds in terms of the Alexander module
go back to Miyazaki \cite[Proposition, p.~77]{Miyazaki86} (see also
\cite[Section~5.1]{JKRS21}). Miller and Powell deduce the rational bound in the
proof of \cite[Proposition~5.1]{MillerPowell19} from the exact sequence of
\cite[Proposition~5.2]{MillerPowell19}. Joseph, Klug, Ruppik, and Schwartz
proved $\ust\le\ucw+1$, constructed examples with $\ust=1<\ucw=2$, and
established $\ucw=1$ for nontrivial twist spins of $2$-bridge knots
\cite[Theorems~1.1, 1.3 and~4.7]{JKRS21}. For the implication
$\ucw=1\Rightarrow\ust=1$, we use Dukes's correction of the proof of
\cite[Theorem~1.2]{JKRS21} given in \cite[Section~2 and Theorem~1]{Dukes26} (see
Remark~\ref{rem:doubly-arc-standard}). Satoh's PL bridge bound
\cite[Theorem~1(ii)]{Satoh04}, in the smooth formulation of \cite[discussion
preceding Theorem~4.7 and Remark~4.9]{JKRS21}, gives $\ust\le1$ for twist spins
of $2$-bridge knots.

For connected closed oriented surfaces $S,S'$ of equal genus in $S^4$, Miller
and Powell define the distance $d_1(S,S')$ to be the least $k$ such that, after
at most $k$ coherent stabilizations of each surface, the resulting oriented
surfaces are related by a smooth ambient isotopy \cite[Definition~2.2 and
Proposition~3.2 of arXiv v3]{MillerPowell19}. The two counts agree because each
stabilization raises the genus by one.

In the definitions of $d_1$ and $\ust$, we can attach all the handles
simultaneously. Their trace $T\subset S^4\times[0,1]$ has codimension two. The
restriction of the height function $f_0$ to $T$ has only interior critical
points of index one. Assigning them a common level in $(0,1)$ is therefore
admissible. By \cite[Definition~4.6, Theorem~4.7 and
Remark~4.8]{BorodzikPowell16}, there is a homotopy through ambient submersions
$f_s$ realizing this assignment at $s=1$. The end values are fixed. Thus the
flow $\Phi_s$ of $-(\partial_s f_s)\nabla f_s/\|\nabla f_s\|^2$ fixes both ends
pointwise and satisfies $f_s\circ\Phi_s=f_0$. Thus all saddles on
$\Phi_1^{-1}(T)$ occur at the same level of the original height function.
Isotopy extension below the critical level transports the disjoint handles in
separate Morse charts to the initial surface.

Every coherent stabilization of $U_0$ is standard, so for any $2$-knot $F$, we
have $d_1(F,U_0)=\ust(F)$ \cite[proof of Theorem~A]{MillerPowell19}. See
Example~\ref{ex:MP-family} and, for related distances, \cite{Singh20}.

Two questions motivate this paper.

\begin{question}\label{q:main}
\begin{enumerate}[label=\textup{(\alph*)},leftmargin=2.2em]
\item Is there a $2$-knot $F$ with $\ust(F)>\algcw(F)$?
\item Is there a $2$-knot $F$ with $\algcw(F)<\ucw(F)$?
\end{enumerate}
\end{question}

Both parts are related to questions posed by Joseph, Klug, Ruppik, and Schwartz
\cite[Section~7, Question~(1)]{JKRS21}, who ask whether $\ust\le\ucw$, whether
$\ust=\algst$, and whether $\ucw=\algcw$. Part~(b) asks for a counterexample to
the last equality. A $2$-knot with $\ust>\ucw$ would answer~(a) affirmatively,
and an affirmative answer to~(a) would show that $\ust\neq\algst$.

\begin{definition}\label{def:weight}
The \emph{weight} $\wt(\Gamma)$ of a group $\Gamma$ is the least cardinality of
a set whose normal closure is $\Gamma$. For $m\ge2$, let $\Sigma_m(F)$ be the
$m$-fold cyclic cover of $S^4$ branched along $F$. The \emph{determinant}
$D(F)=|H_1(\Sigma_2(F);\Z)|$ equals $|A(F)/(t+1)A(F)|$ and is finite and odd by
Lemma~\ref{lem:branched}(d). Equivalently, it is the positive generator of the
Alexander ideal evaluated at $t=-1$ \cite[Definition~5.7 and Proposition~5.8,
p.~19]{JosephAlexander}, \cite[Section~5.2, before Proposition~5.4]{JKRS21}. For
a classical knot $k$, let $\Sigma_m^{\mathrm{cl}}(k)$ be the $m$-fold cyclic
cover of $S^3$ branched along $k$, with $\Sigma_1^{\mathrm{cl}}(k)=S^3$. Write
$\tau^n k$ for its $n$-twist spin and $S(k)=\tau^0 k$ for its spin. For every
$j\in\Z$, we have $D(S(k))=D(\tau^{2j}k)=\det(k)$ \cite[Proposition~5.9,
p.~19]{JosephAlexander}.
\end{definition}

For an odd prime $p$, put $J_p=\tau^2T(2,p)$. For distinct odd primes $p,q$, put
$J_{p,q}=J_p\#J_q$. Artin's spin preserves the meridian-marked classical knot
group \cite{Artin25}. For $n\ne0$, Zeeman's fiber is a punctured
$\Sigma^{\mathrm{cl}}_{|n|}(k)$ \cite[Section~6]{Zeeman65}, so $G(\tau^n
k)'\cong\pi_1\Sigma^{\mathrm{cl}}_{|n|}(k)$. Since $t^{|n|}$ is central,
$\varphi^{|n|}=\mathrm{id}$ \cite[Section~14.4]{Hil02}, \cite[Theorem~4.2 and
following paragraph]{JP25}.

\subsection{A preliminary result on topological stabilization}
Let $\utop(F)$ be the least number of pairwise disjoint smooth coherent
$1$-handles whose attachment to $F$ yields a surface that is
\emph{topologically} isotopic to the standard surface of the same genus
(Definition~\ref{def:utop}). It follows that $\utop\le\ust$.

\begin{proposition}\label{thm:A}
Let $F$ be a $2$-knot and put $g=\algst(F)$. Then
\[
 g\le\utop(F)\le\min\{\ust(F),\max\{g,3\}\},\qquad g\le\algcw(F)\le\ucw(F).
\]
Some genus-$g$ stabilizations have complements with infinite cyclic fundamental
group. We have $\ust(F)>g$ if and only if every such stabilization is smoothly
knotted. If $g\notin\{1,2\}$, all such stabilizations are topologically
unknotted and $\utop(F)=g$. For $g\in\{1,2\}$, the same conclusions follow from
the theorem on surfaces of genus one and two in \cite[Theorem~1.1]{Conway26}.
Even without that result, $\utop(F)=g$ whenever $\ust(F)=g$.
\end{proposition}

The proof in Section~\ref{sec:top} uses the stabilization relation
\cite[Lemma~2.12]{JKRS21} and the topological unknotting theorems for closed
orientable surfaces in $S^4$ with group $\Z$. These are due to Freedman and
Quinn in genus zero \cite[Theorem~11.7A]{FreedmanQuinn90}, Conway and Powell in
genus at least three \cite[Theorem~1.1]{ConwayPowell23}, and Conway in genera
one and two \cite[Theorem~1.1]{Conway26}. Together, these results imply
$\utop\le\ucw$. As observed in \cite[Section~7, Question~(1)]{JKRS21}, a strict
inequality $\ust>\algst$ would yield a smoothly knotted orientable surface with
group $\Z$ (Corollary~\ref{cor:strict}).

If the result claimed in \cite[Theorem~1.1]{OpenAIKnot26} holds, the answer to
both parts of Question~\ref{q:main} is yes. The proposed sphere has group $\Z$,
so $\algst=\algcw=0$. It bounds no smooth $3$-ball. If either smooth invariant
vanished, the sphere would be isotopic to $U_0$. This argument gives no example
with $\algcw>0$.

\subsection{Main results}
\begin{mainthm}\label{thm:B}
Let $F$ be a $2$-knot whose commutator subgroup $G(F)'$ is finite and nontrivial.
\begin{enumerate}[label=\textup{(\roman*)},leftmargin=2.2em]
\item $\algst(F)=\algcw(F)=1$. More precisely, there exists $h\in G(F)'$ such
that imposing either $t=h^{-1}th$ or $[t,h^{-1}th]=1$ on $G(F)$ gives an
infinite cyclic group.
\item If $G(F)'$ is also solvable, then $d_A(F)=1$.
\end{enumerate}
\end{mainthm}

By Hillman's classification \cite[Theorem~15.12]{Hil02}, $G(F)'\cong B\times
C_n$ with $B\in\{1,Q_8,T_k^*,I^*\}$ and $\gcd(n,2|B|)=1$, so part~(ii) applies
exactly when $B\neq I^*$. For $B=I^*$, the Nakanishi index is zero if $n=1$ and
one otherwise (Corollary~\ref{cor:finite-nakanishi}). For instance,
$d_A(\tau^5T(2,3))=0$ (Example~\ref{ex:tau5}). The meridional rank of these
$2$-knots is $2$ or $3$, and Proposition~\ref{prop:rank-finite} determines it
from the meridional automorphism.

\begin{mainthm}\label{thm:C}
Let $r\ge2$. For $1\le i\le r$, let $\psi_i\in\Aut(H_i)$ be an automorphism of a group $H_i$, and suppose that these automorphisms have finite, pairwise coprime orders $m_1,\dots,m_r$. Put $H=H_1*\cdots*H_r$ and $\psi=\psi_1*\cdots*\psi_r$. For $u_i\in H_i$, let $w=u_1u_2\cdots u_r$ and
\[
 N_i=\Ncl{\psi_i}{\psi_i(u_i)u_i^{-1}}\trianglelefteq H_i,\qquad
 N=\Ncl{\psi}{\psi(w)w^{-1}}\trianglelefteq H,
\]
where $\Ncl{\psi}{S}$ denotes the smallest normal subgroup that contains $S$ and
is invariant under both $\psi$ and $\psi^{-1}$ (Section~\ref{sec:prelim}). Since
$\psi$ has finite order, $\psi(N)\subseteq N$ already implies $\psi(N)=N$. The
natural map induces a $\psi$-equivariant isomorphism
\[
 H/N\cong (H_1/N_1)*\cdots*(H_r/N_r).
\]
Suppose that an isomorphism $H\rtimes_\psi\langle t\rangle\cong G(F)$ sends $t$
to a positive meridian of a $2$-knot $F$. This isomorphism identifies $H$ with
$G(F)'$ because the projection to $\Z$ is the normalized abelianization. Let
$B_w$ be a coherent $1$-handle with chord $w$ as in Section~\ref{sec:prelim}.
Then $\pi_1(S^4\setminus
F_{B_w})\cong\bigl((H_1/N_1)*\cdots*(H_r/N_r)\bigr)\rtimes_{\bar\psi}\Z$, with
the action induced by $\psi$. This group is infinite cyclic if and only if
$N_i=H_i$ for every $i$.
\end{mainthm}

For a $2$-knot $F$, the \emph{monodromy order} is the order of $\varphi$ in
$\Aut(G(F)')$. This order may be infinite. If it is finite, it is the least
$n\ge1$ for which $t^n$ is central in $G(F)$.

\begin{corollary}\label{thm:D}
Let $F_1,F_2$ be $2$-knots whose monodromy orders are finite and
coprime. Identify chosen positive meridians with $t$ in
$G(F_1\#F_2)=G(F_1)*_{\langle t\rangle}G(F_2)$, so that
$G(F_1\#F_2)'=G(F_1)'*G(F_2)'$ as in Section~\ref{sec:sums}. Then
\[
 \iota(F_1\#F_2)=\max\{\iota(F_1),\iota(F_2)\}\qquad
 \text{for }\iota\in\{d_A,\ \algst,\ \algcw\}.
\]
The maximum formula for $\utop$ follows from \cite[Theorem~1.1]{Conway26}. If
$\max_i\algst(F_i)$ is zero or at least three, the formula holds independently
of that result. For each summand, choose chords realizing $\algst(F_i)$ as in
Proposition~\ref{prop:normal-closure}. Alternatively, use chords realizing
$\algcw(F_i)$ for both summands. Pad the shorter list with copies of $1$ to
length $k=\max_i\algst(F_i)$ in the first case and $k=\max_i\algcw(F_i)$ in the
second. Denote the resulting lists by $u_i^{(1)},\dots,u_i^{(k)}\in G(F_i)'$.
The product chords $w^{(j)}=u_1^{(j)}u_2^{(j)}$ then realize the corresponding
invariant of $F_1\#F_2$.
\end{corollary}

For $\algst$ and $\algcw$, the maximum formula and the product-chord
construction are due to Joseph, Klug, Ruppik, and Schwartz \cite[Proposition~5.3
and proof of Theorem~6.2]{JKRS21}. The assertion about topological stabilization
follows from Proposition~\ref{thm:A}, and the formula for the Nakanishi index
follows from the comaximality of the annihilators. Theorem~\ref{thm:C} describes
the quotient for arbitrary choices of $u_i$. To isolate the individual factors,
we use the argument in the proof of \cite[Theorem~6.2]{JKRS21}. For instance,
for $E_0=\tau^2T(2,3)\#\tau^3T(2,3)$, the single chord $w=ai$, with $C_3=\langle
a\rangle$ and the meridian cycling $i,j,k$ in $Q_8$, realizes both
$\algst(E_0)=1$ and $\algcw(E_0)=1$ (Example~\ref{ex:E0}).

\begin{mainthm}[Branched-cover weight bound, Theorem~\ref{thm:weight}]\label{thm:E}
For every $2$-knot $F$ and every $m\ge2$,
\[
 \wt\bigl(\pi_1\Sigma_m(F)\bigr)\le(m-1)\,\algst(F)\le(m-1)\,\utop(F)\le(m-1)\,\ust(F),
\]
and $\wt(\pi_1\Sigma_m(F))\le m\,a(F)$. For $P=\pi_1\Sigma_2(F)$ with action $\psi$ induced by $t$, the refined bounds are $\wt_\delta(P,\psi)\le\algst(F)$ and $\wt_{\delta^2}(P,\psi)\le\algcw(F)$ (Definition~\ref{def:twisted-weights}). Both are equalities if $\varphi^2=\mathrm{id}$ on $G(F)'$.
\end{mainthm}

\begin{mainthm}[Scott--Wiegold obstruction and a spun example]\label{thm:F}
Let $F_1,\dots,F_n$ be $2$-knots with nontrivial determinants. If $n\ge3$, then
\[
 \ust(F_1\#\cdots\#F_n)\ge\utop(F_1\#\cdots\#F_n)\ge\algst(F_1\#\cdots\#F_n)\ge2.
\]
For the spun knot $S_{3,5,7}=S\bigl(T(2,3)\#T(2,5)\#T(2,7)\bigr)$,
\[
 d_A=1<a=2=\algst=\utop=\ust\le\algcw\le\ucw\le3,\qquad \mu=\beta=4.
\]
\end{mainthm}

We prove the obstruction in Theorem~\ref{thm:SW}. The values for $S_{3,5,7}$
follow from Corollary~\ref{cor:spun} and Proposition~\ref{prop:mq-three}. The
latter also gives $d_A=1<a=2$ for the underlying fibered classical knot.

Lemma~\ref{thm:merge} gives another way to combine chords when their relators
have coprime orders. In particular, Corollary~\ref{cor:selfsums} establishes
$\algst(F\#F)=1$ for $F\in\{\tau^2T(3,5),\tau^3T(2,5),\tau^5T(2,3)\}$.

\begin{mainthm}[Separation of invariants, Corollary~\ref{cor:separations}]
\label{thm:separation-main}
There exist $2$-knots with isomorphic nonzero finite Alexander modules and equal
Ma--Qiu indices but different topological stabilization numbers, even when the
square of a meridian is central. Specifically, for $L=\tau^2T(2,105)$ and
$M=J_3\#J_5\#J_7$,
\[
 A(L)\cong A(M)\cong\Lambda/(105,t+1),\qquad a(L)=a(M)=1,
 \qquad \utop(L)=1,\quad 2\le\utop(M)\le3.
\]
Thus the separation is unconditional. To obtain the sharper equality
$\utop(M)=2$, we use the genus-two topological unknotting theorem in
\cite{Conway26}.
\end{mainthm}

\begin{mainthm}[Square weights and the Casson--Whitney gap, Theorem~\ref{thm:gap}]\label{thm:H}
Let $K$ be the connected sum of two copies of $S(T(2,3)\#T(2,5))$. Then
$\ust(K)=2$. Let $\psi$ act by inversion on each cyclic factor of
$P=C_3*C_5*C_3*C_5$. If no set of at most three elements of
$[1]_\psi=\{x^{-1}\psi(x):x\in P\}$ has squares that normally generate $P$, then
$\algcw(K)=\ucw(K)=4$. This would answer Question~(4) of
\cite[Section~7]{JKRS21} affirmatively.
\end{mainthm}

The pair in Theorem~\ref{thm:separation-main} shows that the lower bound in
Theorem~\ref{thm:F} cannot in general be recovered from the Alexander module and
the Ma--Qiu index together. For the spun knot $S_{3,5,7}$, the equality
$\ust=\utop=2$ is independent of the genus-two theorem in \cite{Conway26}. In
Theorem~\ref{thm:H}, only the equalities for the Casson--Whitney numbers require
the square-weight hypothesis.

\subsection{Contributions and relation to earlier work}
For knots of meridional rank two, Theorem~\ref{thm:B}(i) follows from
\cite[Section~5.2]{JKRS21}. In the rank-three case, we find a single pair of
meridians that realizes both minima. We also compute the quotients obtained from
prescribed chords when the monodromy orders are coprime (Theorem~\ref{thm:C})
and introduce restricted weights for branched covers (Theorem~\ref{thm:E}). We
apply Howie's theorem to compute stabilization numbers and distinguish
invariants (Theorems~\ref{thm:F} and~\ref{thm:separation-main}). The
chord-merging lemma gives upper bounds even for self-sums of knots with binary
icosahedral commutator subgroups. The square-weight conjecture would imply
larger Casson--Whitney gaps. It remains open in general.

In Section~\ref{sec:open} we adapt Howie's quaternionic word maps
\cite[Sections~2--4]{Howie02} to study the Ma--Qiu index. A degree calculation
gives a lower bound for connected sums of four knots with nontrivial
determinants. Varying the meridian gives a second bound for connected sums of
three torus knots. The resulting fibered example gives a negative answer to
\cite[Question~5.7]{KadokamiYang10} and contradicts the equality stated in
\cite[Corollary~1.2 of arXiv v2]{Kadokami23}.

Proposition~\ref{thm:A} combines results on handle attachment and topological
unknotting. In low genus, we use \cite{Conway26} when smooth bounds alone do not
determine the topological stabilization number. We use \cite{Dukes26} for the
corrected proof that Casson--Whitney number one implies stabilization number one
and for the discussion of doubly arc-standard regular homotopies. No entry in
Table~\ref{tab:summary} depends on this preprint. The geometric realization of
the prism pair comes from \cite{JabPrism7}. The group calculations are
independent of this realization.

The proof of \cite[Theorem~1.5]{JKRS21} gives the two-summand obstruction for
the algebraic Casson--Whitney number stated in Corollary~\ref{cor:two-cw}. For
repeated sums of the spun trefoil--cinquefoil pair, the authors of
\cite[Section~6]{JKRS21} credit Kanenobu \cite{Kan96}. Kanenobu and Marumoto
give the stabilization formula for arbitrary multiplicities \cite[Proposition~7,
p.~535]{KanenobuMarumoto97}. In Section~\ref{sec:finite} we give group-theoretic
proofs of the meridional-rank classification and the count of handles in the
prism family from \cite[Corollaries~23.14 and~23.32]{JabQuandle26}.

\subsection{Organization}
Section~\ref{sec:prelim} describes meridional relations and surface $1$-handles
in terms of invariant normal closures. Section~\ref{sec:top} proves
Proposition~\ref{thm:A} and distinguishes internal from external stabilization.
Section~\ref{sec:alexander} treats Alexander modules, perfect quotients of
commutator subgroups, and the Miller--Powell family. Section~\ref{sec:finite}
proves Theorem~\ref{thm:B} and recalls the meridional-rank classification of
$2$-knots with finite commutator subgroups. Section~\ref{sec:sums} studies
connected sums of $2$-twist-spun torus knots. Section~\ref{sec:coprime} proves
the refinement for prescribed quotients and records the known maximum formula
together with its module and topological consequences. Section~\ref{sec:norm}
develops the branched-cover bounds. Section~\ref{sec:SW} applies the
Scott--Wiegold theorem. Section~\ref{sec:merge} establishes the merging lemma,
and Section~\ref{sec:gap} discusses square weights and the Casson--Whitney gap.
Section~\ref{sec:open} proves the Ma--Qiu index bounds, summarizes the results,
and lists open problems. None of the proofs in this paper relies on computer
verification.

\section*{Methodology and use of AI tools}

Between June and December 2026, the author made substantial use of OpenAI's
ChatGPT (Astra 6.2 and Astra 6.3) and Anthropic's Claude (Fable 5.1, Fable 5.2,
and Opus 5.5) in the research for this article. The author used these tools to
explore ideas, propose and refine conjectures, formulate statements, and draft
and revise proofs. The author checked earlier drafts against the original
sources. AI-assisted reviews covered proofs, definitions, diagrams, and
attributions. ChatGPT also helped develop the degree argument in
Section~\ref{sec:open} and its applications to the Ma--Qiu index.

The author used code written with AI assistance to explore examples and check
consistency. The proofs are independent of these computations. The author used
AI assistance to write the TikZ code for all the figures and checked the code.
No image-generation models were used. AI tools also assisted with literature
searches and with drafting and editing the text. The author takes full
responsibility for the correctness, originality, and presentation of this
article.

\section{Meridional relations and surface \texorpdfstring{$1$}{1}-handles}\label{sec:prelim}

Throughout this section, $F$ is a $2$-knot and $G=G(F)=H\rtimes_\varphi\langle
t\rangle$ as in Section~\ref{sec:intro}. For $S\subseteq H$, let
$\Ncl{\varphi}{S}$ be the least normal subgroup $N$ of $H$ containing $S$ and
satisfying $\varphi(N)=N$, that is, the normal closure in $H$ of
$\{\varphi^j(s):s\in S,\ j\in\Z\}$. We write $\Ncl{\varphi}{s}$ for
$\Ncl{\varphi}{\{s\}}$. The inclusion $\varphi(N)\subseteq N$ forces equality if
$\varphi$ has finite order. This need not hold in general. For example, doubling
on $\Z[1/2]$ maps $\Z$ onto $2\Z$. Since $t^jst^{-j}=\varphi^j(s)$, the subgroup
$\Ncl{\varphi}{S}$ is also the normal closure of $S$ in $G$, and
\begin{equation}\label{eq:quotient}
 G/\langle\!\langle S\rangle\!\rangle\cong\bigl(H/\Ncl{\varphi}{S}\bigr)\rtimes\Z,
\end{equation}
which is infinite cyclic if and only if $\Ncl{\varphi}{S}=H$. Here the action in the semidirect product on the right is induced by $\varphi$ on $H/\Ncl{\varphi}{S}$, and the splitting is given by the image of $t$. In particular, the quotient still has abelianization $\Z$, since all elements of $S$ lie in $G'$.

For $h\in H$, put
\[
 \delta_h=h^{-1}\varphi(h),\qquad \kappa_h=\varphi(\delta_h)\delta_h^{-1}.
\]
A direct computation in the semidirect product gives
\begin{equation}\label{eq:delta-kappa}
 t^h=\delta_h t,\qquad [t,t^h]=\kappa_h,\qquad [t,h]=\varphi(h)h^{-1}=h\delta_hh^{-1}.
\end{equation}
Thus $t=t^h$ is equivalent to $\delta_h=1$, and $[t,t^h]=1$ is equivalent to
$\kappa_h=1$. Moreover, $[t,h]$ and $\delta_h$ have the same normal closure.

Let $B$ be a coherent $1$-handle on $F$ with core arc $\gamma$. Choose a base
point on $\partial X_F\cong S^2\times S^1$ and represent $t$ by the positively
oriented circle fiber through that point. Since the boundary group is cyclic,
every positively oriented fiber based along a path in $\partial X_F$ represents
$t$. Let $\eta\subset X_F$ be a push-off of $\gamma$ with endpoints
$p_0,p_1\in\partial X_F$ over the two feet. We read paths from left to right.
Choose boundary paths $\lambda_i$ from the base point to $p_i$. Set
$g=[\lambda_0\eta\lambda_1^{-1}]^{-1}$, the inverse of a guiding-loop
representative in the convention of \cite[Definition~2.10]{JKRS21}. The whiskers
$\lambda_0$ and $\lambda_0\eta$ give the meridians $t$ and $g^{-1}tg=t^g$,
respectively. Put $h=t^{-\ell(g)}g\in H$. Then $t^g=t^h$. We call $h$ a
\emph{chord} representing $B$.

Changing the boundary paths replaces $g$ by $g'=t^agt^b$ for some $a,b\in\Z$.
The corresponding chord is $t^{-\ell(g')}g'=t^{-b}ht^b=\varphi^{-b}(h)$. If we
reverse the core and interchange the paths, we replace $g$ by $g^{-1}$ and $h$
by $\varphi^{\ell(g)}(h^{-1})$. Thus the unoriented core determines a double
coset $\langle t\rangle g\langle t\rangle$ up to inversion, as in
Remark~\ref{rem:boyle}.

\begin{lemma}[Simultaneous handles, cf.\ {\cite[Lemma~2.12]{JKRS21}}]\label{lem:handles}
Let $B_1,\dots,B_k$ be pairwise disjoint coherent $1$-handles on $F$ with chords
$h_1,\dots,h_k\in H$. For every choice of representatives of these chord
classes,
\[
\begin{aligned}
 \pi_1\bigl(S^4\setminus F_{B_1\cup\cdots\cup B_k}\bigr)
 &\cong G\big/\big\langle\!\big\langle[t,h_1],\dots,[t,h_k]\big\rangle\!\big\rangle\\
 &\cong \bigl(H/\Ncl{\varphi}{\{\delta_{h_1},\dots,\delta_{h_k}\}}\bigr)\rtimes\Z.
\end{aligned}
\]
Conversely, for any positive meridians $x_1,y_1,\dots,x_k,y_k$, there are
pairwise disjoint coherent $1$-handles $B_1,\dots,B_k$ on $F$ with
$\pi_1(S^4\setminus F_{B_1\cup\cdots\cup B_k})\cong G/\langle\!\langle
x_1y_1^{-1},\dots,x_ky_k^{-1}\rangle\!\rangle$.
\end{lemma}

\begin{proof}
By \cite[Lemma~2.12]{JKRS21}, attaching a handle imposes the relation that $t$
commutes with the guiding loop $g^{-1}$. With our conventions,
\[
 [t,g^{-1}]=g^{-1}[t,g]^{-1}g,\qquad
 [t,g]=t^{\ell(g)}[t,h]t^{-\ell(g)}.
\]
We also have $[t,\varphi^j(h)]=t^j[t,h]t^{-j}$. Thus changing a representative
affects the corresponding relator only by conjugation or inversion. The joint
normal closure is therefore unchanged. Equations~\eqref{eq:quotient}
and~\eqref{eq:delta-kappa} now give both descriptions.

Conversely, write $x_i=t^{g_i}$ and $y_i=t^{g_i'}$. Then $g_i x_i g_i^{-1}=t$
and $g_i y_i g_i^{-1}=t^{q_i}=t^{h_i}$, where $q_i=g_i'g_i^{-1}$ and
$h_i=t^{-\ell(q_i)}q_i$. Conjugating the relators separately preserves their
joint normal closure.

Choose distinct feet and boundary whiskers as above. Represent
$\lambda_{i,0}^{-1}h_i^{-1}\lambda_{i,1}$ by an arc $\eta_i$, using a based loop
for $h_i^{-1}$. General position in the four-dimensional exterior gives disjoint
embedded arcs with the prescribed collars at their ends. Extend them radially to
the feet. In a trivialization of each core's normal $3$-bundle, prescribe the
oriented disk planes at the ends with opposite signs relative to $F$. These
planes extend along the core because the space of oriented $2$-planes in
$\mathbb R^3$ is $S^2$. Small thickenings give disjoint coherent handles
imposing the prescribed equalities.
\end{proof}

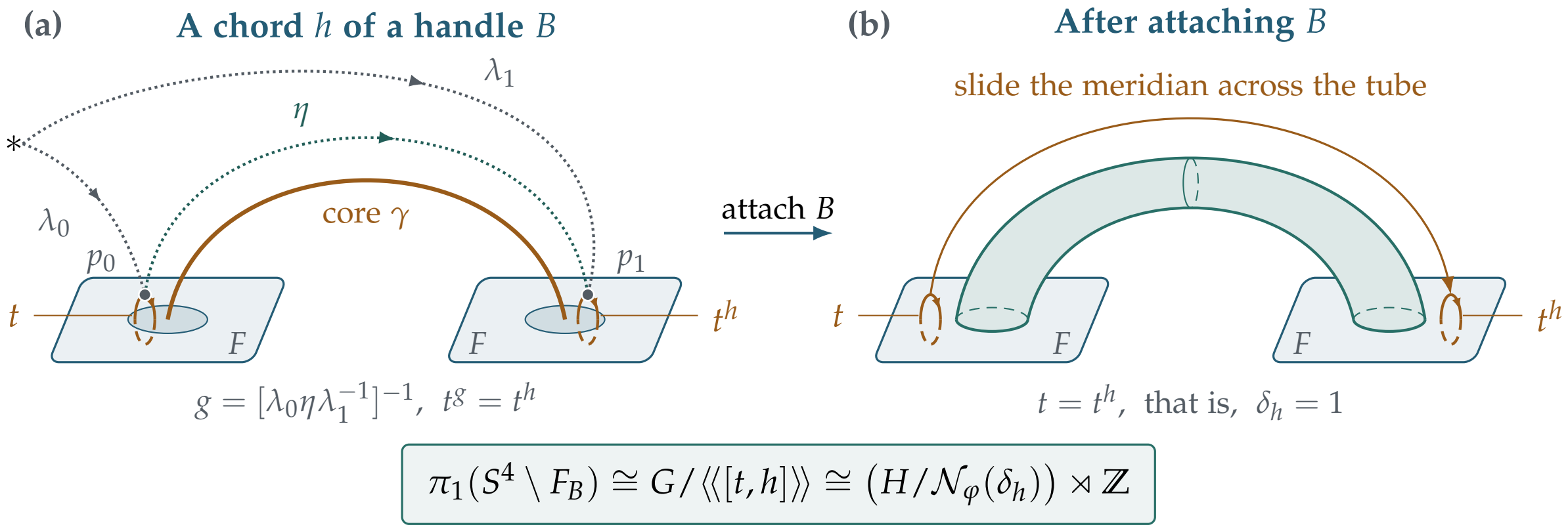
\begin{figure}[htbp]
\centering
\begin{tikzpicture}[manuscript diagram]
\def\merloop#1#2{%
  \draw[diagamber,thick,densely dashed] (#1+0.1,#2)
    arc[start angle=0,end angle=-180,x radius=0.1,y radius=0.25];
  \draw[diagamber,thick] (#1-0.1,#2)
    arc[start angle=180,end angle=0,x radius=0.1,y radius=0.25];
  \dellipsetip{#1}{#2}{0.1}{0.25}{22}{-1}{diagamber}{1.2mm}}
% Two local patches of the surface F.
\def\patches{%
  \foreach \cx in {-2,2}
    \draw[dsurf,rounded corners=3pt] (\cx-1.2,-0.55) -- (\cx+0.85,-0.55)
      -- (\cx+1.2,0.3) -- (\cx-0.85,0.3) -- cycle;}
% ---------------- (a) before attaching the handle
\node[dpanel,anchor=west] at (-3.6,2.85) {(a)};
\node[dtitle] at (0,2.85) {A chord $h$ of a handle $B$};
\patches
\foreach \cx in {-2,2}
  \draw[draw=diagblue,thin,fill=diagblue!21] (\cx,-.12) ellipse (.40 and .14);
% The two whiskers start at the common base point. The dots are
% on the normal circles above the shaded disks, before attaching B.
\coordinate (star) at (-3.46,1.65);
\coordinate (p0) at (-2.23,.13);
\coordinate (p1) at ( 2.23,.13);
\draw[diaggray,thick,densely dotted,dtangent=.49/1.45mm] (star)
  .. controls (-2.92,1.46) and (-2.43,.93) .. (p0);
\draw[diaggray,thick,densely dotted,dtangent=.58/1.65mm] (star)
  .. controls (-2.07,2.77) and (2.90,2.85) .. (p1);
\draw[diagteal!85!black,thick,densely dotted,dtangent=.55/1.70mm]
  (p0) .. controls (-1.95,2.24) and (1.95,2.24) .. (p1);
\node[dnote,inner sep=1pt] at (-3.14,.86) {$\lambda_0$};
\node[dnote,inner sep=1pt] at (1.35,2.37) {$\lambda_1$};
\node[dnote,text=diagteal!85!black,inner sep=1pt] at (-.65,1.94) {$\eta$};
\node[inner sep=0pt] at (-3.55,1.65) {$\ast$};
% Core of the handle.
\draw[diagamber,very thick] (-2,-0.12) .. controls (-1.65,1.75) and (1.65,1.75) .. (2,-0.12);
\node[font=\footnotesize,text=diagamber] at (0,.90) {core $\gamma$};
\merloop{-2.23}{-0.12}
\merloop{2.23}{-0.12}
\foreach \xx/\ii/\off in {-2.23/0/-.44,2.23/1/.44}{
  \node[ddot=diaggray,minimum size=3.5pt] at (\xx,.13) {};
  \node[font=\footnotesize,text=diaggray,inner sep=0pt] at (\xx+\off,.46) {$p_{\ii}$};
}
\node[text=diagamber] (lt) at (-3.55,-0.08) {$t$};
\node[text=diagamber] (lth) at (3.62,-0.08) {$t^h$};
\draw[diagamber,thin] (lt.east) -- (-2.36,-0.08);
\draw[diagamber,thin] (lth.west) -- (2.36,-0.08);
\node[dnote] at (-1.3,-0.36) {$F$};
\node[dnote] at (1.12,-0.36) {$F$};
\node[dnote] at (0,-0.95) {$g=[\lambda_0\eta\lambda_1^{-1}]^{-1}$, \ $t^g=t^h$};
% ---------------- (b) after attaching the handle
\begin{scope}[xshift=8.3cm]
\node[dpanel,anchor=west] at (-3.6,2.85) {(b)};
\node[dtitle] at (0,2.85) {After attaching $B$};
\patches
% The tube, rising from the two holes.
\fill[diagteal!16] (-2.36,-0.12) .. controls (-2.02,2.05) and (2.02,2.05) .. (2.36,-0.12)
  arc[start angle=0,end angle=-180,x radius=0.36,y radius=0.12]
  .. controls (1.3,1.38) and (-1.3,1.38) .. (-1.64,-0.12)
  arc[start angle=0,end angle=-180,x radius=0.36,y radius=0.12] -- cycle;
\foreach \cx in {-2,2} {
  \draw[diagteal,thin,densely dashed] (\cx+0.36,-0.12)
    arc[start angle=0,end angle=180,x radius=0.36,y radius=0.12];
  \draw[diagteal,thick] (\cx+0.36,-0.12)
    arc[start angle=0,end angle=-180,x radius=0.36,y radius=0.12];
}
\draw[diagteal,thick] (-2.36,-0.12) .. controls (-2.02,2.05) and (2.02,2.05) .. (2.36,-0.12);
\draw[diagteal,thick] (-1.64,-0.12) .. controls (-1.3,1.38) and (1.3,1.38) .. (1.64,-0.12);
% A cross-section of the tube near its top.
\draw[diagteal,thin] (0,1.5075) arc[start angle=90,end angle=270,x radius=0.075,y radius=0.25125];
\draw[diagteal,thin,densely dashed] (0,1.5075) arc[start angle=90,end angle=-90,x radius=0.075,y radius=0.25125];
\merloop{-2.62}{-0.12}
\merloop{2.62}{-0.12}
\draw[-{Latex[length=1.8mm]},diagamber] (-2.62,0.13)
  .. controls (-2.3,2.5) and (2.3,2.5) .. (2.62,0.13);
\node[font=\footnotesize,text=diagamber] at (0,2.25) {slide the meridian across the tube};
\node[text=diagamber] (lt) at (-3.55,-0.08) {$t$};
\node[text=diagamber] (lth) at (3.62,-0.08) {$t^h$};
\draw[diagamber,thin] (lt.east) -- (-2.74,-0.08);
\draw[diagamber,thin] (lth.west) -- (2.74,-0.08);
\node[dnote] at (-1.3,-0.36) {$F$};
\node[dnote] at (1.12,-0.36) {$F$};
\node[dnote] at (0,-0.95) {$t=t^h$, \ that is, \ $\delta_h=1$};
\end{scope}
% Between and below the panels.
\draw[darr,thick] (3.6,0.75) -- node[above,font=\footnotesize] {attach $B$} (4.7,0.75);
\node[dresult] at (4.15,-1.78) {$\pi_1(S^4\setminus F_B)\cong G/\langle\!\langle[t,h]\rangle\!\rangle
  \cong\bigl(H/\Ncl{\varphi}{\delta_h}\bigr)\rtimes\Z$};
\end{tikzpicture}
\caption{How a coherent handle imposes a relation. (a) The shaded disks are the
feet of $B$. Each dotted whisker $\lambda_i$ lies in $\partial X_F$, so the
meridian based along it represents $t$. Using the path $\lambda_0\eta$ to reach
$p_1$ gives $t^g=t^h=\delta_h t$, where $h=t^{-\ell(g)}g$. The label at the
right foot uses this path. (b) Move both meridians just outside the feet.
Sliding one along the tube identifies the two based meridians and kills the
entire $\varphi$-orbit of $\delta_h$. Dashed lines indicate hidden arcs.}
\label{fig:handle}
\end{figure}

Figure~\ref{fig:handle} shows how to read the chord of one handle. Disjoint
handles impose the relations $t=t^{h_i}$ simultaneously, though some of these
relations may be redundant.

\begin{remark}[Handle classes]\label{rem:boyle}
Boyle's double-coset classification \cite{Boyle88} uses oriented cores. For
unoriented cores, put $P=\langle t\rangle$. Coherent handles up to ambient
isotopy preserving $F$ setwise correspond to double cosets $PgP$ modulo $PgP\sim
Pg^{-1}P$ \cite[Theorems~5.1, 5.3 and Proposition~5.4]{Kamada14}. To apply the
classification in $\mathbb R^4$, delete a point disjoint from both handles and
from $F$. By general position for loops and homotopies, deleting this point
preserves the group and its peripheral data. An isotopy in $S^4$ preserving $F$
setwise gives a homotopy of the cores through arcs whose interiors are disjoint
from $F$. Truncate the arcs near their ends and retract the punctured tubular
neighborhood radially to $\partial X_F$. This yields a homotopy in $X_F$ with
endpoints in $\partial X_F$, preserving the double coset up to inversion.
Conversely, an isotopy in $\mathbb R^4$ extends over the deleted point after
cutting off its vector field outside a compact neighborhood of $F$ and the
handle track.

Every double coset meets $H$, and $h'=t^aht^b$ with $h,h'\in H$ forces $a+b=0$.
Thus the classes correspond to $H$ modulo $h\sim\varphi^j(h)$ and $h\sim
h^{-1}$, with $1$ representing the local trivial handle. This classification of
handles leaves open the question of when the resulting tori are isotopic. Both
invariant normal closures depend only on the class, since powers of $\varphi$
act equivariantly and we have $\delta_{h^{-1}}=h\delta_h^{-1}h^{-1}$ and
$\kappa_{h^{-1}}=h\kappa_h^{-1}h^{-1}$.
\end{remark}

\begin{remark}[Counting coherent handle classes]\label{rem:finite-handle-count}
Suppose that $H$ is finite and that $d=\operatorname{ord}(\varphi)$. By Remark~\ref{rem:boyle}, the number of equivalence classes of coherent $1$-handles with unoriented cores is
\[
 \frac{1}{2d}\sum_{j=0}^{d-1}\bigl(\lvert\operatorname{Fix}(\varphi^j)\rvert+
 \lvert\{h\in H:\varphi^j(h)=h^{-1}\}\rvert\bigr).
\]
This is the orbit-counting formula for the action of $C_d\times C_2$ on the set
$H$ by powers of $\varphi$ and inversion. The action need not be faithful.
Compare \cite[Proposition~23.29, (23.2)]{JabQuandle26}.
\end{remark}

\begin{proposition}[Normal-closure description]\label{prop:normal-closure}
For every $2$-knot $F$,
\begin{align}
 \algst(F)&=\min\bigl\{|S|:S\subseteq H,\ \Ncl{\varphi}{\{\delta_h:h\in S\}}=H\bigr\},\label{eq:algst}\\
 \algcw(F)&=\min\bigl\{|S|:S\subseteq H,\ \Ncl{\varphi}{\{\kappa_h:h\in S\}}=H\bigr\}.\label{eq:algcw}
\end{align}
Moreover, $[t,t^w]=1$ if and only if $t=t^{\delta_w}$, so the commutativity
relation for the chord $w$ is equivalent to the equality relation for the chord
$\delta_w$. The chords obtained in this way form the twisted conjugacy class
$[1]_\varphi=\{\delta_w:w\in H\}=\{mt^{-1}:m\text{ a positive meridian}\}$. If
$\varphi^2=\mathrm{id}$, then $\kappa_h=\delta_h^{-2}$.
\end{proposition}

\begin{proof}
By conjugating any equality or commutativity relation between positive
meridians, we obtain a relation between $t$ and $t^h$ for some $h\in H$. By
\eqref{eq:delta-kappa}, the equality is equivalent to $\delta_h=1$ and the
commutativity relation to $\kappa_h=1$. Together with \eqref{eq:quotient}, these
equivalences give \eqref{eq:algst} and \eqref{eq:algcw}. Next,
$[t,t^w]=\varphi(\delta_w)\delta_w^{-1}$ is trivial if and only if $\delta_w$
commutes with $t$, that is, $t=t^{\delta_w}$. In fact, the two relators have the
same invariant normal closure, since
\[
 \kappa_w=\varphi(\delta_w)\delta_w^{-1}
 =\delta_w\,\delta_{\delta_w}\,\delta_w^{-1}.
\]
When we impose several commutativity relations, we may therefore replace any one
of them by the corresponding equality without changing the others. The
description of $[1]_\varphi$ follows from $t^w=\delta_wt$. Finally, if
$\varphi^2=\mathrm{id}$, then
$\varphi(\delta_h)=\varphi(h)^{-1}h=\delta_h^{-1}$.
\end{proof}

Thus, in our commutator convention, restricting the minimum in \eqref{eq:algst}
to $S\subseteq[1]_\varphi$ gives $\algcw$, as in \cite[Section~5.2,
p.~20]{JKRS21}. Indeed, every chord allowed in this minimum has the form
$\delta_w$, and for each such chord we can choose a preimage $w$. For the
original chord $w$, we also have
$\Ncl{\varphi}{\kappa_w}\subseteq\Ncl{\varphi}{\delta_w}$ because
$\kappa_w=\varphi(\delta_w)\delta_w^{-1}$. Hence if the commutativity relation
for $w$ suffices, so does the equality for $w$.

In a free product, the chords in $[1]_\varphi$ have the following shape.

\begin{lemma}[Odd syllable length]\label{prop:odd-length}
Suppose that $H=H_1*\cdots*H_r$ and that $\varphi$ preserves each free factor. Let $w=s_1\cdots s_n$ be a reduced word. Then either $\delta_w=1$ or $\delta_w$ has the reduced form
\[
 s_n^{-1}\cdots s_{k+1}^{-1}\,\delta_{s_k}\,\varphi(s_{k+1})\cdots\varphi(s_n),
\]
where $k$ is the least index with $\delta_{s_k}\neq1$. Thus each nontrivial
element of $[1]_\varphi$ has odd syllable length $2(n-k)+1$, as does every chord
in its handle class.
\end{lemma}

\begin{proof}
By the normal form theorem for free products \cite[Chapter~IV,
Theorem~1.2]{LyndonSchupp77}, syllable length is well defined. If $w=1$ or if
every syllable of $w$ is fixed by $\varphi$, then $w^{-1}\varphi(w)=1$.
Otherwise, let $k$ be the least index such that $\delta_{s_k}\neq1$. In the
expression $w^{-1}\varphi(w)=s_n^{-1}\cdots
s_1^{-1}\varphi(s_1)\cdots\varphi(s_n)$, the first $k-1$ pairs of inverse
syllables cancel successively from the middle, and the next two syllables
combine to $\delta_{s_k}\neq1$. The element $\delta_{s_k}$ lies in the factor
containing $s_k$. If $k<n$, this factor differs from the one containing both
$s_{k+1}$ and $\varphi(s_{k+1})$. Thus the displayed word is reduced. Since
$\varphi$ preserves the factors, the maps $v\mapsto\varphi^j(v)^{\pm1}$ preserve
syllable length.
\end{proof}

The odd-length condition is necessary but not sufficient. Let $H=C_3*C_5=\langle
a\rangle*\langle b\rangle$ with $\varphi$ inverting both factors. Every
$\delta_w$ satisfies $\varphi(\delta_w)=\delta_w^{-1}$, and this identity is
preserved by the maps $v\mapsto\varphi^j(v)^{\pm1}$. The word $v=aba^2$ has odd
length, but $\varphi(v)=a^2b^4a\neq ab^4a^2=v^{-1}$. Hence no chord in the
handle class of $v$ lies in $[1]_\varphi$.

\section{The topological stabilization number}\label{sec:top}

\begin{definition}\label{def:utop}
A \emph{genus-$k$ stabilization} of a $2$-knot $F$ is a surface
$F_{B_1\cup\cdots\cup B_k}$ obtained by attaching $k$ pairwise disjoint smooth
coherent $1$-handles $B_1,\dots,B_k$ to $F$ and smoothing the corners. Since $F$
is connected and the handles are coherent, the result is a smooth, closed,
connected orientable surface of genus $k$. The \emph{topological stabilization
number} $\utop(F)$ is the least $k\ge0$ for which some genus-$k$ stabilization
of $F$ is topologically isotopic to $U_k$. This means that an ambient isotopy of
$S^4$ through homeomorphisms carries the stabilized surface onto $U_k$. Every
smooth ambient isotopy is also a topological ambient isotopy, so
$\utop(F)\le\ust(F)<\infty$. For $g\ge0$, we write $\mathcal S_g(F)$ for the set
of genus-$g$ stabilizations $S$ of $F$ with $\pi_1(S^4\setminus S)\cong\Z$.
\end{definition}

\begin{proof}[Proof of Proposition~\ref{thm:A}]
By Lemma~\ref{lem:handles}, the complement of a genus-$k$ stabilization has
infinite cyclic fundamental group precisely when the $k$ meridional equalities
kill the commutator subgroup. Conversely, every family of $k$ such equalities is
realized by disjoint coherent handles. For $k=0$, we take the empty family.
Since $U_k$ has group $\Z$, we obtain $\algst\le\utop$.

Put $g=\algst(F)$. Thus $\mathcal S_g(F)\ne\emptyset$, and $\ust(F)=g$ if and
only if some member is smoothly standard. Every member is topologically standard
for $g=0$ by \cite[Theorem~11.7A]{FreedmanQuinn90} and for $g\ge3$ by
\cite[Theorem~1.1]{ConwayPowell23}.

For $g=1,2$, take $S\in\mathcal S_g(F)$ and add $3-g$ trivial handles in
disjoint balls on the unchanged part of $F$, away from the original handles. We
can therefore attach all three handles to $F$ simultaneously. The new meridional
equalities already hold in the cyclic group of $S$, so the genus-three theorem
gives $\utop(F)\le3$. By \cite[Theorem~1.1]{Conway26}, every such $S$ is
topologically standard even without the extra handles. Independently of this
result, equality holds throughout $\algst\le\utop\le\ust$ whenever
$\ust=\algst$. The remaining inequalities follow from \eqref{eq:known}.
\end{proof}

\begin{corollary}\label{cor:strict}
Let $F$ be a $2$-knot and put $g=\algst(F)$. Then the following statements hold.
\begin{enumerate}[label=\textup{(\roman*)},leftmargin=2.2em]
\item If $\ust(F)>\algst(F)$, in particular if $\ust(F)>\algcw(F)$, then
$\mathcal S_g(F)$ is nonempty and every member is smoothly knotted and has knot
group $\Z$. These surfaces are topologically unknotted if $g\notin\{1,2\}$. The
same conclusion holds in genera one and two by \cite{Conway26}.
\item If every smooth closed orientable surface of genus $g$ in $S^4$ with knot group $\Z$ is smoothly unknotted, then $\ust(F)=\algst(F)$.
\end{enumerate}
\end{corollary}

\begin{proof}
Both parts follow from the smooth unknotting criterion in Proposition~\ref{thm:A}. For~(i), note that $\algcw(F)\ge\algst(F)=g$, so the hypothesis $\ust(F)>\algcw(F)$ implies $\ust(F)>g$.
\end{proof}

\begin{remark}[Smooth versus topological information]\label{rem:stable}
\begin{enumerate}[label=\textup{(\alph*)},leftmargin=2.2em]
\item Put $g=\algst(F)$. For $g\notin\{1,2\}$, and also for $g=1,2$ if we use
\cite{Conway26}, a topological ambient isotopy carries each $S\in\mathcal
S_g(F)$ onto $U_g$. All topological ambient isotopy invariants of $S$ therefore
take their standard values. A local trivial stabilization is a connected sum
with $U_1$, so it preserves topological standardness. For a smooth result on
tori, see \cite[Theorem~1.5]{JuhaszPowell24}. For the general question, see
\cite[Problem~4.29(b) of the preliminary version]{K3_2026}. We do not use the
smooth unknotting assertion in \cite[Corollary~1.3 of arXiv v12]{Kawauchi18}.
\item Put $g=\algst(F)$ and choose $S\in\mathcal S_g(F)$. For both $S$ and
$U_g$, the meridian generates the group, so the peripheral map is surjective and
every coherent handle is trivial \cite[Lemma~3]{BaykurSunukjian16}. Since the
meridional equality imposed by such a handle already holds in $\Z$, the argument
applies after each attachment. Since both surfaces are null-homologous in $S^4$,
they become smoothly isotopic after the same finite number of trivial
stabilizations \cite[Theorem~5]{BaykurSunukjian16}. Hence
\begin{equation}\label{eq:internal-excess}
 0\le \ust(F)-\algst(F)\le d_1(S,U_g)<\infty.
\end{equation}
Indeed, put $d=d_1(S,U_g)$. Since the initial genera agree, any pair of
sequences realizing this minimum uses exactly $d$ handles on each side. On the
standard side, the result is $U_{g+d}$. On $S$, each successive handle is
trivial, so we may place it in a small ball along any chosen disk in the
connected surface. Choose the $d$ disks in advance on the unchanged part of $F$,
with disjoint balls away from the original handles. The resulting $g+d$ handles
on $F$ give a surface smoothly isotopic to $U_{g+d}$. Thus $\ust(F)\le g+d$. A
uniform upper bound of one on this distance would give $\ust\le\algst+1$. For
sums with $\ust(F_i)\le c$, the related estimate is $\ust(\#_i F_i)\le
c+\algst(\#_i F_i)$ \cite[Lemma~6.5]{JKRS21}.
\item The distance in \eqref{eq:internal-excess} counts handles on closed
surfaces in the fixed ambient manifold $S^4$. External stabilization changes the
ambient manifold, and relative stabilization of disks in $B^4$ fixes their
boundary.
\end{enumerate}
\end{remark}

\section{Alexander modules and perfect commutator quotients}\label{sec:alexander}

Let $\widetilde X_F$ be the infinite cyclic cover of $X_F$. Then
$A(F)=H_1(\widetilde X_F;\Z)$, and the deck generator $t$ acts on $H/H'$ by
$\bar h\mapsto\overline{tht^{-1}}$. We use the following classical facts.

\begin{lemma}[Kervaire, Levine]\label{lem:typeK}
For every $2$-knot $F$, the $\Lambda$-module $A(F)$ is finitely generated, and multiplication by $t-1$ is an automorphism of $A(F)$. Moreover, there is $f\in\Z[t]$ with $f(1)=1$ and $f\,A(F)=0$.
\end{lemma}

For the type-K property, see \cite[Lemme~II.7, p.~238]{Kervaire65} and
\cite[Propositions~1.1--1.2 and proof of Corollary~1.3, pp.~2--3]{Levine77}.
Multiplying the Laurent annihilator of augmentation $\pm1$ by a unit $\pm t^j$
gives the stated normalization.

\begin{lemma}[Perfect-quotient criterion]\label{prop:perfect-residual}
Let $F$ be a $2$-knot and put $d=d_A(F)$. Then the following statements hold.
\begin{enumerate}[label=\textup{(\roman*)},leftmargin=2.2em]
\item By imposing $d$ equalities between meridians, one can obtain a quotient of
$G(F)$ with a perfect commutator subgroup. The same is true if one imposes $d$
commutativity relations between meridians instead.
\item No family of fewer than $d$ meridional relations between positive
meridians, even if the family includes both types, yields a quotient of $G(F)$
with a perfect commutator subgroup.
\item If $G(F)'$ has no nontrivial perfect quotient, for instance if $G(F)'$ is solvable, then $\algst(F)=d_A(F)=\algcw(F)$, and consequently $a(F)=d_A(F)$.
\end{enumerate}
\end{lemma}

Compare \cite[Section~3 of arXiv v2]{Kadokami23}. Residual solvability alone
does not suffice in~(iii), even for the equality $a(F)=d_A(F)$. See
Remark~\ref{rem:omega} for a group-theoretic counterexample and
Theorem~\ref{thm:mq-examples} for examples arising from knots.

\begin{proof}
Put $G=G(F)$ and $H=G'$. Let $N$ be the normal closure in $G$ of relators $r_1,\dots,r_k\in H$. Then $(G/N)'=H/N$ and $(H/N)_{\rm ab}=H/(H'N)$, so
\begin{equation}\label{eq:residual}
 (G/N)'_{\mathrm{ab}}\cong A(F)/\langle\bar r_1,\dots,\bar r_k\rangle_\Lambda,
\end{equation}
where $\bar r_i$ is the image of $r_i$ in $A(F)$. Indeed, conjugation by $H$ acts trivially on $H/H'$, so the image of $N$ is generated additively by $t^j\bar r_i$ for $j\in\Z$. By Proposition~\ref{prop:normal-closure}, we may use the relators $\delta_w$ and $\kappa_w$, whose classes are
\[
 \overline{\delta_w}=(t-1)\bar w,\qquad \overline{\kappa_w}=(t-1)^2\bar w.
\]
Both operators are $\Lambda$-automorphisms by Lemma~\ref{lem:typeK}. Choose
$w_1,\ldots,w_d\in H$ lifting a generating set of the module of minimum size.
The two families $(\delta_{w_i})$ and $(\kappa_{w_i})$ each make the module in
\eqref{eq:residual} vanish, proving~(i). If $d=0$, both families are empty and
we already have $H=H'$. Conversely, the module vanishes only if the images of
the relators generate $A(F)$, so $k\ge d$ even if the family contains both types
of relators. This proves~(ii). Under the hypothesis of~(iii), each perfect
quotient $H/N$ in~(i) is trivial, so $G/N\cong\Z$. The equalities follow from
\eqref{eq:known}.
\end{proof}

\begin{remark}[Residual solvability and normal generation]\label{rem:omega}
For $N\trianglelefteq G$, write $m(G,N)$ for the minimum number of generators of $N/[N,N]$ over $\Z[G/N]$ and $a(G,N)$ for the minimum number of elements normally generating $N$ in $G$ \cite{Kadokami23}. For $G=G(F)$ and $N=G'$, these are $d_A(F)$ and $a(F)$, respectively. Using the right action in \cite{Kadokami23} replaces $t$ by $t^{-1}$ and leaves generating sets unchanged.

Residual solvability means that the derived series has trivial
intersection. It does not imply the general equality in
\cite[Theorem~1.1 of arXiv v2]{Kadokami23}. Take $G=N=C_3*C_5*C_7$
with factor generators $a,b,c$. Then
\[
 m(N,N)=1,\qquad a(N,N)=\wt(N)=2.
\]
Indeed, $N_{\rm ab}\cong C_{105}$ is generated by the class of $abc$. The lower
bound on the weight follows from \cite[Corollary~4.2]{Howie02}. For the upper
bound, killing $ab$ and $c$ leaves a single generator $a=b^{-1}$ whose order
divides both $3$ and $5$. Each factor embeds in $N_{\rm ab}$, so $N'$ meets
every conjugate of each factor trivially. Thus $N'$ is free by Kurosh's theorem
\cite[Chapter~IV]{LyndonSchupp77}. It is residually solvable \cite{Magnus35},
and so is $N$ since $N^{(i+1)}=(N')^{(i)}$. The same discrepancy holds for
$N\times1$ in $N\times\Z$ because the extra factor acts trivially by
conjugation.

The inference after Lemma~3.1 in
\cite[Section~3, p.~5 of arXiv v2]{Kadokami23} fails even for a
lift of a minimal generating set. Let
$q\colon N\twoheadrightarrow Q=N/\langle\!\langle abc\rangle\!\rangle_N$.
Then $Q$ is perfect since the class of $abc$ generates $N_{\rm ab}$,
and $Q\ne1$ by the weight bound. Thus $q(N^{(i)})=Q^{(i)}=Q$ for
every $i$, but
\[
 q\Bigl(\bigcap_{i\ge0} N^{(i)}\Bigr)=1
 \ne Q=\bigcap_{i\ge0}q(N^{(i)}).
\]
In neither example above is the pair a knot group together with its commutator
subgroup. The knot examples require a separate argument.
Proposition~\ref{prop:mq-three} gives a fibered classical counterexample to
\cite[Corollary~1.2 of arXiv v2]{Kadokami23}, and Theorem~\ref{thm:mq-examples}
treats the analogous question for $2$-knots.

To see what happens to the two meridional invariants, take $K_3=J_3\#J_5\#J_7$
in Corollary~\ref{cor:twist-sums}. Then $G(K_3)'\cong C_3*C_5*C_7$ is residually
solvable, yet $d_A(K_3)=a(K_3)=1<2=\algst(K_3)\le\algcw(K_3)$. The same argument
using a free subgroup shows that $G(J_{p,q})'\cong C_p*C_q$ is residually
solvable. Proposition~\ref{prop:distinct-primes} gives
$d_A(J_{p,q})=a(J_{p,q})=1<2=\algcw(J_{p,q})$.
\end{remark}

\begin{remark}\label{rem:alexander-misses}
Even when the Alexander module vanishes, the commutator subgroup can be perfect
and nontrivial (compare \cite[Section~5.1, after Proposition~5.1]{JKRS21}). Let
$K$ be a nontrivial classical knot with Alexander polynomial equal to one, and
let $F$ be its spin. Then $G(F)\cong G(K)$ by an isomorphism that preserves
meridians \cite{Artin25}. Thus $A(F)\cong A(K)=0$ since a Seifert presentation
matrix $tV-V^{\top}$ of $A(K)$ \cite{Seifert35} is invertible over $\Lambda$. On
the other hand, $G(F)$ is not cyclic \cite{Papakyriakopoulos57}. Thus
$d_A(F)=0<\algst(F)$.
\end{remark}

\begin{example}[The $5$-twist-spun trefoil]\label{ex:tau5}
Let $F_5=\tau^5T(2,3)$. By Zeeman's theorem \cite{Zeeman65}, its exterior fibers
over the circle. The fiber is the punctured fivefold cyclic branched cover of
$T(2,3)$. The closed cover is the Poincar\'e homology sphere \cite{Milnor75}.
Hence $G(F_5)'\cong\mathrm{SL}(2,\mathbb F_5)$ is perfect and nontrivial, so
$d_A(F_5)=0$ and $G(F_5)$ is not cyclic. On the other hand, $\ucw(F_5)=1$ by
\cite[Theorem~4.7]{JKRS21}, and $\ust(F_5)=1$ by the smooth bridge bound
\cite[paragraph before Theorem~4.7 and Remark~4.9]{JKRS21}. Since $G(F_5)$ is
not cyclic, $\algst(F_5)\ge1$. Combining this with $\algst\le\algcw\le\ucw$ from
\eqref{eq:known} and with $\algst\le\utop\le\ust$ from Proposition~\ref{thm:A},
we obtain
\[
 d_A(F_5)=0<1=\algst=\utop=\algcw=\ust=\ucw,\qquad \mu(F_5)=\beta(F_5)=2,
\]
where $\mu\ge2$ because the group is noncyclic and $\mu\le\beta\le2$ by
\cite[Propositions~4.1 and~4.2 of arXiv v2]{JP25}. This calculation is
independent of the topological unknotting theorem. The hypothesis of
Lemma~\ref{prop:perfect-residual}(iii) fails here, since $G(F_5)'$ is itself a
nontrivial perfect quotient. This is the case $B=I^*$, $n=1$ in the
classification recalled after Theorem~\ref{thm:B}.
\end{example}

\begin{example}[Miller--Powell family]\label{ex:MP-family}
Let $L$ be the $2$-knot obtained by doubling the right-band ribbon disk $D_2$
for the classical knot $9_{46}$, and write $L_m=L^{\#m}$ for $m\ge1$. Miller and
Powell show that $\ust(L_m)=m$. With their choice of deck generator, they obtain
\[
 A(L_m)\otimes_{\Z}\mathbb Q
 \cong \bigl(\mathbb Q[t^{\pm1}]/(t-2)\bigr)^m
\]
\cite[Example~5.4 and proof of Proposition~5.1, pp.~10--13 of arXiv v3]{MillerPowell19}. In the notation of this paper, their examples therefore satisfy
\[
 d_A(L_m)=a(L_m)=\algst(L_m)=\utop(L_m)=\ust(L_m)=m.
\]
Indeed, any $\Lambda$-generating set of $A(L_m)$ generates the rational module
over $\mathbb Q[t^{\pm1}]$. With their choice of deck generator, specializing at
$t=2$ gives $\mathbb Q^m$. Inverting the deck generator replaces the ideal
$(t-2)$ by $(2t-1)$, so one specializes at $t=1/2$ instead. In either case,
$d_A(L_m)\ge m$. Now $d_A\le a\le\algst\le\utop\le\ust=m$ by \eqref{eq:known}
and Proposition~\ref{thm:A}, independently of the topological unknotting
theorem. Thus the smooth and algebraic stabilization numbers can agree at
arbitrarily large values.
\end{example}

\section{Knot groups with finite commutator subgroup}\label{sec:finite}

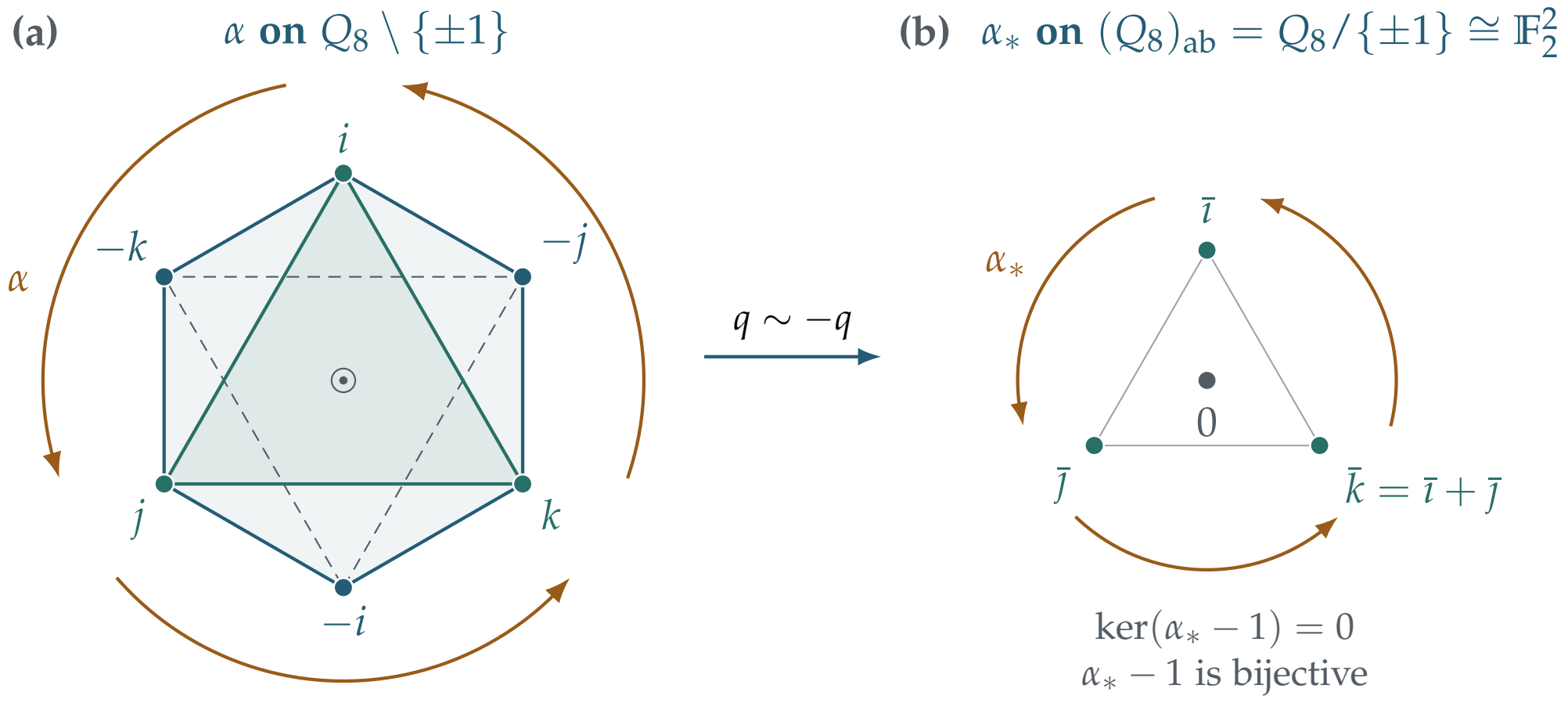
\begin{figure}[htbp]
\centering
\begin{tikzpicture}[manuscript diagram]
% ---------------- (a) the octahedron with vertices \pm i,\pm j,\pm k,
% viewed along the axis through i+j+k
\begin{scope}
\def\R{1.75}
\node[dpanel,anchor=west] at (-2.95,2.94) {(a)};
\node[dtitle] at (0.2,2.94) {$\alpha$ on $Q_8\setminus\{\pm1\}$};
\coordinate (I) at (90:\R);   \coordinate (mK) at (150:\R);
\coordinate (J) at (210:\R);  \coordinate (mI) at (270:\R);
\coordinate (K) at (330:\R);  \coordinate (mJ) at (30:\R);
% visible faces
\fill[diagblue!7] (I) -- (mK) -- (J) -- cycle;
\fill[diagblue!7] (J) -- (mI) -- (K) -- cycle;
\fill[diagblue!7] (K) -- (mJ) -- (I) -- cycle;
\fill[diagteal!15] (I) -- (J) -- (K) -- cycle;
% hidden edges of the back face
\draw[diaggray,thin,densely dashed] (mI) -- (mJ) -- (mK) -- cycle;
% visible edges
\draw[diagblue,thick,line join=round] (I) -- (mK) -- (J) -- (mI) -- (K) -- (mJ) -- cycle;
\draw[diagteal,thick,line join=round] (I) -- (J) -- (K) -- cycle;
% the rotation axis, pointing towards the viewer
\draw[diaggray,thin] (0,0) circle (0.1);
\fill[diaggray] (0,0) circle (0.035);
% vertices
\foreach \p/\lab/\a in {I/i/90,J/j/210,K/k/330}
  \node[ddot=diagteal,label={[text=diagteal,inner sep=2pt]\a:$\lab$}] at (\p) {};
\foreach \p/\lab/\a in {mI/-i/270,mJ/-j/30,mK/-k/150}
  \node[ddot=diagblue,label={[text=diagblue,inner sep=1.5pt]\a:$\lab$}] at (\p) {};
% the automorphism: rotation by 2\pi/3; each arc ends at its arrow tip
\foreach \s in {0,120,240} {
  \draw[diagamber,thick,-{Latex[length=2.2mm]}] ({\s+101}:{\R+0.79})
    arc[start angle={\s+101},end angle={\s+199},radius={\R+0.79}];}
\node[text=diagamber] at (163:\R+1.12) {$\alpha$};
\end{scope}
% ---------------- (b) the abelianization
\begin{scope}[xshift=7.3cm]
\def\rr{1.1}
\node[dpanel,anchor=west] at (-2.75,2.94) {(b)};
\node[dtitle,anchor=west] at (-2.05,2.94) {$\alpha_*$ on $(Q_8)_{\mathrm{ab}}=Q_8/\{\pm1\}\cong\mathbb F_2^2$};
\coordinate (a) at (90:\rr); \coordinate (b) at (210:\rr); \coordinate (c) at (330:\rr);
\draw[diaggray!55,thin] (a) -- (b) -- (c) -- cycle;
\node[ddot=diagteal,label={[text=diagteal]90:$\bar\imath$}] at (a) {};
\node[ddot=diagteal,label={[text=diagteal]210:$\bar\jmath$}] at (b) {};
\node[ddot=diagteal,label={[text=diagteal]330:$\bar k=\bar\imath+\bar\jmath$}] at (c) {};
\node[ddot=diaggray,label={[text=diaggray]below:$0$}] at (0,0) {};
\foreach \s in {0,120,240} {
  \draw[diagamber,thick,-{Latex[length=2mm]}] ({\s+106}:{\rr+0.5})
    arc[start angle={\s+106},end angle={\s+194},radius={\rr+0.5}];}
\node[text=diagamber] at (150:\rr+0.86) {$\alpha_*$};
\node[dnote,align=center] at (0.15,-2.3) {$\ker(\alpha_*-1)=0$\\$\alpha_*-1$ is bijective};
\end{scope}
\draw[darr,thick] (3.05,0.2) -- node[above,font=\footnotesize] {$q\sim -q$} (4.55,0.2);
\end{tikzpicture}
\caption{The quaternionic case of Theorem~\ref{thm:B}. (a) The central dot marks
the rotation axis through the faces $\{i,j,k\}$ and $\{-i,-j,-k\}$. Conjugation
$\alpha(q)=uqu^{-1}$ by $u=(1+i+j+k)/2$ acts by $i\mapsto j\mapsto k\mapsto i$
and permutes the negatives of these elements in the same cyclic order. (b)
Opposite vertices represent the same nonzero class. The central elements $\pm1$,
absent from (a), give the zero class in (b). Of all the rotations of the
octahedron, precisely the eight of order three make $\alpha_*-1$ invertible. For
the rotation shown, $g=i^{-1}\alpha(i)=-k$ and $\alpha(g)g^{-1}=j$ have order
four.}
\label{fig:q8}
\end{figure}

\begin{proof}[Proof of Theorem~\ref{thm:B}]
Write $G=G(F)=H\rtimes_\varphi\langle t\rangle$. By \eqref{eq:quotient} and
\eqref{eq:delta-kappa}, it suffices to find $h\in H$ with
\begin{equation}\label{eq:two-closures}
 \Ncl{\varphi}{\delta_h}=\Ncl{\varphi}{\kappa_h}=H.
\end{equation}
By Hillman's classification of finite commutator subgroups up to isomorphism \cite[Theorem~15.12, pp.~300--301]{Hil02},
\[
 H\cong B\times C_n,\qquad B\in\{1,\ Q_8,\ T_\ell^*\ (\ell\ge1),\ I^*\},\qquad\gcd(n,2|B|)=1,
\]
where $T_\ell^*=Q_8\rtimes\langle z\rangle$ with $|z|=3^\ell$ and $z$ acting by
$i\mapsto j\mapsto k\mapsto i$, and $I^*\cong\mathrm{SL}(2,5)$. Moreover,
$H_1(G)\cong\Z$, and the meridian $t$ normally generates $G$.

\emph{Step 1. Splitting of $\varphi$.} Since $\gcd(n,|B|)=1$, the subgroups
$B\times1$ and $1\times C_n$ consist, respectively, of the elements of order
dividing $|B|$ and those of order prime to $|B|$. Both are characteristic, so
$\varphi=\alpha\times\beta$ with $\alpha\in\Aut(B)$ and $\beta(c)=c^s$ for a
generator $c$ of $C_n$.

\emph{Step 2. The Kervaire condition.} As $G_{\mathrm{ab}}\cong\Z\oplus
H_{\mathrm{ab}}/(\varphi_*-1)H_{\mathrm{ab}}$ and $H_1(G)\cong\Z$, the
endomorphism $\varphi_*-1$ of the finite group
$H_{\mathrm{ab}}=B_{\mathrm{ab}}\oplus C_n$ is bijective. Thus $s-1$ is a unit
modulo $n$, and $\alpha_*-1$ is bijective on $B_{\mathrm{ab}}$.

\emph{Step 3. Reduction to $B$.} Suppose that $b\in B$ and $g=b^{-1}\alpha(b)$
satisfy
\begin{equation}\label{eq:factor}
 \Ncl{\alpha}{g}=\Ncl{\alpha}{\alpha(g)g^{-1}}=B,
\end{equation}
and put $h=(b,c)$. Then $\delta_h=(g,c^{s-1})$ and $\kappa_h=(\alpha(g)g^{-1},c^{(s-1)^2})$. Let $(x,y)$ be either of these elements. The order $r$ of $x$ divides $|B|$ and is prime to $n$, and $y$ generates $C_n$ by Step~2. Hence $(x,y)^n$ generates the same cyclic subgroup as $(x,1)$, and $(x,y)^r$ generates $1\times C_n$. Therefore $\Ncl{\varphi}{(x,y)}\supseteq(\Ncl{\alpha}{x}\times1)(1\times C_n)=H$, which proves \eqref{eq:two-closures}. It remains to find $b$ satisfying \eqref{eq:factor}.

\emph{Step 4. The four cases.} If $B=1$, take $b=1$. Then $n>1$ because
$H\neq1$.

If $B=Q_8$, the three nonzero vectors in $(Q_8)_{\mathrm{ab}}\cong\mathbb F_2^2$
correspond to the cyclic subgroups $\langle i\rangle$, $\langle j\rangle$, and
$\langle k\rangle$. By Step~2, $\alpha_*$ fixes no nonzero vector, so $\alpha$
permutes these three subgroups cyclically (Figure~\ref{fig:q8}). For any element
$x$ of order four, $x$ and $\alpha(x)$ therefore lie in distinct subgroups of
order four and together generate $Q_8$. The product $\alpha(x)x^{-1}$ also has
order four because its factors lie in distinct cyclic subgroups of order four.
Take $b=i$. Then $g=i^{-1}\alpha(i)$ is conjugate to $\alpha(i)i^{-1}$ and has
order four, as does $\alpha(g)g^{-1}$. Consequently, the $\alpha$-invariant
normal closure of each element is $Q_8$, which proves \eqref{eq:factor}.

If $B=T_\ell^*$, then $B'=Q_8$. Indeed, $B/Q_8$ is cyclic, while
$[z,i]=ji^{-1}=k$ and its $z$-conjugates generate $Q_8$. Thus $B$ is
solvable. Every element whose image generates $B_{\rm ab}$ normally
generates $B$, since the quotient by its normal closure is both
perfect and solvable. Let $\alpha_*$ act by multiplication by $a$ on
$B_{\rm ab}\cong C_{3^\ell}$. Take $b=z$. The images of $g$ and
$\alpha(g)g^{-1}$ are powers of the image of $z$ with exponents $a-1$
and $(a-1)^2$, respectively. Both exponents are units modulo $3^\ell$
by Step~2, proving \eqref{eq:factor}.

If $B=I^*$, then $B$ is perfect, with center $Z=\{\pm1\}$ and simple quotient
$Q=B/Z\cong A_5$. Every noncentral element $y\in B$ normally generates $B$.
Indeed, its normal closure $N$ satisfies $NZ=B$, so $B=[B,B]=[NZ,NZ]\subseteq
N$. Let $\bar\alpha$ be the automorphism of $Q$ induced by $\alpha$. If
$\bar\alpha=\mathrm{id}$, then $p\mapsto\alpha(p)p^{-1}$ is a homomorphism from
the perfect group $B$ to $Z$, so $\alpha=\mathrm{id}$. In that case, the
assignments $(b,c)\mapsto b$ and $t\mapsto1$ would define a surjection $G\to B$
that kills $t$, contradicting the fact that $t$ normally generates $G$. Hence
$\bar\alpha\neq\mathrm{id}$.

Put $d(p)=p^{-1}\bar\alpha(p)$ for $p\in Q$. The identity
$d(pq)=q^{-1}d(p)q\,d(q)$ shows that the subgroup $D$ generated by all $d(p)$ is
normal. It is nontrivial, so $D=Q$ by simplicity. If $\bar\alpha$ fixed every
$d(p)$, it would fix $D=Q$ pointwise. We may therefore choose $p$ with
$\bar\alpha(d(p))\neq d(p)$ and lift it to $b\in B$. The images of
$g=b^{-1}\alpha(b)$ and of $\alpha(g)g^{-1}$ in $Q$ are the nontrivial elements
$d(p)$ and $\bar\alpha(d(p))d(p)^{-1}$. Thus each of the two original elements
is noncentral and normally generates $B$. This proves \eqref{eq:factor}.

\emph{Step 5. Conclusion.} By Steps~3 and~4, imposing either $\delta_h=1$ or
$\kappa_h=1$ makes $G$ infinite cyclic. Thus $\algst(F)\le1$ and
$\algcw(F)\le1$. Both numbers are positive because $G$ is noncyclic. This
proves~(i).

For~(ii), recall that a solvable group has no nontrivial perfect quotient. Thus
Lemma~\ref{prop:perfect-residual}(iii) and part~(i) give $d_A(F)=\algst(F)=1$.
Since $B\times C_n$ is solvable exactly when $B$ is, this applies precisely when
$B\neq I^*$.
\end{proof}

\begin{remark}[Abstract semidirect products]
To find one pair of meridians for both relations in Theorem~\ref{thm:B}, we need
only the displayed decomposition of $H$, the equality $H_1(G)\cong\Z$, and
normal generation of $G$ by $t$. This argument applies to abstract semidirect
products satisfying these conditions, without the geometric restriction on the
automorphism of $I^*$. The extension concerns only normal generation.
\end{remark}

\begin{corollary}[Nakanishi index]\label{cor:finite-nakanishi}
For a knot with a finite nontrivial commutator subgroup, we have
\[
 d_A(F)=
 \begin{cases}
 0,& H\cong I^*,\\
 1,& \text{otherwise}.
 \end{cases}
\]
\end{corollary}
\begin{proof}
For $B\neq I^*$, the claim follows from Theorem~\ref{thm:B}(ii). For $B=I^*$,
the group $I^*$ is perfect, so $A(F)\cong C_n$ with the induced meridional
action. The module is zero when $n=1$ and is nonzero and cyclic when $n>1$.
Compare the module calculations in \cite[Proposition~23.47,
pp.~428--429]{JabQuandle26}.
\end{proof}

\begin{remark}[Meridional rank]\label{rem:rank}
The next proposition recovers the meridional-rank assertion of
\cite[Theorem~23.13 and Corollary~23.14, pp.~401--403]{JabQuandle26} for smooth
$2$-knots. The convention there replaces $\varphi$ by $\varphi^{-1}$, preserving
its order on $H/Z(H)$. For $T_k^*$, the representative in
\cite[Theorem~15.12]{Hil02} specifies the outer automorphism class. The action
of the marked meridian on $T_k^*/Z(T_k^*)$ may have order two or four, and we
must consider both cases \cite[Remarks~15.4 and~17.7]{JabQuandle26}. For twist
spins of $2$-bridge knots with nontrivial commutator subgroup,
$2\le\mu\le\beta\le2$ by \cite[Propositions~4.1 and~4.2 of arXiv v2]{JP25}.
\end{remark}

\begin{proposition}[Meridional rank]\label{prop:rank-finite}
Let $F$ be a $2$-knot whose commutator subgroup $H=G(F)'$ is finite and nontrivial, and let $\bar\varphi$ be the automorphism of $H/Z(H)$ induced by conjugation by a meridian. Then $\mu(F)=3$ if $\bar\varphi$ has order two, and $\mu(F)=2$ otherwise. In particular,
\[
 \mu(\tau^2T(3,4))=\beta(\tau^2T(3,4))=\mu(\tau^2T(3,5))=\beta(\tau^2T(3,5))=3.
\]
\end{proposition}

\begin{proof}
Write $G=G(F)$, $H=B\times C_n$, and $\varphi=\alpha\times\beta$ as in the proof
of Theorem~\ref{thm:B}, with $\beta(c)=c^s$. Given a family of meridians, invert
the negative ones and conjugate the entire family so that its first member
becomes $t$. Since $t^{h_i}=\delta_{h_i}t$, we have
\[
 \langle t,t^{h_1},\ldots,t^{h_r}\rangle=L\rtimes\langle t\rangle,
 \qquad
 L=\langle\varphi^j(\delta_{h_i}):1\le i\le r,\ j\in\Z\rangle .
\]
Indeed, conjugating $\delta_{h_i}$ by powers of $t$ gives all the generators of
$L$, and $t$ normalizes $L$. Taking kernels of the projection to $\Z$ shows that
the family generates $G$ exactly when $L=H$. Here we mean generation as a
subgroup.

To prove the upper bounds, choose $h_1$ with cyclic component $c$. The
corresponding component $c^{s-1}$ of $\delta_{h_1}$ generates $C_n$ by Step~2.
Since the two components of each orbit element have coprime orders, we can
separate them by taking powers. It remains to generate $B$.

If $\bar\varphi$ has order two and the group is generated by two meridians, then
$H/Z(H)$ is generated by the orbit of the image of a single $\delta_h$. Indeed,
$\varphi^2(h)=hz$ for some central $z$, so $\varphi(\delta_h)=\delta_h^{-1}z$.
The image of the orbit thus generates a cyclic group. A group that is cyclic
modulo its center is abelian, which would force $\bar\varphi$ to be trivial.
Hence at least three meridians are required in this case. Since $H\ne1$, at
least two are required in all cases.

For $B=1$, the argument for the cyclic factor suffices. For $B=Q_8$, the orbit
of the order-four relator in Step~4 generates $Q_8$. In the quaternionic case,
the induced action modulo the center has order three.

In the two remaining cases, put $Q=B/Z(B)$ and let $\pi\colon B\to Q$ be the
projection. Suppose that $\alpha$ induces conjugation by $g$ on $Q$, where $Q$
is normal in a group $S$ with $S'=Q$. Suppose also that $g$ and its conjugates
by $\pi(b_1),\ldots,\pi(b_r)$ generate $S$. Choose each $h_i$ so that its
$B$-component is $b_i$. Let $K$ be the projection of $L$ to $B$. Under the map
$G\to S$ sending $t$ to $g$, $B$ onto $Q$ by $\pi$, and $C_n$ to $1$, the chosen
meridians generate $S$. Thus $\pi(K)$ is normal in $S$ with cyclic quotient, and
$S'=Q$ forces $\pi(K)=Q$. Hence $B=KZ(B)$ and $B'=K'\le K$.

For $B=T_k^*$, a central element $uz^j$, $u\in Q_8$, acts trivially on
$(Q_8)_{\rm ab}$, so $3\mid j$ and then $u=\pm1$. Thus $Z(B)=\langle
-1,z^3\rangle$ and $Q\cong C_2^2\rtimes C_3\cong A_4$. Take $S=S_4$. Conjugation
identifies $S_4$ with $\Aut(A_4)$. Indeed, it realizes all permutations of the
four Sylow $3$-subgroups. An automorphism fixing each of these subgroups
preserves the permutation induced by each element of $A_4$. Since this action is
faithful, the automorphism is the identity. By Step~2 modulo three, the action
on $(A_4)_{\rm ab}=C_3$ is inversion. Hence $g$ is odd, either a transposition
or a four-cycle. Its order equals that of its conjugation action since
$C_{S_4}(A_4)=1$.

The three transpositions $(12),(23),(34)$ generate $S_4$, as do the two
four-cycles $(1234),(1243)$. The quotient of the four-cycles is a three-cycle,
so their subgroup has order divisible by twelve. It contains an odd permutation,
ruling out the unique subgroup of index two, $A_4$. In both cases we may choose
all conjugating elements in $A_4$, since the centralizer of $g$ contains the odd
permutation $g$ itself. We may therefore take $g$ as the first generator. The
preceding argument gives $Q_8=B'\le K$. The image of $K$ in $B/Q_8\cong C_{3^k}$
surjects modulo three since $\pi(K)=A_4$. Every proper subgroup of $C_{3^k}$ has
trivial image modulo three, so $K=B$.

For $B=I^*$, the restriction of $\varphi$ to $B$ is inner by \cite[Lemma~15.10
and Theorem~15.12]{Hil02}. Take $S=Q=A_5$. By Step~4, the conjugating element
$g$ is nontrivial. For order three, use $(123),(345)$. For order two, use
$(12)(34),(12)(35),(13)(25)$. In each list the elements are conjugate in $A_5$
and generate a transitive subgroup containing a three-cycle. Its order is
therefore divisible by fifteen. Simplicity rules out order thirty. A subgroup of
order fifteen would be cyclic, but $A_5$ has no element of order fifteen.

For order five, simplicity gives a conjugate of $g$ outside $\langle g\rangle$.
A subgroup of order $20$ is also impossible, since the nontrivial action
of $A_5$ on its three cosets would embed $A_5$ in $S_3$ by simplicity.
Thus a proper subgroup containing a five-cycle has order $5$ or $10$
and hence a unique Sylow $5$-subgroup.
Two such cycles from distinct Sylow subgroups therefore generate $A_5$.
In all cases $K=B$ since $B'=B$. This gives the upper bounds.

For the displayed twist spins, the classical double branched covers have groups
$T_1^*$ and $I^*$, respectively \cite[Lemma~1.1, the calculation after
Corollary~3.2 and Theorem~4.5]{Milnor75}. See also \cite[Remark~17.26,
p.~324]{JabQuandle26}. Both groups are noncyclic, and $t^2$ is central, so
$\mu\ge3$ by Corollary~\ref{cor:rank-bound}. The classical three-bridge
presentations give $\mu\le\beta\le3$ by \cite[Propositions~4.1 and~4.2 of arXiv
v2]{JP25}.
\end{proof}

\begin{remark}[Meridian independence and necessity of the geometric restriction]
Write $c_h(x)=hxh^{-1}$ for $h\in H$. Replacing $t$ by a positive meridian $t^h$
replaces $\varphi$ by $c_h^{-1}\varphi c_h$. Replacing $t$ by $t^{-1}$ inverts
the action. Both operations preserve the order on $H/Z(H)$. This argument
applies to conjugates of $t^{\pm1}$. It need not apply to an arbitrary normal
generator.

To see why the geometric restriction matters, use $\Aut(I^*)\cong S_5$
\cite[proof of Lemma~15.10, p.~300]{Hil02}. Let $\psi$ correspond to $(12)$ and
mark $I^*\rtimes_\psi\langle t\rangle$ by $t$. This group has abelianization
$\Z$ since $I^*$ is perfect, and $t$ normally generates it since some $\delta_h$
is noncentral and hence normally generates $I^*$. However, the projection
$I^*\to A_5$ together with $t\mapsto(12)$ gives a surjection onto $S_5$. All
conjugates of $t$ map to transpositions. Any set of transpositions generating
the symmetric group on five letters gives a connected graph on five vertices.
This graph has at least four edges. Thus three conjugates cannot generate this
marked group. Such an outer action is excluded for knot groups by
\cite[Lemma~15.10 and Theorem~15.12]{Hil02}.
\end{remark}

\begin{remark}[$2$-twist spins]\label{rem:rank-two}
Let $F$ be a $2$-knot with $\varphi^2=\mathrm{id}$. This includes every
$2$-twist spin. We need no finiteness assumption. Since
$\varphi(\delta_h)=\delta_h^{-1}$, we have $\langle
t,t^h\rangle=\langle\delta_h\rangle\rtimes\langle t\rangle$. Consequently,
$\mu(F)=2$ implies that $G(F)'$ is nontrivial and cyclic. Conversely, if
$H=G(F)'$ is nontrivial and cyclic, then $A(F)=H$ and Lemma~\ref{lem:typeK} says
that $h\mapsto\delta_h$ is an automorphism of $H$. For a generator $h$, the
element $\delta_h$ generates $H$, so $t$ and $t^h$ generate $G(F)$ and
$\mu(F)=2$. In particular, $\mu(\tau^2k)=2$ exactly when
$\pi_1(\Sigma_2^{\mathrm{cl}}(k))$ is nontrivial and cyclic. Compare the Coxeter
quotients used for even twist spins in \cite[Section~4.2]{JP25}. More generally,
Corollary~\ref{cor:rank-bound} gives $\mu(F)\ge1+\operatorname{rk}G(F)'$
whenever $\varphi^2=\mathrm{id}$.

For the two knots of Proposition~\ref{prop:rank-finite}, Theorem~\ref{thm:B}
gives $\algst=\algcw=1<2=\mu-1$, and $d_A(\tau^2T(3,4))=1$, while
$d_A(\tau^2T(3,5))=0$ because $I^*$ is perfect. The smooth bridge bound recalled
in Example~\ref{ex:tau5} gives $\ust\le2$ for both.
\end{remark}

\begin{remark}[The meridional rank is not a group invariant]\label{rem:rank-meridian}
Since the meridional automorphism of $I^*$ is inner \cite[Theorem~15.12]{Hil02},
every $2$-knot $F$ with $G(F)'\cong I^*$ has $G(F)\cong I^*\times\Z$. Indeed, if
$\varphi(h)=ghg^{-1}$ with $g\in H$, then $s=g^{-1}t$ commutes with $H$, so that
$G(F)=H\times\langle s\rangle$, and the meridian $t=gs$ corresponds to $(g,1)$.
In particular, $\tau^2T(3,5)$, $\tau^3T(2,5)$, and $\tau^5T(2,3)$ have
isomorphic groups. The corresponding images of $g$ in $A_5$ have orders $2$,
$3$, and $5$, respectively. Indeed, each order divides the corresponding prime
twist index and is greater than one by Step~4. Compare \cite[Theorem~16.7 and
Remark~23.15]{JabQuandle26}. Nevertheless, their meridional ranks are $3$, $2$,
and $2$ by Proposition~\ref{prop:rank-finite} and Remark~\ref{rem:rank}. Thus
$\mu$ depends on the meridian marking, whereas $d_A$ is unchanged in these
examples.
\end{remark}

\begin{remark}[Twist spins of torus knots]\label{rem:torus-twist}
Joseph and Pongtanapaisan ask whether $\mu(\tau^mk)<\mu(k)$ or
$\beta(\tau^mk)<\beta(k)$ can occur for $m\ne\pm1$ \cite[Question~1.1]{JP25}.
For a torus knot $k$, the answer is negative whenever $G(\tau^mk)'$ is finite
and nontrivial. Ordinary spins have torsion-free classical knot groups
\cite[Section~15.4]{Hil02}. For $|m|\ge2$ and coprime integers $2\le p<q$, the
cyclic branched cover of $T(p,q)$ is the Brieskorn manifold $\Sigma(p,q,|m|)$.
Its fundamental group is finite exactly when $1/p+1/q+1/|m|>1$ \cite[Lemma~1.1
and Sections~4, 6 and~7]{Milnor75}. In nondecreasing order, the three integers
must be $(2,2,r)$ with $r\ge2$ or $(2,3,r)$ with $3\le r\le5$. Retaining only
coprime pairs $p<q$ gives, up to mirror image,
\[
\begin{gathered}
 \tau^{\pm2}T(2,r)\ (r\ge3\ \text{odd}),\quad \tau^{\pm3}T(2,3),\quad \tau^{\pm4}T(2,3),\quad \tau^{\pm5}T(2,3),\\
 \tau^{\pm3}T(2,5),\quad \tau^{\pm2}T(3,4),\quad \tau^{\pm2}T(3,5).
\end{gathered}
\]
For either sign, the first five families satisfy $\mu\ge2$ because their groups
are noncyclic. In the last two cases, $t^2$ is central and the commutator
subgroup is noncyclic, so $\mu\ge3$ by Remark~\ref{rem:rank-two}. The closed
$p$-strand braid gives $\beta(k)\le p$ for $k=T(p,q)$. Combining
$\mu(\tau^mk)\le\mu(k)\le\beta(k)$ and
$\mu(\tau^mk)\le\beta(\tau^mk)\le\beta(k)$ \cite[Propositions~4.1 and~4.2 of
arXiv v2]{JP25} gives
\[
 \mu(\tau^mk)=\beta(\tau^mk)=\mu(k)=\beta(k)=p
\]
for every knot $\tau^mk$ in the list.
\end{remark}

\begin{example}[$2$-twist spins of $2$-bridge knots]\label{ex:tau2}
Let $k$ be a nontrivial $2$-bridge knot and $F=\tau^2k$. By
\cite[Section~6]{Zeeman65} and the lens-space description of the double branched
cover, $H\cong\pi_1(\Sigma_2^{\mathrm{cl}}(k)) \cong C_{\det k}$, where $\det
k>1$ is odd \cite[proof of Corollary~5.6]{JKRS21}. Since $H$ is abelian,
$\varphi-1$ is invertible by Lemma~\ref{lem:typeK}. Now
$(\varphi-1)(\varphi+1)=0$ since $t^2$ is central, so $\varphi$ acts by
inversion. For every generator $h$, both $\delta_h=h^{-2}$ and $\kappa_h=h^4$
generate $H$. Thus the same $h$ works for both relations in
Theorem~\ref{thm:B}(i). We have $d_A(F)=1$ and $\mu(F)=\beta(F)=2$ by
Remark~\ref{rem:rank}. The group is noncyclic, so $F$ is knotted. Hence
$\ucw(F)=1$ by \cite[Theorem~4.7]{JKRS21} and $\ust(F)=1$ by the smooth bridge
bound recalled in Example~\ref{ex:tau5}.
\end{example}

\begin{example}[A quaternionic pair]\label{ex:prism}
The preprint \cite{JabPrism7} constructs smooth fibered $2$-knots $K_+$ and $K_-$ in the standard $S^4$ with diffeomorphic exteriors and a common meridian-marked group
\[
 G_7=(Q_8\times C_7)\rtimes_\varphi\langle t\rangle,\qquad \varphi=\alpha^{-1}\times(c\mapsto c^{-1}),
\]
where $C_7=\langle c\rangle$ and $\alpha(i)=j$, $\alpha(j)=k$, $\alpha(k)=i$.
The inverse of $\alpha$ accounts for the convention $g\mapsto t^{-1}gt$ used
there. The fact that $K_\pm$ lie in the standard $S^4$ follows from
\cite[Section~2.1, equation~(2.1), Proposition~2.6, Theorem~8.1 and
Corollary~10.1(ii), pp.~4, 8, 35, 57]{JabPrism7}. The knots are inequivalent for
every choice of orientations by \cite[Corollary~9.17(i), p.~54, and Remark~9.19,
p.~56]{JabPrism7}.

For $h=(i,c)$, we obtain $\delta_h=(j,c^{-2})$ and $\kappa_h=(-k,c^4)$. Thus $h$
works for both relations in Theorem~\ref{thm:B}. The orbit of $\delta_h$
contains $(i,c^2)$ and $(k,c^{-2})$. Taking powers separates the coprime factors
and shows that $t$ and $t^h$ generate $G_7$. The module $A(K_\pm)\cong(C_2\times
C_2)\oplus C_7$ is generated over $\Lambda$ by the class of $\delta_h$, so
\[
 d_A=\algst=\algcw=1,\quad 1\le\utop\le3,\quad\mu=2\qquad\text{for both knots.}
\]
Using \cite{Conway26}, we obtain $\utop(K_\pm)=1$. The existence and
inequivalence of the knots depend on the preprint \cite{JabPrism7}. The
calculations use only the marked group and leave $\ust(K_\pm)$ and $\ucw(K_\pm)$
undetermined.
\end{example}

\begin{proposition}[Handle quotients in the prism family]\label{prop:prism-handle-quotients}
Let $F$ be a smooth $2$-knot with meridian-marked group
\[
 G(F)=(Q_8\times C_n)\rtimes_\varphi\langle t\rangle,\qquad
 \varphi=\alpha^{-1}\times(c\mapsto c^{-1}),
\]
where $n>1$ is odd, $C_n=\langle c\rangle$ and $\alpha(i)=j$, $\alpha(j)=k$, $\alpha(k)=i$. For a chord $h=(q,c^a)$, set $e=\gcd(n,a)$. Then
\[
 H/\Ncl{\varphi}{\delta_h}\cong H/\Ncl{\varphi}{\kappa_h}\cong
 \begin{cases}
 Q_8\times C_e,&q\in\{1,-1\},\\
 C_e,&q\notin\{1,-1\}.
 \end{cases}
\]
Among the $3(n+1)/2$ equivalence classes of coherent $1$-handles with unoriented
cores, exactly $\phi_{\rm E}(n)/2$ yield surfaces whose complements have
infinite cyclic fundamental group, where $\phi_{\rm E}$ denotes Euler's totient
function. By \cite[Theorem~1.1]{Conway26}, the torus obtained from each such
handle is topologically unknotted.
\end{proposition}

\begin{proof}
Put $b=q^{-1}\alpha^{-1}(q)$. Then $\delta_h=(b,c^{-2a})$ and
$\kappa_h=(\alpha^{-1}(b)b^{-1},c^{4a})$. For either relator $(u,v)$, its $n$th
and fourth powers generate $\langle u\rangle\times1$ and $1\times\langle
v\rangle$, respectively, since $|u|$ divides four and $|v|$ divides the odd
integer $n$. In both cases, $\langle v\rangle=\langle c^a\rangle$. If $q$ is
central, then $u=1$. Otherwise, both $b$ and $\alpha^{-1}(b)b^{-1}$ are
noncentral since $\alpha^{-1}$ cycles the three order-four subgroups. The orbit
of either element generates $Q_8$. Thus the two invariant normal closures
coincide and equal $D_q\times\langle c^a\rangle$, where $D_q=1$ for central $q$
and $D_q=Q_8$ otherwise. Taking quotients gives the formula.

Under the action of Remark~\ref{rem:finite-handle-count}, $\varphi^3$ changes
only the sign of $a$, $\varphi^4$ cycles the quaternion axes and fixes $a$, and
inversion composed with $\varphi^3$ inverts only $q$. Thus the three quaternion
orbits, represented by $1,-1,i$, pair independently with the $(n+1)/2$ sign
classes of $a$. This recovers the total count in \cite[Corollary~23.32, row
$P_n$, p.~417]{JabQuandle26}. By Lemma~\ref{lem:handles}, the complement group
is infinite cyclic exactly when $q$ is noncentral and $\gcd(n,a)=1$. Since the
modulus $n>1$ is odd, no unit equals its negative. This gives $\phi_{\rm
E}(n)/2$ classes. Each resulting torus is topologically unknotted by
\cite[Theorem~1.1]{Conway26}.
\end{proof}

For each knot in Example~\ref{ex:prism}, three of the twelve classes,
represented by $(i,c)$, $(i,c^2)$, and $(i,c^3)$, give tori whose complements
have infinite cyclic fundamental group. By \cite{Conway26}, these tori are
topologically unknotted. For the remaining nine classes, the commutator
subgroups of the complement groups are $Q_8\times C_7$ in two cases, $Q_8$ in
six, and $C_7$ in one. The count does not determine the smooth isotopy types of
the first three tori.

\begin{remark}[Limits of group-theoretic invariants]\label{rem:limits}
The group with its marked meridian determines $d_A$, $\algst$, $\algcw$, and
$\mu$. It also determines $\utop$ by \cite{Conway26}. These invariants therefore
agree for $K_+$ and $K_-$. These knots are Gluck twins \cite[Corollary~9.17,
p.~54]{JabPrism7}. Gluck reconstruction keeps the exterior and changes the
gluing on $S^2\times S^1$ by the rotation loop representing the generator of
$\pi_1(\mathrm{SO}(3))\cong C_2$ \cite[Section~6.1, p.~64]{Akbulut16}. It
preserves the circle coordinate and hence, with compatible orientations, the
positive meridian class. The sufficient criterion in \cite[Theorem~6.1,
p.~65]{Akbulut16} requires a spherical class of odd self-intersection in the
complement. Here $H_2(X_F;\Z)=0$ by Alexander duality.

The two knots in Plotnick's pair \cite{Plo83} also have isomorphic
meridian-marked groups. Put $K_1=\tau^5T(2,3)$ and let $K_2$ be the branched
twist spin given by the preimage of $K_1$ in the double cover branched over
$K_1$. The monodromy of the second knot is the square of the monodromy of $K_1$.
Since $2$ and $5$ are coprime, the ambient manifold is the standard smooth $S^4$
by Pao's theorem \cite[Section~16.3]{Hil02}, \cite[p.~1]{HofNic26}. Write
$H=\mathrm{SL}(2,\mathbb F_5)$,
$s=\left(\begin{smallmatrix}1&1\\0&1\end{smallmatrix}\right)$ and
$c_s(g)=sgs^{-1}$. The marked groups are $\Gamma_i=H\rtimes_{c_{s^i}}\langle
m_i\rangle$ \cite[Section~2, pp.~2--3]{HofNic26}. Conjugation by
$\left(\begin{smallmatrix}2&1\\0&1\end{smallmatrix}\right)$ in
$\mathrm{GL}(2,\mathbb F_5)$ induces an automorphism $\theta$ of $H$ with
$\theta(s)=s^2$. Thus $\theta c_s=c_{s^2}\theta$, so the assignments
$h\mapsto\theta(h)$ and $m_1\mapsto m_2$ define a meridian-preserving
isomorphism. As in Example~\ref{ex:tau5}, $d_A(K_2)=0$,
$\algst(K_2)=\algcw(K_2)=1$ and $\mu(K_2)=2$. We obtain $1\le\utop(K_2)\le3$,
with $\utop(K_2)=1$ using \cite{Conway26}. These calculations leave $\ust(K_2)$
and $\ucw(K_2)$ undetermined.

The exteriors are simple-homotopy equivalent as spaces
\cite[Theorem~A]{HofNic26}. No homotopy equivalence of pairs identifies the
exteriors together with their boundaries \cite[Corollary~5.4,
pp.~462--463]{Plo83}, \cite[Proposition~2.1]{HofNic26}.
\end{remark}

\section{Connected sums of \texorpdfstring{$2$}{2}-twist-spun torus knots}\label{sec:sums}

For $J_p$ as in Section~\ref{sec:intro}, Example~\ref{ex:tau2} gives
$G(J_p)'\cong C_p$ with $t$ acting by inversion. Thus
$A(J_p)\cong\Lambda/(p,t+1)$. For a connected sum, identify the positive
meridians with $t$ and put $H_i=G(F_i)'$. Then
\[
 G(F_1\#F_2)\cong G(F_1)*_{\langle t\rangle}G(F_2)
 \cong (H_1*H_2)\rtimes\langle t\rangle .
\]
The first isomorphism is the connected-sum formula
\cite[Section~14.3, pp.~270--271]{Hil02}. The second follows from
the two semidirect product presentations, with $t$ acting factorwise.
Projection onto $\langle t\rangle$ is the abelianization, so
$G(F_1\#F_2)'\cong H_1*H_2$. Abelianizing this kernel gives
$A(F_1\#F_2)\cong A(F_1)\oplus A(F_2)$ over $\Lambda$.

Both $\ust$ and $\ucw$ are subadditive under connected sum. For $\ust$, choose
the disks for the connected sum away from the feet of the handles. The
stabilized sum is the connected sum of the stabilized surfaces, and the sum of
two standard surfaces is standard.

For $\ucw$, choose a generic regular homotopy of each summand to $U_0$ with as
few Whitney moves as possible. The double-point preimages trace compact curves
in $S^2\times[0,1]$, including the tangencies at births and deaths. Their
projection to $S^2$ has measure zero, so it misses a closed disk $D$ with
nonempty interior. Apply isotopy extension to the restriction of the homotopy to
$D$ and compose with the inverse ambient isotopy to keep $D$ fixed. The images
of $S^2\setminus\operatorname{int}D$ over all times form a compact set disjoint
from the center of this disk. Thus a small coordinate ball about the center
meets the surface at every stage in the same flat disk with a fixed collar. Glue
the two punctured homotopies along these collars with the connected-sum
orientations and run them successively. No additional moves occur, and the final
sphere is $U_0\#U_0$.

\begin{lemma}\label{lem:bridge}
For $2$-knots $F_1,F_2$, $\beta(F_1\#F_2)\le\beta(F_1)+\beta(F_2)-1$.
\end{lemma}

\begin{proof}
Choose Morse positions that realize the two bridge numbers and have distinct
critical values and disjoint height ranges. Remove a cap at the highest maximum
of the lower summand and one at the lowest minimum of the upper summand. In
local Morse coordinates, each resulting circle bounds a standard disk in its
level set. Join the circles across the empty slab by the trace of an isotopy of
these unknotted circles, matching the orientations for the connected sum.
Smoothing in monotone collars creates no critical points. One minimum and one
maximum disappear, so this position has $\beta(F_1)+\beta(F_2)-1$ minima, giving
the upper bound.
\end{proof}

\begin{proposition}[Known values]\label{prop:sharp}
For an odd prime $p$ and $r\ge1$, the $2$-knot $F_{p,r}=J_p^{\#r}$ satisfies
\[
 d_A=\algst=\utop=\algcw=\ust=\ucw=r\qquad\text{and}\qquad \mu=\beta=r+1.
\]
\end{proposition}

\begin{proof}
The module $A(F_{p,r})\cong(\Lambda/(p,t+1))^r$ is an
$r$-dimensional vector space over $\mathbb F_p$ with $t$ acting as
$-1$. Thus $d_A=r$. Example~\ref{ex:tau2} and subadditivity give
$\ust\le r$ and $\ucw\le r$. By \eqref{eq:known} and
Proposition~\ref{thm:A},
\[
 r=d_A\le\algst\le\utop\le\ust\le r,\qquad
 r=\algst\le\algcw\le\ucw\le r .
\]
This argument is independent of the low-genus topological unknotting theorems
(compare \cite[proof of Proposition~5.4]{JKRS21}). Finally, $\beta(J_p)=2$, so
\eqref{eq:known} and repeated application of Lemma~\ref{lem:bridge} give
$r+1=\algcw+1\le\mu\le\beta\le2r-(r-1)=r+1$.
\end{proof}

Here $\mu$ and $\beta$ are $(-1)$-additive under connected sum within this
family. In general, meridional rank need not be $(-1)$-additive
\cite[Theorem~1.3 and Corollary~1.4]{JP25}. Compare also the Alexander-module
lower bounds for stabilization distance in \cite{MillerPowell19}.

For odd integers $3\le p<q$, the notation $K_{p,q}$ in
\cite[Section~5.2]{JKRS21} denotes the ordinary spin $S(T(2,p)\#T(2,q))\cong
S(T(2,p))\#S(T(2,q))$. Indeed, a separating disk meeting the knotted arc once
spins to a summing sphere. Miyazaki proved $\ust(K_{p,q})=1$ for
$q-p\in\{2,4,6\}$ and $\gcd(p,q)=1$ in the locally flat PL category \cite[Claim,
p.~79, and Remark~1, p.~81]{Miyazaki86}. For the application in the smooth
category, see \cite[Section~5.2, p.~23]{JKRS21}. For distinct odd primes $p,q$,
both $K_{p,q}$ and $J_{p,q}$ have $\ucw=2$ by \cite[Corollary~5.6]{JKRS21}.

The next proposition combines known Casson--Whitney and rank calculations with a
direct calculation using coprimality. The rank equality holds even when the
determinants coincide.

\begin{proposition}\label{prop:distinct-primes}
For distinct odd primes $p$ and $q$,
\[
 \begin{gathered}
 d_A(J_{p,q})=\algst(J_{p,q})=1,\qquad 1\le\utop(J_{p,q})\le2,\\
 \algcw(J_{p,q})=\ucw(J_{p,q})=2,\qquad \mu(J_{p,q})=\beta(J_{p,q})=3,
\end{gathered}
\]
and $\ust(J_{p,q})\in\{1,2\}$. By \cite{Conway26}, we also have
$\utop(J_{p,q})=1$.
\end{proposition}

\begin{proof}
By the Chinese remainder theorem,
$A(J_{p,q})\cong\Lambda/(p,t+1)\oplus\Lambda/(q,t+1)\cong\Lambda/(pq,t+1)$, so
$d_A=1$. The group is $(\langle a\mid a^p\rangle*\langle b\mid
b^q\rangle)\rtimes_\varphi\langle t\rangle$ with $\varphi(a)=a^{-1}$ and
$\varphi(b)=b^{-1}$. For $h=ab$, the relation $t=t^h$ is equivalent to
$\varphi(h)=h$, that is, $a^{-1}b^{-1}=ab$, which gives $a^2=b^{-2}$. The order
of this element divides both $p$ and $q$, so the element is trivial. Since $p$
and $q$ are odd, $a=b=1$. Hence $\algst=1$. The equality $\utop=1$ follows from
Proposition~\ref{thm:A} using \cite[Theorem~1.1]{Conway26}.

Since $D(J_p)=p$ and $D(J_q)=q$, the algebraic obstruction in the
proof of \cite[Theorem~1.5]{JKRS21} applies. See also
Corollary~\ref{cor:two-cw}. Thus
$2\le\algcw\le\ucw\le2$, where the upper bound follows from
Example~\ref{ex:tau2} and subadditivity, as in
\cite[Corollary~5.6]{JKRS21}. Now \eqref{eq:known} and
Lemma~\ref{lem:bridge} give
$3=\algcw+1\le\mu\le\beta\le\beta(J_p)+\beta(J_q)-1=3$.
Independently of \cite{Conway26}, Proposition~\ref{thm:A} and
subadditivity give $1=\algst\le\utop\le\ust\le2$.
\end{proof}

The chord $ab$ has syllable length two, so by Lemma~\ref{prop:odd-length} it
cannot have the form $\delta_w$. This is consistent with $\algcw(J_{p,q})=2$.
Parity alone does not prove the lower bound, since other chords have odd length.

The following comparison combines the known Casson--Whitney bounds with the
elementary calculation of the Alexander module. The lower bound comes from the
same one-relator obstruction as before.

\begin{corollary}\label{cor:alexander-not-cw}
For distinct odd primes $p$ and $q$, the $2$-knots $L_{p,q}=\tau^2T(2,pq)$ and
$J_{p,q}$ have isomorphic Alexander modules $\Lambda/(pq,t+1)$, but
$\algcw(L_{p,q})=1$ and $\algcw(J_{p,q})=2$. Thus even for $2$-knots with a
central meridian square and a nonzero finite Alexander module, the module does
not determine $\algcw$.
\end{corollary}

\begin{proof}
Apply Example~\ref{ex:tau2} to $T(2,pq)$. Its determinant is $pq$, so
$G(L_{p,q})'\cong C_{pq}$ with $t$ acting by inversion. Thus
$A(L_{p,q})\cong\Lambda/(pq,t+1)$ and Theorem~\ref{thm:B} gives
$\algcw(L_{p,q})=1$. Proposition~\ref{prop:distinct-primes} and its proof give
the same module and $\algcw(J_{p,q})=2$. In each group, conjugation by $t$ acts
by inversion on each cyclic factor. Its square is therefore the identity on the
commutator subgroup. Hence $t^2$ commutes with the commutator subgroup and with
$t$, so it is central.
\end{proof}

In particular, $d_A(J_{p,q})=1<2=\algcw(J_{p,q})$. The Alexander module cannot
detect this difference. The required lower bound comes from the nonabelian
one-relator obstruction in \cite[proof of Theorem~1.5]{JKRS21}. More explicitly,
for any chord $w\in C_p*C_q$, put $g=\delta_w$. Since $\varphi^2=\mathrm{id}$,
we have $\kappa_w=g^{-2}$ and $\varphi(g)=g^{-1}$. Hence the commutator subgroup
after imposing $[t,t^w]=1$ is
\[
 (C_p*C_q)/\langle\!\langle g^2\rangle\!\rangle_{C_p*C_q},
\]
where the ordinary normal closure is already $\varphi$-invariant. For $g=1$, the
quotient is the full free product. For $g\ne1$, it is nontrivial by Boyer's
theorem \cite{Boyer88} with exponent two. See \cite[Theorem~5.9, p.~23 of arXiv
v5]{Mannan13} for an alternative proof.

A $2$-knot $F$ is \emph{ribbon} if it can be obtained from an
$(n+1)$-component unlink of $2$-spheres by attaching $n$ disjoint
coherent $1$-handles for some $n\ge0$. The least such $n$ is the
\emph{fusion number} $\fus(F)$ \cite[Definition~4.1]{JKRS21}.

\begin{proposition}[Consequence of Hitt's obstruction]\label{prop:nonribbon}
If the Alexander module of a $2$-knot $F$ is finite and nonzero, then $F$ is not
ribbon. In particular, $\tau^2k$ is nonribbon for every nontrivial $2$-bridge
knot $k$. The knots $\tau^3T(2,3)$, $J_{p,q}$, and $K_\pm$ are also nonribbon.
\end{proposition}

Hitt's obstruction applies when $H_1(\widetilde X_F;\Z)=A(F)$ has nonzero
$\Z$-torsion \cite[Remark~(2) after Theorem~5, p.~295]{Hitt79}. Every nonzero
finite module has such torsion. For $\tau^2k$ and $\tau^3T(2,3)$, the Alexander
modules have orders $\det k$ and $4$, respectively \cite[Remarks~(3)--(4),
pp.~295--296]{Hitt79}. For $J_{p,q}$, the order is $pq$ by
Proposition~\ref{prop:distinct-primes} and its proof. For $K_\pm$, it is
$4\cdot7=28$ by Example~\ref{ex:prism}.

Cochran \cite{Cochran83} proved that nontrivial twist spins $\tau^nk$ with
$|n|\ge2$ are nonribbon. Ordinary spins are ribbon \cite[paragraph preceding
Lemma~4.5]{JKRS21}. Thus the fusion bounds $\ust\le\fus$
\cite[Lemma~1]{Miyazaki86}, \cite[Figure~16 and the accompanying
discussion]{JKRS21} and $\ucw\le\fus$ \cite[Theorem~1.4]{JKRS21} do not apply to
the nonribbon examples. The estimates above give $\ust(J_{p,q})\in\{1,2\}$ but
do not distinguish between the two possibilities.

\begin{remark}[Doubly arc-standard regular homotopies]\label{rem:doubly-arc-standard}
Consider a regular homotopy from a $2$-knot to $U_0$ given by $r$ finger moves
followed by $r$ Whitney moves. On the intermediate immersed sphere $\Sigma$, let
$V_1,\ldots,V_r$ be the clean, framed Whitney disks that undo the finger moves
and $W_1,\ldots,W_r$ the disks that give $U_0$. The homotopy is \emph{doubly
arc-standard} if the disks can be indexed so that $\partial V_i=\partial W_i$ as
subsets of $\Sigma$ simultaneously for all $i$ \cite[Remark~4.3]{JKRS21},
\cite[Section~7]{Dukes26}. Within each system, the disks are pairwise disjoint.
Disks in different systems may intersect in their interiors, and the definition
places no condition on how their framings compare \cite[Remark~7.1]{Dukes26}.

Joseph, Klug, Ruppik, and Schwartz asked whether the existence of such a
homotopy characterizes ribbon $2$-knots \cite[Section~7, Question~(2)]{JKRS21}.
Dukes proves that every $K$ with $\ucw(K)=1$ admits such a homotopy of length
one and gives the nonribbon example $\tau^2T(2,3)$ \cite[Corollaries~1.1
and~1.2]{Dukes26}. The same conclusion holds for every nontrivial twist spin
$\tau^mk$ of a $2$-bridge knot with $|m|\ge2$, by \cite[Theorem~4.7]{JKRS21} and
\cite{Cochran83}. For $\tau^2k$ and $\tau^3T(2,3)$,
Proposition~\ref{prop:nonribbon} also rules out the ribbon property. If
$\ucw(E_0)=1$, then $E_0$ is a composite example by Example~\ref{ex:E0}(c).
Compare Corollary~\ref{cor:dichotomy}. The length-one argument does not directly
extend to longer homotopies \cite[Remark~7.2]{Dukes26}.
\end{remark}

\section{Coprime monodromy}\label{sec:coprime}

The proof below refines the product-chord argument in \cite[proof of
Theorem~6.2]{JKRS21}. As in that argument, we use coprimality to isolate the
factors. Here we allow the individual quotients to be nontrivial.

\begin{proof}[Proof of Theorem~\ref{thm:C}]
Let $K$ be the normal closure in $H$ of $N_1\cup\cdots\cup N_r$. Then
$H/K\cong(H_1/N_1)*\cdots*(H_r/N_r)$ by the universal property of free products,
and $K$ is $\psi$-invariant. In $H/K$, the induced automorphism $\psi$ fixes the
image of each $u_i$ and hence the image of their product $w$. Thus $N\subseteq
K$.

Conversely, in $\bar H=H/N$, the automorphism induced by $\psi$ fixes the image of $w$, so $\psi^\ell(w)=w$ in $\bar H$ for all $\ell\in\Z$. Fix $i$ and put $M_i=\prod_{j\neq i}m_j$. Since $\psi_j^{M_i}=\mathrm{id}$ for $j\neq i$,
\[
 u_1\cdots u_{i-1}\,\psi_i^{M_i}(u_i)\,u_{i+1}\cdots u_r=u_1\cdots u_r\qquad\text{in }\bar H,
\]
so cancellation gives $\psi_i^{M_i}(u_i)=u_i$ in $\bar H$.
The image of $u_i$ is fixed by both $\bar\psi^{M_i}$ and
$\bar\psi^{m_i}$, where $\bar\psi$ is the induced automorphism of
$\bar H$. Since $\gcd(M_i,m_i)=1$, B\'ezout's identity shows that
$\bar\psi$ fixes this image. Thus $\psi_i(u_i)u_i^{-1}\in N\cap H_i$.
The latter subgroup is normal in $H_i$ and invariant under
$\psi_i^{\pm1}$, so it contains $N_i$. This holds for every $i$,
giving $K\subseteq N$ and hence $K=N$.

In the geometric setting, killing $[t,w]$ in $H\rtimes_\psi\langle t\rangle$
imposes $\psi(w)=w$, so by Lemma~\ref{lem:handles} the fundamental group of the
complement after attachment is $(H/N)\rtimes\Z$. A free product is trivial if
and only if every factor is trivial.
\end{proof}

In particular, if every $u_i$ satisfies $\Ncl{\psi_i}{\psi_i(u_i)u_i^{-1}}=H_i$,
then attaching the handle with chord $w=u_1\cdots u_r$ gives a surface whose
complement has fundamental group $\Z$.

\begin{proposition}[Commutativity quotient for a product chord]\label{prop:coprime-cw-quotient}
In the setting of Theorem~\ref{thm:C} with $r=2$, put $M_i=\Ncl{\psi_i}{\kappa_{u_i}}$ and $Q_i=H_i/M_i$, using the action $\psi_i$ on $H_i$. Bars denote images in $Q_i$. Then
\[
 H/\Ncl{\psi}{\kappa_{u_1u_2}}\cong (Q_1*Q_2)/\langle\!\langle[\bar\delta_{u_1},\bar\delta_{u_2^{-1}}]\rangle\!\rangle.
\]
In particular, if both groups $Q_i$ are trivial, then the product chord kills
$H$. The extra commutator cannot generally be omitted.
\end{proposition}
\begin{proof}
Work in $H\rtimes_\psi\langle t\rangle$ and put $x=t^{u_1}$, $y=t^{u_2^{-1}}$.
Conjugating $\kappa_{u_1u_2}$ by $u_2$ gives $[y,x]$. In the quotient by this
relation, $x$ and $y$ commute. Since $x^{m_1}=t^{m_1}$ and $y^{m_2}=t^{m_2}$,
each element commutes with both powers of $t$. By coprimality, each therefore
commutes with $t$. Thus
\[
 [t,x]=\kappa_{u_1}=1,\qquad
 [t,y]=u_2\kappa_{u_2}^{-1}u_2^{-1}=1 .
\]
It follows that $\Ncl{\psi}{\kappa_{u_1u_2}}$ contains both $M_i$.

We may therefore first kill $M_1$ and $M_2$, obtaining $(Q_1*Q_2)\rtimes\langle
t\rangle$. Now $x=\bar\delta_{u_1}t$ and $y=\bar\delta_{u_2^{-1}}t$, and $t$
fixes both coefficients by conjugation. Thus $[y,x]$ is the inverse of the
commutator in the statement. Its ordinary normal closure in $Q_1*Q_2$ is already
invariant under $t$. Taking the kernel of the projection to $\Z$ gives the
formula. If neither coefficient is the identity, their commutator is a reduced
word of length four.
\end{proof}

\begin{example}[A nontrivial extra commutator]
For $\tau^2T(3,5)$ and $\tau^3T(2,5)$, take the representatives $g_1,g_2$ of the
meridional actions on $I^*\cong\mathrm{SL}(2,\mathbb F_5)$ from
Table~\ref{tab:sl25-witnesses}. Their images in $A_5$ have orders two and three,
respectively. In $A_5$, all elements of each of these orders are conjugate, so
Remark~\ref{rem:rank-meridian} justifies these choices. With these
representatives, we choose the chords $u_1,u_2$ as follows.
\[
 g_1=\begin{pmatrix}2&0\\1&-2\end{pmatrix},\quad u_1=\begin{pmatrix}0&1\\-1&1\end{pmatrix},\qquad
 g_2=\begin{pmatrix}0&2\\2&1\end{pmatrix},\quad u_2=\begin{pmatrix}0&1\\-1&0\end{pmatrix}.
\]
The nonscalar matrices satisfy $g_1^2=g_2^3=-I$, so the automorphisms $\psi_i(x)=g_i xg_i^{-1}$ have orders two and three, respectively. Direct multiplication gives
\[
 \delta_{u_1}=\begin{pmatrix}1&1\\-2&-1\end{pmatrix},\quad \kappa_{u_1}=-I,\qquad
 \delta_{u_2}=\begin{pmatrix}0&-2\\-2&-1\end{pmatrix},\quad \kappa_{u_2}=I.
\]
Indeed, $\delta_{u_1}^2=-I$ and $\psi_1$ inverts $\delta_{u_1}$, whereas
$\delta_{u_2}=-g_2$ has order three and is fixed by $\psi_2$. This gives the
displayed values of $\kappa$. Thus $Q_1\cong A_5$ and $Q_2=I^*$. Also,
$\delta_{u_2^{-1}}=\delta_{u_2}$ since $u_2^{-1}=-u_2$.

The map $A_5*I^*\to A_5$ that restricts to the identity on the first factor and
the central quotient on the second sends the two coefficients to elements of
orders two and three. They cannot commute since $A_5$ has no element of order
six. Hence this map does not factor through the quotient in
Proposition~\ref{prop:coprime-cw-quotient}. There are only finitely many
homomorphisms $A_5*I^*\to A_5$, and only a proper subset of them factor through
the quotient. Thus the quotient and the free product are not isomorphic.
\end{example}

\begin{remark}\label{rem:coprime-needed}
For $J_p\#J_p$, put $H=C_p*C_p$ and denote the generators of the factors by
$a,b$. The equality for the chord $ab$ imposes $b^2=a^{-2}$. Raising both sides
to $(p+1)/2$ gives $b=a^{-1}$. The resulting quotient of $H$ is exactly $C_p$,
since the assignments $a\mapsto c$ and $b\mapsto c^{-1}$ define an equivariant
surjection onto $C_p=\langle c\rangle$ with the inversion action. The complement
group after attachment is therefore $C_p\rtimes\Z$. The factorwise quotient in
Theorem~\ref{thm:C} would instead give the trivial quotient of $H$.

The maximum formula can also fail without coprimality. For distinct odd primes
$p,q$, Proposition~\ref{prop:distinct-primes} gives
$\algcw(J_{p,q})=2>\max\{\algcw(J_p),\algcw(J_q)\}=1$, even though
$\algst(J_{p,q})=1$.
\end{remark}

\begin{proof}[Proof of Corollary~\ref{thm:D}]
The meridian-preserving retractions give the lower bounds for $\algst$ and
$\algcw$. For either invariant, choose minimizing families, pad the shorter one
with copies of $1$, and pair the chords as in the statement. Each relation for a
product chord implies both corresponding relations in the factors, by
Theorem~\ref{thm:C} for equalities and
Proposition~\ref{prop:coprime-cw-quotient} for commutativity relations. Together
the product relations kill both factors of $G(F_1)'*G(F_2)'$. This also covers
the empty family, when both factors are trivial. Compare \cite[Proposition~5.3
and proof of Theorem~6.2]{JKRS21}.

Put $g=\max_i\algst(F_i)$. By \cite{Conway26} and Proposition~\ref{thm:A},
$\utop$ agrees with $\algst$ on each summand and on their sum. Without the first
of these results, the same maximum formula still holds for $g=0$ and $g\ge3$.
Indeed, the sum and any summand attaining $g$ have $\utop=g$, and for $g\ge3$
each remaining summand has $\utop\le\max\{\algst(F_i),3\}\le g$.

Put $A_i=A(F_i)$. Projecting $A_1\oplus A_2$ onto each summand gives the lower
bound for $d_A$. Let $m_i$ be the monodromy orders. In
$\Lambda/(t^{m_1}-1,t^{m_2}-1)$, the unit $t$ satisfies $t=t^{xm_1+ym_2}=1$ for
integers $x,y$ with $xm_1+ym_2=1$. Since each $t^{m_i}-1$ is divisible by $t-1$,
we obtain $(t^{m_1}-1,t^{m_2}-1)=(t-1)$. Hence $\Ann A_1+\Ann A_2$ contains
$t-1$ since $t^{m_i}-1$ annihilates $A_i$. It also contains an annihilator $f_1$
of $A_1$ with $f_1(1)=1$ by Lemma~\ref{lem:typeK}. Since $f_1-1\in(t-1)$, the
two annihilator ideals are comaximal.

Choose $\epsilon_1\in\Ann A_2$ and $\epsilon_2\in\Ann A_1$ with
$\epsilon_1+\epsilon_2=1$. Pair the generators $a_j,b_j$ from minimal generating
sets of the two modules, padding the shorter list with zeros to length $\max_i
d_A(F_i)$. These pairs generate the direct sum since
$\epsilon_1(a_j,b_j)=(a_j,0)$ and $\epsilon_2(a_j,b_j)=(0,b_j)$.
\end{proof}

\begin{remark}[Comparison with classical knots]\label{rem:classical-sums}
\begin{enumerate}[label=\textup{(\alph*)},leftmargin=2.2em]
\item The group of $F_1\#F_2$ retracts onto each summand group by a map
preserving the meridian. Hence $\iota(F_1\#F_2)\ge\max\{\iota(F_1),\iota(F_2)\}$
for $\iota\in\{d_A,\algst,\algcw,\mu\}$. For $\mu$, see \cite[Proposition~4.5 of
arXiv v2]{JP25}, which also gives $\mu(F_1\#F_2)\le\mu(F_1)+\mu(F_2)-1$.

For a classical knot, let $u_a$ be the least number of crossing changes needed
to obtain a knot with Alexander polynomial one, and let $-k$ denote the mirror
of $k$ with reversed orientation. Borodzik and Politarczyk found
$u_a(T(2,5)\#{-T(2,3)})=1$ although $u_a(T(2,5))=2$ \cite[Theorem~1.2 and
Example~7.24]{BP26}.
\item The comaximality argument for $d_A$ in the proof of Corollary~\ref{thm:D}
has a classical counterpart. A connected sum of two knots with nonzero cyclic
Alexander modules has a cyclic Alexander module if and only if the two Alexander
polynomials generate $\Lambda$ \cite[Proposition~7.20]{BP26}. Since
$A(S(k))\cong A(k)$ for the spin of a classical knot $k$ \cite{Artin25}, the
criterion also decides whether $d_A=1$ for the spin of such a connected sum. For
three summands, Corollary~\ref{cor:spun} uses pairwise comaximality of the
Alexander polynomials in the same way. In Corollary~\ref{thm:D}, comaximality
follows from the coprimality of the monodromy orders, since $t^{m_i}-1\in\Ann
A(F_i)$ and Lemma~\ref{lem:typeK} applies.
\end{enumerate}
\end{remark}

\begin{corollary}\label{cor:twist}
Let $k_1,k_2$ be nontrivial classical knots, let $m,n\ge2$ be coprime, and let
$E=\tau^mk_1\#\tau^nk_2$. Then
$\iota(E)=\max\{\iota(\tau^mk_1),\iota(\tau^nk_2)\}$ for
$\iota\in\{d_A,\algst,\algcw\}$. The same formula holds for $\utop$ under the
conditions in Corollary~\ref{thm:D}. Moreover,
$\algcw(E)\le\max\{\mu(k_1),\mu(k_2)\}-1$.
\end{corollary}

\begin{proof}
The meridian powers $t^m$ and $t^n$ are central in their respective
summand groups \cite[Section~14.4, p.~272]{Hil02}. Hence the
monodromy orders divide $m$ and $n$, respectively, and are coprime.
Apply Corollary~\ref{thm:D}. The bound follows from
$\algcw(\tau^jk)\le\mu(\tau^jk)-1\le\mu(k)-1$ by \eqref{eq:known}
and \cite[Proposition~4.2 of arXiv v2]{JP25}.
\end{proof}

For nontrivial $2$-bridge knots $k_1,k_2$, we have $\mu(E)=2$ \cite[Lemma~4.6 of
arXiv v2]{JP25}. Thus $G(E)$ is noncyclic and
$1\le\algst(E)\le\algcw(E)\le\mu(E)-1=1$. We also have $\ust(E),\ucw(E)\le2$ by
\cite[Corollary~6.6, p.~26]{JKRS21}. Consequently, $1\le\utop(E)\le2$. By
\cite[Theorem~1.1]{Conway26}, we obtain $\utop(E)=1$.

\begin{example}[The knot $E_0$]\label{ex:E0}
Let $E_0=\tau^2T(2,3)\#\tau^3T(2,3)$. The commutator subgroup of the knot group
of $\tau^2T(2,3)$ is $C_3=\langle a\rangle$, with the meridian acting by
inversion. For $\tau^3T(2,3)$, the commutator subgroup is
$\pi_1(\Sigma_3^{\mathrm{cl}}(T(2,3)))\cong Q_8$ \cite[Lemma~15.9 and the
paragraph after Theorem~15.12]{Hil02}, with the meridian permuting $i,j,k$
cyclically. Thus $G(E_0)'=C_3*Q_8$, and the monodromy orders $2$ and $3$ are
coprime.
\begin{enumerate}[label=\textup{(\alph*)},leftmargin=2.2em]
\item \emph{Alexander module.} The module
$A(E_0)\cong\Lambda/(3,t+1)\oplus\Lambda/(2,t^2+t+1)$ has underlying abelian
group $C_3\oplus C_2^2$ of order $12$. The class of $ai$ generates the
$\Lambda$-module, so $d_A(E_0)=1$. On $C_3$, we have $t\bar a=-\bar a$. On
$(Q_8)_{\mathrm{ab}}$, with basis $\bar i,\bar j$, we have $t\bar i=\bar j$ and
$t\bar j=\bar k=\bar i+\bar j$, so $\bar i$ generates and is killed by $2$ and
by $t^2+t+1$. The ideals are comaximal since they contain $3$ and $2$,
respectively. Thus $(\bar a,\bar i)$ generates the direct sum by the Chinese
remainder theorem.
\item \emph{A chord for both relations.} For $w=ai$, the relators in the two
factors are $\delta_a=a^{-2}=a$, $\kappa_a=a$, $\delta_i=-k$, and $\kappa_i=j$.
Each quaternionic relator has order four, and its orbit generates $Q_8$
(Figure~\ref{fig:q8}). Theorem~\ref{thm:C} therefore gives a torus $T_w$ with
$\pi_1(S^4\setminus T_w)\cong\Z$. Proposition~\ref{prop:coprime-cw-quotient}
shows that the commutativity relation for the same chord also suffices. Thus
$\algst(E_0)=\algcw(E_0)=1$. The bounds for $E$ give $1\le\utop(E_0)\le2$. By
\cite{Conway26}, we obtain $\utop(E_0)=1$.

The same chord gives a meridional generating pair. Conjugating
$\langle t,t^{ai}\rangle$ by $i$ gives
$\langle x,y\rangle$ with $x=t^a$ and $y=t^{i^{-1}}$. Now
$x^2=t^2$ and $y^3=t^3$, so $t=y^3x^{-2}$. Hence this subgroup
contains $xt^{-1}=a$ and $yt^{-1}=-k$. The $t$-orbit of $-k$
generates $Q_8$, proving $\langle t,t^w\rangle=G(E_0)$.

Thus $\mu(E_0)=2$, and each summand also has meridional rank two. By
Lemma~\ref{lem:bridge} and \cite[Propositions~4.1 and~4.2 of arXiv v2]{JP25},
$2\le\beta(E_0)\le3$. This realizes the numerical case $p_1=p_2=q=2$ of
\cite[Theorem~1.3]{JP25}. For questions about minimal Wirtinger presentations
and the equality of bridge number and meridional rank in these examples, see
\cite[Question~4.11 and Conjecture~4.12 of arXiv v2]{JP25}. Our argument leaves
the bridge number undetermined.
\item \emph{Ribbon property.} By~(a) and Proposition~\ref{prop:nonribbon}, $E_0$
is not ribbon.
\item \emph{Smooth invariants.} We have $1\le\ust(E_0)\le2$ and
$1\le\ucw(E_0)\le2$ \cite[Corollary~6.6]{JKRS21}. Kanenobu \cite{Kan96} asked
whether the specific sums in his construction have stabilization number one. For
the extension to coprime twist indices, see \cite[Question~6.1 and
Remark~6.3]{JKRS21}.

By Proposition~\ref{thm:A}, $\ust(E_0)=1$ exactly when some $T\in\mathcal
S_1(E_0)$ is smoothly unknotted. Equivalently, $\ust(E_0)=2$ exactly when every
such torus, including $T_w$, is smoothly knotted. Since each summand has
stabilization number one, the proof of \cite[Lemma~6.5, pp.~25--26]{JKRS21}
gives a smooth ambient isotopy from $T\# U_1$ to $U_2$ for every such $T$. For
the torus obtained from Kanenobu's relation, the authors of \cite[Remark~4.10 of
arXiv v2]{JP25} discuss whether this further stabilization can reduce the
minimum number of local minima.

By \cite[Theorem~1.1]{Conway26}, every such $T$ is topologically unknotted
regardless of the value of $\ust(E_0)$. For the smooth question, see
\cite{JuhaszPowell24}. Either a smooth isotopy of $T_w$ to $U_1$ or the equality
$\ucw(E_0)=1$ would give $\ust(E_0)=1$, the latter by \cite[Theorem~1.2]{JKRS21}
with the correction in \cite[Theorem~1]{Dukes26}.
\end{enumerate}
\end{example}

\begin{corollary}\label{cor:dichotomy}
Either $\ucw(E_0)=2>1=\algcw(E_0)$, or $E_0$ is a $2$-knot with Casson--Whitney number one that is the connected sum of two $2$-knots with noncyclic groups.
\end{corollary}

\begin{proof}
By Example~\ref{ex:E0}, $\algcw(E_0)=1$ and $\ucw(E_0)\in\{1,2\}$. The summands $\tau^2T(2,3)$ and $\tau^3T(2,3)$ have the nontrivial commutator subgroups $C_3$ and $Q_8$, so their groups are not cyclic.
\end{proof}

In \cite[Section~7]{JKRS21}, the last part of Question~(1) asks whether
$\ucw=\algcw$ for all $2$-knots. Question~(5) asks whether every knot of
Casson--Whitney number one is algebraically prime, meaning that in every
connected-sum decomposition at least one summand has group $\Z$. By
Corollary~\ref{cor:dichotomy}, these two assertions cannot both hold. If
$\ucw(E_0)=2$, the equality fails and Question~\ref{q:main}(b) has an
affirmative answer. If $\ucw(E_0)=1$, the knot is algebraically composite. The
same dichotomy holds for the sums in Corollary~\ref{cor:twist} with nontrivial
$2$-bridge knots $k_1,k_2$, since both summand groups are noncyclic.

\section{A norm identity and branched-cover quotients}\label{sec:norm}

For a $2$-knot $F$, write $G=G(F)=H\rtimes_\varphi\langle t\rangle$, where
$H=G'$ and $\varphi(h)=tht^{-1}$. Recall that $\delta_h=h^{-1}\varphi(h)$ and
$\kappa_h=\varphi(\delta_h)\delta_h^{-1}$. The following telescoping identity
eliminates one generator from each list of meridional translates. This
elimination already occurs in the Reidemeister--Schreier proof of
\cite[Proposition~6, pp.~534--535]{KanenobuMarumoto97}. We record its
consequences for invariant normal closures.

\begin{lemma}[Norm identity]\label{lem:norm}
Let $F$ be a $2$-knot and suppose that $t^m$ is central in $G(F)$ for some $m\ge1$. Then $\varphi^m=\mathrm{id}_H$ and
\begin{equation}\label{eq:norm}
 \prod_{j=0}^{m-1}\varphi^j(\delta_h)=h^{-1}\varphi^m(h)=1\qquad (h\in H),
\end{equation}
where the factors are ordered by increasing index. The identity has two
consequences.
\begin{enumerate}[label=\textup{(\roman*)},leftmargin=2.2em]
\item The normal closure of $\delta\in[1]_\varphi$ in $G$ equals the normal
closure in $H$ of $\{\varphi^j(\delta):0\le j<m-1\}$. For $m=1$, this generating
set is empty and $\delta=1$. For $m=2$, we have $\varphi(\delta)=\delta^{-1}$
and $\kappa_h=\delta_h^{-2}$.
\item If $[t,t^h]=1$ holds in a quotient of $G$, then the image of $\delta_h$
commutes with the image of $t$ and has order dividing $m$. Indeed, $t^m$ remains
central in every quotient.
\end{enumerate}
\end{lemma}

\begin{proof}
Centrality gives $\varphi^m=\mathrm{id}$. The consecutive factors
$\varphi^j(h)^{-1}\varphi^{j+1}(h)$ telescope in the indicated order. The normal
closure of $\delta$ in $G$ is the normal closure in $H$ of the list
$\varphi^j(\delta)$, $0\le j<m$. Its last entry is the inverse of the ordered
product of its predecessors, including the empty product for $m=1$. This
proves~(i). For~(ii), the relation $[t,t^h]=1$ makes the image of $\delta_h$
commute with the image of $t$, so \eqref{eq:norm} gives $\delta_h^m=1$ in the
quotient. The argument works in any $L\rtimes_\rho\langle t\rangle$ with
$\rho^m=\mathrm{id}$, in particular for $m\ge2$ in the group $\widehat G_m$ of
Lemma~\ref{lem:branched}.
\end{proof}

The norm identity also gives a bound on the number of meridians needed to generate the knot group.

\begin{corollary}[Meridional rank and the rank of the commutator subgroup]\label{cor:rank-bound}
Let $F$ be a $2$-knot such that $t^m$ is central in $G(F)$ for some $m\ge2$.
Write $\operatorname{rk}\Gamma$ for the rank of a group $\Gamma$, that is, the
least number of elements needed to generate it. Then
\[
 \operatorname{rk}G(F)'\le(m-1)\bigl(\mu(F)-1\bigr).
\]
In particular, let $F=\tau^{m_1}k_1\#\cdots\#\tau^{m_n}k_n$ with nontrivial classical knots $k_i$ and $|m_i|\ge2$, and put $M=\operatorname{lcm}(|m_1|,\dots,|m_n|)$. Then
\[
 \mu(F)\ \ge\ 1+\frac{1}{M-1}\sum_{i=1}^n\operatorname{rk}\pi_1\Sigma_{|m_i|}^{\mathrm{cl}}(k_i)\ \ge\ 1+\frac{n}{M-1}.
\]
\end{corollary}

\begin{proof}
By inverting any negative meridians and conjugating the whole family, we can
write a meridional generating set of minimum size as
$t,t^{h_1},\ldots,t^{h_{\mu-1}}$ with $h_i\in H$. Let $L$ be the subgroup
generated by $\varphi^j(\delta_{h_i})$ for all $i$ and $0\le j<m$. It is
$\varphi$-invariant, and $t^{h_i}=\delta_{h_i}t$, so $G=L\rtimes\langle
t\rangle$. Taking the kernel of the projection to $\Z$ gives $L=H$. By
\eqref{eq:norm}, the last entry in each list is a word in the others. This
leaves at most $(m-1)(\mu-1)$ ordinary generators.

For the connected sum, Section~\ref{sec:sums} and \cite[Section~6]{Zeeman65}
identify $H$ with the free product of the groups
$\pi_1\Sigma_{|m_i|}^{\mathrm{cl}}(k_i)$. Each factor is fixed pointwise by
$\varphi^M$, so $t^M$ is central. By Grushko's theorem \cite{Grushko40}, the
rank of the free product is the sum of the ranks of the factors. Each factor has
positive rank. Indeed, a simply connected cover would be $S^3$ by the
three-dimensional Poincar\'e theorem. The covering transformation would then act
on $S^3$ with a circle as its fixed point set. By the solution of the Smith
conjecture, the branch knot $k_i$ would be trivial. Compare \cite[Section~14.4,
p.~272]{Hil02} and \cite[proof of Theorem~4.13, p.~14 of arXiv v2]{JP25}.
\end{proof}

\begin{remark}[Comparison with {\cite{JP25}}]\label{rem:rank-bound}
Put $N=\sum_i\operatorname{rk}\pi_1\Sigma_{|m_i|}^{\mathrm{cl}}(k_i)$ in
Corollary~\ref{cor:rank-bound}. Joseph and Pongtanapaisan obtain
$\mu(F)\ge1+N/M$. They show that the meridional rank tends to infinity with the
number of summands when the absolute twist indices are bounded above and at
least two \cite[Theorem~4.13 and Lemma~4.14, pp.~13--14 of arXiv v2]{JP25}. For
a common index $m$, the positive period is $|m|$, so their argument gives
$1+n/|m|$ as a lower bound (compare \cite[Corollary~4.15 of arXiv v2]{JP25}).
Eliminating the last translate in each list gives $1+N/(M-1)$, and hence
$1+n/(|m|-1)$ when all the indices agree. For $m=2$, this gives $\mu(K_n)\ge
n+1$ in Corollary~\ref{cor:twist-sums} and $\mu\ge3$ for the two knots in
Proposition~\ref{prop:rank-finite} with noncyclic commutator subgroup and
central meridian square. Arbitrary normal generators need not satisfy such a
norm identity. This accounts for the factor $m$ in the bound involving $a(F)$ in
Theorem~\ref{thm:weight}.
\end{remark}

\begin{lemma}[Branched-cover quotients]\label{lem:branched}
Let $F$ be a $2$-knot, take $m\ge2$, and put $\widehat
G_m=G/\langle\!\langle[t^m,g]:g\in G\rangle\!\rangle$.
\begin{enumerate}[label=\textup{(\alph*)},leftmargin=2.2em]
\item We have $\widehat G_m=P_m\rtimes\langle t\rangle$, where
\[
 P_m=P_m(F)=\widehat G_m'
 \cong H/\langle\!\langle h^{-1}\varphi^m(h):h\in H\rangle\!\rangle_H
 \cong\pi_1\Sigma_m(F).
\]
The image of $t$ has infinite order, its $m$th power is central,
and the images of positive meridians are the conjugates of $t$.
\item For a connected sum, $P_m(F_1\#F_2)\cong P_m(F_1)*P_m(F_2)$, with the
induced automorphism acting on each factor separately.
\item For a classical knot $k$ and $n\in\Z$, we have
$P_m(\tau^nk)\cong\pi_1\Sigma_e^{\mathrm{cl}}(k)$, where $e=\gcd(m,n)$. Thus
$e=m$ for the spin ($n=0$), and $P_m(\tau^nk)=1$ if $e=1$. In particular,
$P_2(\tau^nk)\cong\pi_1\Sigma_2^{\mathrm{cl}}(k)$ for every even $n$.
\item We have $H_1(\Sigma_2(F))\cong A(F)/(t+1)A(F)$. This group is finite of
odd order $D(F)$, and the meridian acts on it by $-1$.
\end{enumerate}
\end{lemma}

\begin{proof}
(a) Put $N_m=\langle\!\langle h^{-1}\varphi^m(h):h\in H\rangle\!\rangle_H$. This
subgroup is $\varphi$-invariant. Since
$[t^m,ht^j]=\varphi^m(h)h^{-1}=h(h^{-1}\varphi^m(h))h^{-1}$, it equals the
normal closure of $[t^m,G]$ in $G$. Consequently, $\widehat
G_m=(H/N_m)\rtimes\langle t\rangle$. The projection to $\Z$ descends to the
quotient, and $\widehat G_m'$ is the image $H/N_m$ of $G'$.

The cyclic cover of the exterior has fundamental group $H\rtimes\langle
t^m\rangle$. Filling its boundary $S^2\times S^1$ with $S^2\times D^2$ kills the
lifted meridian represented by $t^m$ and adds no generators. By van Kampen's
theorem, the resulting group is $H/N_m$, since killing $t^m$ imposes precisely
the relations $\varphi^m(h)=h$ on $H$. Taking the lift of the meridian as the
path between base points, we obtain the action of $\varphi$ modulo $N_m$.

(b) Write $H=H_1*H_2$ with $\varphi=\varphi_1*\varphi_2$. The normal closure in
$H$ of the two corresponding subgroups $N_m(F_i)\subset H_i$ is contained in
$N_m$. In the quotient by that normal closure, $\varphi^m$ fixes the images of
both factors and hence fixes the entire quotient pointwise. This gives the
reverse containment. The free-product formula follows with the induced
factorwise action.

(c) Write $u$ for a meridian of the classical knot $k$. By \cite[Section~14.4,
p.~272]{Hil02}, the group of $\tau^nk$ is obtained from $G(k)$ by making $u^n$
central, with $u$ mapping to $t$. For $n=0$, this is Artin's theorem
\cite{Artin25}. Thus we obtain $\widehat G_m(\tau^nk)$ by requiring both $u^n$
and $u^m$ to be central. By B\'ezout's identity, this is equivalent to requiring
$u^e$ to be central, where $e=\gcd(m,|n|)$, so $\widehat G_m(\tau^nk)\cong
G(\tau^ek)$. For $e=1$, this group is infinite cyclic. For $e\ge2$, its
commutator subgroup is the group of the punctured fiber
\cite[Section~6]{Zeeman65}. Puncturing a closed $3$-manifold does not change its
fundamental group. Taking commutator subgroups therefore gives the assertion
by~(a).

(d) Write $A=A(F)$. Abelianizing (a) gives $H_1(\Sigma_2(F);\Z)\cong
A/(t^2-1)A=A/(t+1)A$ by Lemma~\ref{lem:typeK}. Both $t-1$ and its
$\Lambda$-linear inverse preserve $(t+1)A$. Thus on this quotient, $t=-1$ and
multiplication by $-2$ is bijective. The quotient is finitely generated over
$\Z$, so it is finite of odd order.

For a Wirtinger presentation with $s$ positive meridional generators, the
boundary map in degree one for the infinite cyclic cover of the presentation
complex is $(t-1)(1,\ldots,1)$. Deleting the last coordinate identifies its
kernel with $\Lambda^{s-1}$. Hence deleting the last column of the Fox matrix,
with relators as rows, gives a presentation of $A$. Each row sums to zero, so
the omitted column is the negative sum of the others. The zeroth Fitting ideal
of $A$ is therefore the first elementary ideal of the full matrix
\cite[Section~2.2, p.~5]{JosephAlexander}. After specialization at $t=-1$, the
Smith normal form identifies the positive generator of this ideal in $\Z$ with
the order of the quotient. This gives the determinant of \cite[Definition~5.7
and Proposition~5.8]{JosephAlexander}. For the twist-spin formulas, see
\cite[Proposition~5.9]{JosephAlexander}.
\end{proof}

Without any periodicity assumption on $G(F)$, the norm argument gives the
following bound on the rank of the fundamental group of a cyclic branched cover.
\begin{equation}\label{eq:branched-rank-bound}
 \operatorname{rk}P_m(F)\le(m-1)(\mu(F)-1).
\end{equation}
Indeed, the images in $\widehat G_m$ of a meridional generating set of $G(F)$
generate $\widehat G_m$, and $\widehat G_m'=P_m(F)$, since the quotient map
sends $G(F)'$ onto $P_m(F)$. The argument of Corollary~\ref{cor:rank-bound}
applies to this semidirect product because the image of $t^m$ is central. In
particular, $\mu(F)\ge1+\operatorname{rk}P_2(F)$. See
Remark~\ref{rem:rank-bound} for a comparison with earlier bounds.

For ribbon $2$-knots, Kanenobu and Marumoto proved
$\operatorname{rk}P_m(F)\le(m-1)\fus(F)$ by Reidemeister--Schreier rewriting
\cite[Proposition~6, pp.~534--535]{KanenobuMarumoto97}. Their proof starts with
a meridional generating set of size $\fus(F)+1$. Applying the same elimination
to a meridional generating set of minimum size gives
\eqref{eq:branched-rank-bound} without the ribbon hypothesis. This bound on the
ordinary rank thus refines an earlier argument. The bounds below concern normal
generation.

\begin{figure}[tbp]
\centering
\begin{tikzpicture}[manuscript diagram,
  stage/.style={dbox,text width=5.1cm,minimum height=1.02cm},
  edge/.style={font=\footnotesize,text=diaggray,fill=white,inner sep=2pt}]
\node[stage] (A) at (0,0) {$H\rtimes_{\varphi^m}\langle t^m\rangle$\\[-1pt]
  {\footnotesize group of the cyclic cover of the exterior}};
\node[stage] (B) at (8,0) {$P_m\rtimes\langle t^m\rangle=P_m\times\langle t^m\rangle$\\[-1pt]
  {\footnotesize induced action of $t^m$ is trivial}};
\node[stage] (C) at (0,-2.8) {$(H\rtimes_{\varphi^m}\langle t^m\rangle)/\langle\!\langle t^m\rangle\!\rangle$\\[-1pt]
  {\footnotesize filling along the lift of $t^m$}};
\node[stage,draw=diagteal,fill=diagteal!9] (D) at (8,-2.8)
  {$P_m\cong\pi_1\Sigma_m(F)$\\[-1pt]
  {\footnotesize fundamental group of the branched cover}};
\draw[darr] (A) -- node[edge,above,align=center] {impose\\$\varphi^m(h)=h$} (B);
\draw[darr] (A) -- node[edge,left] {kill $t^m$} (C);
\draw[darr] (B) -- node[edge,right] {kill $t^m$} (D);
\draw[darr,diagteal,thick] (C.east) -- node[edge,above,text=diagteal] {$\cong$} (D.west);
\node[dnote,text width=12.8cm] at (4,-4.0)
  {Killing the lift of $t^m$ forces $h^{-1}\varphi^m(h)=1$ for every $h\in H$.};
\end{tikzpicture}
\caption{The quotient construction in Lemma~\ref{lem:branched}(a). Here
$P_m=H/\langle\!\langle h^{-1}\varphi^m(h):h\in H\rangle\!\rangle_H$. The top
horizontal arrow imposes the periodicity relation. The vertical arrows kill the
lift of $t^m$. The two groups in the bottom row are canonically isomorphic. The
choice of meridian determines the quotient maps.}
\label{fig:branched-square}
\end{figure}
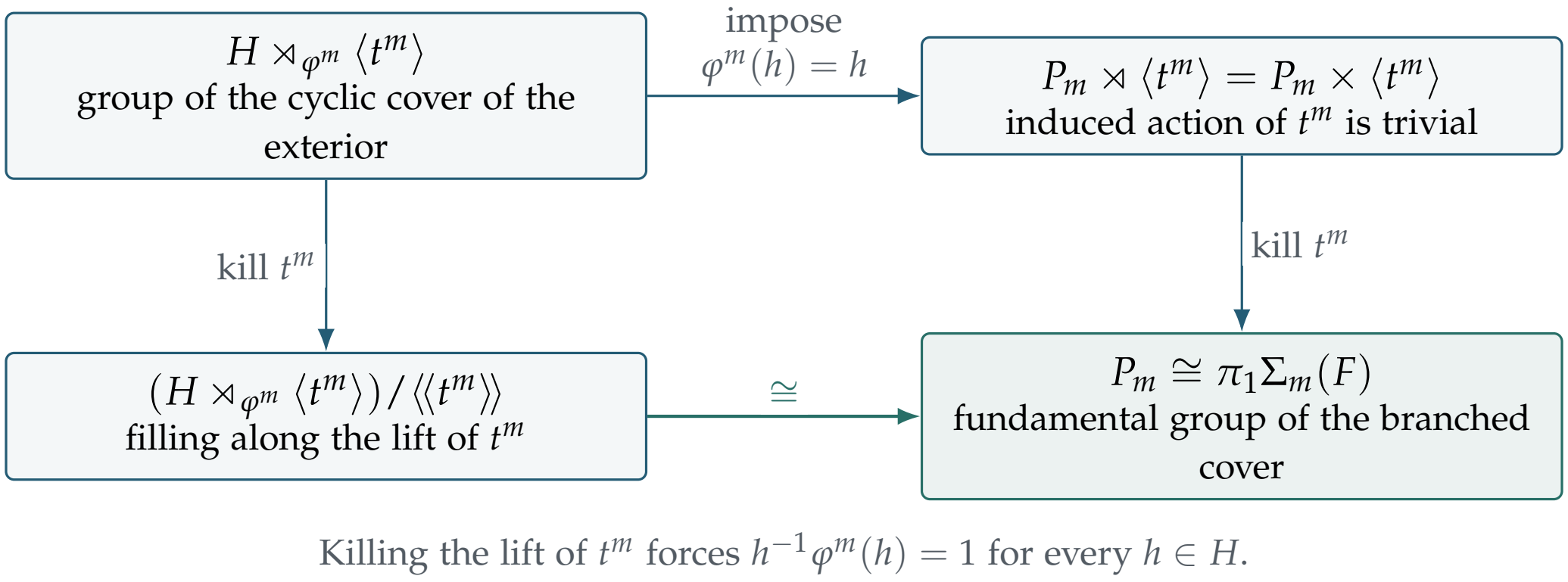

Figure~\ref{fig:branched-square} summarizes the two ways of obtaining the
branched-cover group from the fundamental group of the cyclic cover of the
exterior.

\begin{remark}[Limits of branched-cover group bounds]\label{rem:prism-cover-limits}
The prism twins of Example~\ref{ex:prism} have isomorphic groups $P_m$ for every
$m\ge2$. More explicitly, Lemma~\ref{lem:branched}(a) gives
\[
 P_m(K_\pm)\cong
 \begin{cases}
 1,&m\equiv1,5\pmod6,\\
 C_7,&m\equiv2,4\pmod6,\\
 Q_8,&m\equiv3\pmod6,\\
 Q_8\times C_7,&m\equiv0\pmod6.
 \end{cases}
\]
These are the groups in \cite[Theorem~6.1, equation~(6.1), p.~21]{JabPrism7}.
Yet the threefold cyclic branched covers of the two knots are not homotopy
equivalent \cite[Corollary~9.16, p.~54]{JabPrism7}. Even the full sequence of
fundamental groups of the cyclic branched covers fails to detect this
difference, as do the weights of these groups. Whether the twins have different
smooth unknotting numbers remains undecided by this argument.
\end{remark}

\begin{definition}\label{def:twisted-weights}
Let $\psi\in\Aut(P)$ satisfy $\psi^2=\mathrm{id}$ and put
$[1]_\psi=\{x^{-1}\psi(x):x\in P\}$. Define $\wt_\delta(P,\psi)$ and
$\wt_{\delta^2}(P,\psi)$ by minimizing the size of a family that normally
generates $P$ in $P$. For the first weight, the entries must belong to
$[1]_\psi$. For the second, they must be squares of such elements. The empty
family suffices for $P=1$. If no finite family suffices, the value is $+\infty$.
When comparing these weights, we also interpret any infinite ordinary weight as
$+\infty$.

Both weights are invariant under equivariant isomorphisms. They can depend on
the action. On $C_3$, both weights are infinite for the identity action and
equal to one for inversion. For a double cover, replacing $t$ by $t^h$ with
$h\in H$ conjugates the action on $P_2(F)$ by the automorphism induced by
$x\mapsto h^{-1}xh$, giving an equivariantly isomorphic pair.
\end{definition}

For every automorphism $\psi$ with $\psi^2=\mathrm{id}$, an element $\delta=x^{-1}\psi(x)$ satisfies $\psi(\delta)=\psi(x)^{-1}x=\delta^{-1}$. In particular, $\delta^2=(\delta^{-1})^{-1}\psi(\delta^{-1})\in[1]_\psi$, and hence
\begin{equation}\label{eq:weights}
 \wt(P)\le\wt_\delta(P,\psi)\le\wt_{\delta^2}(P,\psi).
\end{equation}
Neither restricted weight increases under an equivariant epimorphism
$f\colon(P,\psi)\to(R,\rho)$. Indeed,
$f(x^{-1}\psi(x))=f(x)^{-1}\rho(f(x))$, and the image of a family
normally generating $P$ normally generates $R$.

\begin{theorem}[Weight bounds]\label{thm:weight}
For every $2$-knot $F$ and every $m\ge2$,
\[
 \wt(P_m(F))\le(m-1)\,\algst(F)\qquad\text{and}\qquad \wt(P_m(F))\le m\,a(F).
\]
For $m=2$, put $P=P_2(F)$ and let $\psi$ be the action induced by
$t$, so that $\psi^2=\mathrm{id}$. Then
\[
 \algst(F)\ge\wt_\delta(P,\psi)\ge\wt(P)\qquad\text{and}\qquad\algcw(F)\ge\wt_{\delta^2}(P,\psi).
\]
If $\varphi^2=\mathrm{id}$ on $H=G(F)'$, then $P=H$, $\psi=\varphi$, and both
restricted bounds are attained. More precisely,
\[
 \algst(F)=\wt_\delta(H,\varphi),\qquad \algcw(F)=\wt_{\delta^2}(H,\varphi).
\]
Since $\algst\le\utop\le\ust$ and $\algcw\le\ucw$, the same lower bounds hold for these geometric invariants.
\end{theorem}

\begin{proof}
Let $\pi\colon H\to P_m$ be the projection and $\bar\varphi$ the induced action.
If $S\subset H$ normally generates $H$ in $G$, its image normally generates
$P_m$ in $\widehat G_m$. Equivalently, the elements $\bar\varphi^j(\pi(s))$ for
$s\in S$, $0\le j<m$, normally generate $P_m$ in $P_m$, since
$\bar\varphi^m=\mathrm{id}$ on $P_m$. Taking $|S|=a(F)$ gives the second bound.

For the first bound, choose $S$ to consist of $k=\algst(F)$ equality relators
$\delta_{h_i}$ as in Proposition~\ref{prop:normal-closure}. Since
$\pi(\delta_{h_i})=\pi(h_i)^{-1}\bar\varphi(\pi(h_i))$, Lemma~\ref{lem:norm}(i)
in $\widehat G_m$ eliminates the last translate from each list. This leaves at
most $(m-1)k$ normal generators.

For $m=2$, put $d_i=\pi(\delta_{h_i})$ for a family of chords $h_i$. Then
$\psi(d_i)=d_i^{-1}$ and $\pi(\kappa_{h_i})=d_i^{-2}$. The ordinary normal
closure in $P$ of either list is already $\psi$-invariant. Hence a minimizing
family for $\algst$ gives normal generators $d_i$, and one for $\algcw$ gives
normal generators $d_i^2$, since inverting the projected relators preserves
their normal closure. These generators have the forms required in
Definition~\ref{def:twisted-weights}, so the bounds follow from
\eqref{eq:weights}.

If $\varphi^2=\mathrm{id}$ on $H$, Lemma~\ref{lem:branched}(a) identifies $P$
with $H$ and $\psi$ with $\varphi$. Choose minimizing families of the two types,
writing their elements as $d_i$ and $d_i^2$, respectively, with
$d_i=h_i^{-1}\varphi(h_i)$ for suitable $h_i\in H$. In each case the
corresponding relators, $\delta_{h_i}$ or $\kappa_{h_i}$, normally generate $H$.
Proposition~\ref{prop:normal-closure} gives the reverse inequalities. This
includes the empty family for $H=1$. The geometric bounds follow from
\eqref{eq:known} and Proposition~\ref{thm:A}.
\end{proof}

\begin{corollary}[Two-summand obstruction]\label{cor:two-cw}
If $D(F_i)>1$ for $i=1,2$, then $\algcw(F_1\#F_2)\ge2$.
\end{corollary}
\begin{proof}
Choose primes $q_i\mid D(F_i)$, not necessarily distinct. By
Lemma~\ref{lem:branched}(d), $A_i=H_1(\Sigma_2(F_i);\Z)$ is finite of odd order
and $t$ acts by $-1$. The nonzero vector space $A_i/q_iA_i$ has a
one-dimensional quotient. Thus $P_2(F_i)$ maps equivariantly onto $C_{q_i}$ with
inversion. Taking free products gives an equivariant epimorphism onto
$C_{q_1}*C_{q_2}$ by Lemma~\ref{lem:branched}(b). By Boyer's theorem
\cite{Boyer88}, \cite[Theorem~5.9 of arXiv v5]{Mannan13}, no single square
normally generates this nontrivial group. The result follows from
Theorem~\ref{thm:weight} and the observation after \eqref{eq:weights}. This
recovers the algebraic obstruction in the proof of \cite[Theorem~1.5]{JKRS21}.
\end{proof}

\begin{remark}[Branched-cover groups after a handle]\label{rem:montesinos}
Let $B$ be a coherent $1$-handle with chord $h$. Write $\bar\delta_h$ for the
image of $\delta_h$ in $P=P_2(F)$, and let $\psi$ be the automorphism of $P$
induced by $t$. We use the notation $P_2(S)=\pi_1\Sigma_2(S)$ also for connected
closed oriented surfaces in $S^4$. Lemma~\ref{lem:branched}(a) still applies.
Indeed, the inclusion of the lifted boundary circle bundle into the filling disk
bundle surjects on $\pi_1$, with kernel normally generated by the circle fiber
representing $t^2$.

By Lemma~\ref{lem:handles}, we obtain the exterior group after attachment by
imposing $\delta_h=1$. We may impose this relation and the centrality of $t^2$
in either order. In $P\rtimes\langle t\rangle$, the normal closure of
$\bar\delta_h$ is already its normal closure in $P$, since conjugation by $t$
sends $\bar\delta_h$ to its inverse by Lemma~\ref{lem:norm}(i). Taking
commutator subgroups gives
\[
 P_2(F_B)\cong P_2(F)/\langle\!\langle\bar\delta_h\rangle\!\rangle_{P_2(F)}.
\]
The two lifts of the core arc of the handle to the double branched cover meet at
their endpoints to form a circle (compare \cite[Section~5, Lemma~3 and the
following remark, pp.~160--161]{HildenMontesinos80}). In the local model
$z\mapsto z^2$, the two lifts meet along opposite rays. Rounding each join by a
half-turn upstairs gives one meridional turn downstairs. After a small push-off
from the branch set, this circle is a lift of a loop running along the push-off
$\eta$ of the core arc used in Section~\ref{sec:prelim}, once around the second
meridian, back along $\eta$, and once around the first meridian. With the chosen
whiskers, the loop represents $(t^h)^{\pm1}t^{\pm1}$. In the orbifold quotient
$G/\langle\!\langle t^2\rangle\!\rangle_G\cong P_2(F)\rtimes C_2$, the meridians
have order two, so this product represents $\bar\delta_h$ up to conjugacy and
inversion, using $t^h=\delta_ht$ and $\psi(\bar\delta_h)=\bar\delta_h^{-1}$. The
two choices of sheet differ by $\psi$, which also sends $\bar\delta_h$ to its
inverse. Thus the lifted circle and the projected chord relator have the same
normal closure in $P_2(F)$.

We use only the displayed quotient of fundamental groups. We need no
identification of a framed surgery trace. Since the double branched cover of the
standard genus-$g$ surface is simply connected, this also explains the ordinary
weight obstruction to unknotting by handles. Compare Wendt's classical bound
$u(k)\ge\operatorname{rk}H_1(\Sigma_2^{\mathrm{cl}}(k))$ \cite{Wendt37}, with
$\operatorname{rk}$ denoting the least number of generators, and the Montesinos
trick \cite{Montesinos75}.
\end{remark}

\section{The Scott--Wiegold obstruction}\label{sec:SW}

Howie solved the Scott--Wiegold problem (Kourovka Notebook, Problem~5.53) by proving the following theorem. See \cite[Section~1, p.~2 of arXiv v5]{Mannan13}.

\begin{theorem}[Howie {\cite[Corollary~4.2]{Howie02}}]\label{thm:howie}
A free product of three nontrivial finite cyclic groups has weight at least two.
\end{theorem}

\begin{theorem}[Scott--Wiegold obstruction]\label{thm:SW}
Let $F_1,\dots,F_n$ be $2$-knots with $n\ge3$ and $D(F_i)\neq1$ for all $i$, and
for each index let $q_i$ be a prime divisor of $D(F_i)$. Then
\[
 \algst(F_1\#\cdots\#F_n)\ \ge\ \wt\bigl(C_{q_1}*\cdots*C_{q_n}\bigr)\ \ge\ 2.
\]
In particular, $\utop(F_1\#\cdots\#F_n)\ge2$ and $\ust(F_1\#\cdots\#F_n)\ge2$.
\end{theorem}

\begin{proof}
Write $A_i=H_1(\Sigma_2(F_i);\Z)$. Since $q_i$ divides $|A_i|$, $A_i/q_iA_i$ is
nonzero and has a one-dimensional quotient over $\mathbb F_{q_i}$. Thus
$P_2(F_i)$ surjects onto $C_{q_i}$ as in Corollary~\ref{cor:two-cw}. The primes
need not be distinct. By Lemma~\ref{lem:branched}(b), the free product of these
maps gives
\[
 P_2(F_1\#\cdots\#F_n)\twoheadrightarrow C_{q_1}*\cdots*C_{q_n}
 \twoheadrightarrow C_{q_1}*C_{q_2}*C_{q_3},
\]
where the second map kills any remaining factors. Weight cannot increase under a
surjection. By Theorem~\ref{thm:weight} with $m=2$, the first group has weight
at most $\algst$. By Theorem~\ref{thm:howie}, the last group has weight at least
two. Proposition~\ref{thm:A} gives the geometric conclusions.
\end{proof}

The hypothesis $n\ge3$ is necessary for the uniform lower bound of two. For
distinct odd primes $p,q$, Proposition~\ref{prop:distinct-primes} gives
$\algst(J_p\#J_q)=1$. Theorem~\ref{thm:SW} uses Howie's three-factor theorem.
The two-summand obstruction for $\algcw$ in Corollary~\ref{cor:two-cw} uses
Boyer's proper-power theorem \cite{Boyer88}. In the proof of
\cite[Theorem~1.5]{JKRS21}, the authors obtain the same obstruction using the
Freiheitssatz of Fine, Howie, and Rosenberger \cite{FHR88}.

We call a pair $(p,q)$ of odd integers with $3\le p<q$ a \emph{Miyazaki pair} if
$q-p\in\{2,4,6\}$ and $\gcd(p,q)=1$. Miyazaki treats $q=p+2$ in the Claim on
p.~79 and the cases $q=p+4$ and $q=p+6$ under the stated coprimality condition
in Remark~1 on p.~81 of \cite{Miyazaki86}. Miyazaki works in the locally flat PL
category. In the smooth category, the authors of \cite[Section~5.2, p.~23 of
arXiv v2]{JKRS21} combine the corresponding stabilization bound with the
Casson--Whitney lower bound to obtain
\[
 \ust\bigl(S(T(2,p)\#T(2,q))\bigr)=1,\qquad
 \ucw\bigl(S(T(2,p)\#T(2,q))\bigr)=2.
\]

We include the rank equalities below for comparison. One can prove them using
the Coxeter quotients of \cite[Proposition~1 and proof of Lemma~3]{BBK21} and
\cite[Section~4.2]{JP25}. Here we use the rank
bound~\eqref{eq:branched-rank-bound} for the double branched cover and Grushko's
theorem. Neither argument requires pairwise coprime determinants.

\begin{corollary}[Exact stabilization numbers of spun sums]\label{cor:spun}
Let $(p,q)$ be a Miyazaki pair, let $r\ge3$ be odd, and let $S=S(T(2,p)\#T(2,q)\#T(2,r))$. Then
\[
 \ust(S)=\utop(S)=\algst(S)=2,\qquad 2\le\algcw(S)\le\ucw(S)\le3,\qquad \mu(S)=\beta(S)=4.
\]
If $p,q,r$ are pairwise coprime, then $A(S)$ is cyclic and $d_A(S)=1$. Similarly, for Miyazaki pairs $(p_1,q_1)$ and $(p_2,q_2)$, the $2$-knot $S'=S(T(2,p_1)\#T(2,q_1)\#T(2,p_2)\#T(2,q_2))$ satisfies
\[
 \ust(S')=\utop(S')=\algst(S')=2,\qquad 2\le\algcw(S')\le\ucw(S')\le4,\qquad \mu(S')=\beta(S')=5,
\]
and $d_A(S')=1$ when the four integers are pairwise coprime.
\end{corollary}

\begin{proof}
Spinning commutes with connected sum, so $S=S(T(2,p)\#T(2,q))\#S(T(2,r))$. The
smooth version of Miyazaki's construction in \cite[Section~5.2, p.~23]{JKRS21}
gives stabilization number one for the first summand. The smooth bridge bound
\cite[paragraph preceding Theorem~4.7 and Remark~4.9]{JKRS21} gives
stabilization number at most one for the second. Thus $\ust(S)\le2$ by
subadditivity. Each individual spin has $D(S(T(2,x)))=\det T(2,x)=x>1$ by
Definition~\ref{def:weight}. Theorem~\ref{thm:SW} now gives
$2\le\algst(S)\le\utop(S)\le\ust(S)\le2$.

For the Casson--Whitney numbers, subadditivity gives $\ucw(S)\le3$. Indeed, the
first two spun summands together have Casson--Whitney number two, and the third
has Casson--Whitney number one by \cite[Theorem~4.7]{JKRS21}. The lower bound
$\algcw(S)\ge2$ follows from $\algcw(S)\ge\algst(S)=2$.

The double branched cover of $T(2,x)$ is a lens space with group
$C_x$, so Lemma~\ref{lem:branched}(b,c) gives $P_2(S)\cong C_p*C_q*C_r$.
This group has rank three by Grushko's theorem \cite{Grushko40},
even if $r=p$ or $r=q$. Thus \eqref{eq:branched-rank-bound} gives
$\mu(S)\ge4$. Each spin has bridge number at most two by
\cite[Proposition~4.2 of arXiv v2]{JP25}. Two applications of
Lemma~\ref{lem:bridge} give $\mu(S)\le\beta(S)\le4$.

To prove cyclicity, recall that spinning preserves the meridian-marked group
\cite[Section~5.3]{JKRS21} and hence the Alexander module. For odd $x>1$, the
module of $T(2,x)$ is cyclic with annihilator generated, up to a unit, by
\[
 f_x(t)=\frac{t^x+1}{t+1}.
\]
Indeed, use the presentation $\langle u,v\mid u^2v^{-x}\rangle$, with $u\mapsto
t^x$, $v\mapsto t^2$, and put $s=(t^x-1)/(t-1)$. After canceling $t-1$ in the
equation defining the kernel of $(t^x-1,t^2-1)$, we obtain $sA+(t+1)B=0$. Since
$s(-1)=1$, reduction modulo $t+1$ gives $A=(t+1)C$, and then $B=-sC$. The
abelianized Fox column is
\[
 \begin{pmatrix}1+t^x\\ -\sum_{j=0}^{x-1}t^{2j}\end{pmatrix}
 =f_x(t)\begin{pmatrix}t+1\\-s\end{pmatrix}.
\]
Thus the module is $\Lambda/(f_x)$. Compare
\cite[Theorem~1.3, Section~3 and the paragraph preceding Question~5.5,
p.~974]{KadokamiYang10} and \cite[Proposition~7.20]{BP26}.

For coprime odd integers $x,y>1$, put $v=-t$ in $\Lambda/(f_x,f_y)$. Then
$v^x=v^y=1$, so B\'ezout's identity gives $v=1$. Consequently, $t=-1$ and both
$f_x(-1)=x$ and $f_y(-1)=y$ vanish in this quotient. It is the zero ring since
$\gcd(x,y)=1$. Thus $(f_x,f_y)=\Lambda$. Each $f_x$ is a nonunit since
$f_x(-1)>1$. For pairwise coprime $p,q,r$, the Chinese remainder theorem now
gives $A(S)\cong\Lambda/(f_pf_qf_r)\ne0$, so $d_A(S)=1$.

For $S'$, the two Miyazaki pairs give $\ust(S')\le2$ and $\ucw(S')\le4$ by subadditivity. Theorem~\ref{thm:SW} gives $\algst(S')\ge2$, and the remaining lower bounds follow from the general inequalities. The free product $P_2(S')$ of four cyclic factors has rank four, so \eqref{eq:branched-rank-bound} gives $\mu(S')\ge5$, while Lemma~\ref{lem:bridge} gives $\beta(S')\le5$. When the four parameters are pairwise coprime, the preceding Chinese remainder argument gives $d_A(S')=1$.
\end{proof}

By \eqref{eq:known}, the stabilization bounds give $a(S),a(S')\le2$.
Theorem~\ref{thm:mq-examples} proves that both indices equal two, even if the
parameters are not pairwise coprime.

\begin{corollary}[Sums of $2$-twist spins]\label{cor:twist-sums}
Let $k_1,\dots,k_n$, $n\ge3$, be nontrivial $2$-bridge knots with pairwise coprime determinants $d_1,\dots,d_n$, and let $K_n=\tau^2k_1\#\cdots\#\tau^2k_n$. Then
\[
 d_A(K_n)=1,\qquad 1\le a(K_n)\le\lceil n/3\rceil,\qquad 2\le\algst(K_n)\le\lceil n/2\rceil,
\]
\[
\begin{gathered}
 \algst(K_n)\le\algcw(K_n)\le\ucw(K_n)\le n,\\
 \algst(K_n)\le\ust(K_n)\le\min\{n,1+\lceil n/2\rceil\},\qquad \mu(K_n)=\beta(K_n)=n+1.
\end{gathered}
\]
In particular, $\algst(K_n)=2$ and $2\le\utop(K_n)\le3$ for $n\in\{3,4\}$, and
$a(K_3)=1$. In general, $\algst(K_n)\le\utop(K_n)\le\max\{\algst(K_n),3\}$. By
\cite{Conway26}, we have $\utop(K_n)=\algst(K_n)$ for every $n$.
\end{corollary}

\begin{proof}
Here $H=C_{d_1}*\cdots*C_{d_n}=\langle a_1\rangle*\cdots*\langle a_n\rangle$, with $t$ inverting each factor (Example~\ref{ex:tau2}), and $A(K_n)=\bigoplus_i\Lambda/(d_i,t+1)\cong\Lambda/(d_1\cdots d_n,t+1)$. Hence $1=d_A(K_n)\le a(K_n)$. For $n=3$, put $w=a_1a_2a_3$. Since $\varphi^2=\mathrm{id}$, the $\varphi$-invariant normal closure of $w$ in $H$ is the ordinary normal closure of $w$ and $\varphi(w)$. In the corresponding quotient, the two relations give
\[
 a_3=(a_1a_2)^{-1}=a_1^{-1}a_2^{-1},
\]
so the images of $a_1$ and $a_2$ commute. The quotient is therefore abelian. Now
$(a_1a_2)^{d_3}=1$, while the order of $a_1a_2$ divides $d_1d_2$. Since
$\gcd(d_1d_2,d_3)=1$, we obtain $a_1a_2=1$ and $a_3=1$. The coprimality of $d_1$
and $d_2$ then gives $a_1=a_2=1$. Therefore $\Ncl{\varphi}{w}=H$ and $a(K_3)=1$.

For general $n$, partition the factors into consecutive triples, with a final
block of one or two factors if necessary. For each block, take the ordered
product of its generators. The preceding calculation shows that the resulting
relations kill every triple. In a block of two factors, the generators become
mutual inverses, so coprimality forces both to be trivial. For a single factor,
we kill its generator directly. Thus $a(K_n)\le\lceil n/3\rceil$.

For the upper bound on $\algst$, use the chords $a_1a_2,a_3a_4,\dots$, together
with $a_n$ if $n$ is odd. The relation $\delta_{a_ia_j}=1$ is equivalent to
$\varphi(a_ia_j)=a_ia_j$, or $a_i^{-1}a_j^{-1}=a_ia_j$. Multiplying on the left
by $a_i^{-1}$ and on the right by $a_j$ gives $a_i^{-2}=a_j^2$. The common
element has order dividing both $d_i$ and $d_j$, so it is trivial. Since both
orders are odd, the images of $a_i$ and $a_j$ are trivial. For an unpaired
factor, the chord $a_n$ imposes $a_n^{-2}=1$ and kills that factor. Thus
$\algst(K_n)\le\lceil n/2\rceil$. The lower bound follows from
Theorem~\ref{thm:SW} and the topological bounds from Proposition~\ref{thm:A}.

By Example~\ref{ex:tau2}, the stabilization and Casson--Whitney numbers of each
summand are both one. By subadditivity, the corresponding numbers for $K_n$ are
at most $n$. Applying \cite[Lemma~6.5, pp.~25--26]{JKRS21} with $c=1$ gives the
stronger bound $\ust(K_n)\le1+\algst(K_n)\le1+\lceil n/2\rceil$. The lemma does
not require the twist indices to be coprime. Here all the indices equal two.
Since $\varphi^2=\mathrm{id}$, Lemma~\ref{lem:branched}(a) gives $P_2(K_n)\cong
H$. Grushko's theorem \cite{Grushko40} gives $\operatorname{rk}H=n$. Hence
\eqref{eq:branched-rank-bound} gives $\mu(K_n)\ge n+1$. Every summand has bridge
number two by Example~\ref{ex:tau2}, so Lemma~\ref{lem:bridge} gives
$\mu(K_n)\le\beta(K_n)\le2n-(n-1)=n+1$.
\end{proof}

For $n\ge4$, Theorem~\ref{thm:mq-examples} sharpens the Ma--Qiu
bound in Corollary~\ref{cor:twist-sums} to
$2\le a(K_n)\le\lceil n/3\rceil$. In particular,
$a(K_4)=a(K_5)=a(K_6)=2$.

\begin{corollary}[Separations]\label{cor:separations}
\begin{enumerate}[label=\textup{(\alph*)},leftmargin=2.2em]
\item For $J_3\#J_5\#J_7$, the Ma--Qiu index is $1$ and the algebraic stabilization number is $2$. Thus the inequality $a\le\algst$ in~\eqref{eq:known} can be strict. For $S_{3,5,7}=S(T(2,3)\#T(2,5)\#T(2,7))$, we have $d_A=1<a=2=\algst=\utop=\ust$.
\item The $2$-knots $L=\tau^2T(2,105)$ and $J_3\#J_5\#J_7$ have isomorphic
Alexander modules $\Lambda/(105,t+1)$, but $\utop(L)=1$ and
$2\le\utop(J_3\#J_5\#J_7)\le3$ (the exact value is two by \cite{Conway26}). Both
knots have Ma--Qiu index one. Hence a nonzero finite Alexander module and the
Ma--Qiu index together do not determine the topological stabilization number,
even among $2$-knots with $t^2$ central in the knot group.
\end{enumerate}
\end{corollary}

\begin{proof}
Put $M=J_3\#J_5\#J_7$. For~(a), Corollary~\ref{cor:twist-sums} gives the
assertions about $M$. The proof shows that the normal closure of $a_1a_2a_3$ in
$G(M)$ is exactly $G(M)'$. For $S_{3,5,7}$, Corollary~\ref{cor:spun} gives the
module and stabilization values, and Proposition~\ref{prop:mq-three} below gives
the Ma--Qiu index.

For~(b), Example~\ref{ex:tau2} and the proof of Corollary~\ref{cor:twist-sums}
give
\[
 A(L)\cong\Lambda/(105,t+1)\cong A(M).
\]
In each group, conjugation by $t$ inverts the generators of the cyclic factors
of the commutator subgroup. Thus $t^2$ is central. For $L$, we have $1=d_A(L)\le
a(L)\le\algst(L)\le\utop(L)\le\ust(L)=1$. For $M$,
Corollary~\ref{cor:twist-sums} gives $a(M)=1$ and $2=\algst(M)\le\utop(M)\le3$.
These bounds prove the separation independently of \cite{Conway26}. Applying the
genus-two case of that result gives the sharper equality $\utop(M)=2$.
\end{proof}

\begin{remark}[Relation with the conjectures of Short and Gordon]\label{rem:conjectures}
Short's conjecture in \cite[Section~1, p.~2 of arXiv v5]{Mannan13} asserts that
a free product of $n$ nontrivial cyclic groups has weight at least $\lceil
n/2\rceil$. It suffices to prove that the weight is greater than $k$ for $2k+1$
factors. Indeed, deleting one factor reduces the case of $2k$ factors to that of
$2k-1$. We use the free-product formulation. The printed statement in
\cite[Conjecture~2]{Howie02} uses the term \emph{one-relator product}, although
the discussion that follows concerns free products.

For $2$-knots $F_i$ with $D(F_i)>1$, apply the conjecture to the cyclic
quotients used in Theorem~\ref{thm:SW}. Theorem~\ref{thm:weight} would then
imply $\algst(F_1\#\cdots\#F_n)\ge\lceil n/2\rceil$. For $n=1,2$, this already
follows from a single nontrivial cyclic quotient. Consequently, the conjecture
would give
\[
 \algst(K_n)=\lceil n/2\rceil
\]
for the knots in Corollary~\ref{cor:twist-sums}. For the spin of a sum of $k$
Miyazaki pairs, the same conjectural bound and subadditivity would give
$\algst=\utop=\ust=k$. For $k$ copies of a fixed pair $(p,q)$, this conclusion
is unconditional \cite[opening paragraph of Section~6]{JKRS21}. Indeed, for any
prime $\ell\mid p$, reduction of the Alexander module modulo $(\ell,t+1)$ gives
$\mathbb F_\ell^k$ by the calculation in Corollary~\ref{cor:spun}, since
$\ell\nmid q$. Thus $k\le d_A\le\algst\le\utop\le\ust\le k$. For $(3,5)$, see
also \cite[Proposition~7 and its proof, p.~535]{KanenobuMarumoto97} and
Theorem~\ref{thm:gap}. Conversely, if $k$ meridional equalities sufficed for
$2k+1$ summands of nontrivial determinant, the resulting bound on the weight of
the free product of the cyclic quotients would contradict Short's conjecture.

Gordon's conjecture predicts weight greater than one for a free
product of three nontrivial groups \cite[Conjecture~9.5]{Gordon83},
\cite[Conjecture~1.1]{ChinyereHowie15}. The left-orderable case
\cite[Theorem~B and Section~1.1]{ChenLodha25} does not cover the
finite factors below, since they have no nontrivial left-orderable
quotient. Put $F=\tau^2T(3,5)$ and $B=I^*\cong\mathrm{SL}(2,5)$.
By Lemma~\ref{lem:branched}(b,c), $P_2(F^{\#3})\cong B*B*B$.
Hence
\[
 1\le\wt(B*B*B)\le\algst(F^{\#3})
 \le\algst(F\#F)+\algst(F)=2
\]
by Theorem~\ref{thm:weight}, \cite[Proposition~5.3]{JKRS21},
Corollary~\ref{cor:selfsums}, and Theorem~\ref{thm:B}. Thus
$\algst(F^{\#3})\in\{1,2\}$. The value one would force $\wt(B*B*B)=1$,
contradicting Gordon's conjecture.
\end{remark}

\section{Merging chords with relators of coprime orders}\label{sec:merge}

The relators of two chords $u,v\in H$ satisfy the cocycle identity
\begin{equation}\label{eq:cocycle}
 \delta_{uv}=(uv)^{-1}\varphi(u)\varphi(v)=v^{-1}\delta_u v\cdot\delta_v.
\end{equation}

If two elements of coprime finite orders have the same image in a quotient, that
image is trivial. The same holds after conjugating one element and inverting the
other. We apply this observation to chord relators, which need not commute.

\begin{lemma}[Merging lemma]\label{thm:merge}
Let $F$ be a $2$-knot and $u,v\in H$. If $\delta_u$ and $\delta_v$ have finite coprime orders, then
\[
 \Ncl{\varphi}{\delta_{uv}}=\Ncl{\varphi}{\{\delta_u,\delta_v\}}.
\]
Consequently, by Lemma~\ref{lem:handles}, two stabilizations of $F$ give the
same exterior group as a quotient of $G(F)$. One is a torus obtained by
attaching a single $1$-handle with chord $uv$. The other is a surface of genus
$2$ obtained by attaching two disjoint handles with chords $u$ and $v$.
\end{lemma}

\begin{proof}
Put $N=\Ncl{\varphi}{\delta_{uv}}$ and $M=\Ncl{\varphi}{\{\delta_u,\delta_v\}}$.
The cocycle identity~\eqref{eq:cocycle} gives $N\subseteq M$. For the reverse
inclusion, put $Q=H/N$ and denote images in this quotient by bars. Then
\[
 \bar v^{-1}\bar\delta_u\bar v=\bar\delta_v^{-1}.
\]
The order of the common element divides both $|\delta_u|$ and $|\delta_v|$.
Since these orders are coprime, the common element is the identity. Thus
$\delta_u,\delta_v\in N$, and the normality and $\varphi$-invariance of $N$ give
$M\subseteq N$. Hence $N=M$. Lemma~\ref{lem:handles} and
Proposition~\ref{prop:normal-closure} identify both exterior groups with the
same quotient $(H/N)\rtimes\langle t\rangle$ of $G(F)$. This identification
preserves the marked meridians, although the stabilized surfaces have different
genera.
\end{proof}

\begin{figure}[tbp]
\centering
\begin{tikzpicture}[manuscript diagram]
% \dtube{x1}{x2}{height}{label}: a coherent 1-handle on the sheet with feet at x1 and x2
\newcommand{\dtube}[4]{%
  \fill[diagteal!16] (#1-0.2,0) .. controls (#1-0.2,#3) and (#2+0.2,#3) .. (#2+0.2,0)
    -- (#2-0.2,0) .. controls (#2-0.2,#3-0.5) and (#1+0.2,#3-0.5) .. (#1+0.2,0) -- cycle;
  \foreach \x in {#1,#2} {
    \draw[diagteal,thin,densely dashed] (\x+0.2,0) arc[start angle=0,end angle=180,x radius=0.2,y radius=0.07];
    \draw[diagteal,thick] (\x+0.2,0) arc[start angle=0,end angle=-180,x radius=0.2,y radius=0.07];
  }
  \draw[diagteal,thick] (#1-0.2,0) .. controls (#1-0.2,#3) and (#2+0.2,#3) .. (#2+0.2,0);
  \draw[diagteal,thick] (#1+0.2,0) .. controls (#1+0.2,#3-0.5) and (#2-0.2,#3-0.5) .. (#2-0.2,0);
  \begin{scope}[shift={({(#1+#2)/2},{.75*#3-.1875})}]
    \fill[white] (-.225,-.275) rectangle (.225,.275);
    \foreach \z in {-.225,.225}
      \draw[diagteal,thin] (\z,-.24)--(\z,.22);
    \foreach \z in {-.116,0,.116}
      \fill[diagteal] (\z,0) circle[radius=.85pt];
  \end{scope}
  \node[text=diagteal,font=\footnotesize,anchor=south] at ({(#1+#2)/2},{0.75*#3+0.08}) {#4};}
\newcommand{\dsheet}{%
  \draw[dsurf,rounded corners=3pt] (-0.35,-0.45) -- (3.25,-0.45) -- (3.75,0.3) -- (0.15,0.3) -- cycle;
  \node[dnote] at (3.25,-0.22) {$F$};}
% ================= (a) two handles =================
\node[dpanel,anchor=base west] at (-0.3,2.45) {(a)};
\node[dtitle,anchor=base west] at (0.25,2.45) {two handles};
\begin{scope}[shift={(0.05,0.35)}]
  \dsheet
  \dtube{0.45}{1.25}{1.25}{chord $u$}
  \dtube{2.05}{2.85}{1.25}{chord $v$}
\end{scope}
\node[font=\footnotesize] at (1.75,-0.55) {$H/\Ncl{\varphi}{\{\delta_u,\delta_v\}}$};
% ================= (b) one handle =================
\node[dpanel,anchor=base west] at (4.5,2.45) {(b)};
\node[dtitle,anchor=base west] at (5.05,2.45) {one merged handle};
\begin{scope}[shift={(4.85,0.35)}]
  \dsheet
  \dtube{0.45}{2.85}{1.85}{chord $uv$}
\end{scope}
\node[font=\footnotesize] at (6.55,-0.55) {$H/\Ncl{\varphi}{\delta_{uv}}$};
\node[font=\Large,text=diagteal] at (4.17,-0.55) {$=$};
\node[dnote,align=center] at (4.17,-1.25) {equal if the orders $|\delta_u|$ and $|\delta_v|$ are finite and coprime;\\
  cocycle identity \eqref{eq:cocycle}: \ $\delta_{uv}=v^{-1}\delta_u v\cdot\delta_v$};
% ================= (c) the coprime-order trick =================
\node[dpanel,anchor=base west] at (9.15,2.45) {(c)};
\node[dtitle,anchor=base west] at (9.7,2.45) {orders in the quotient};
\begin{scope}[shift={(12.6,0.55)}]
  \fill[diagblue!10] (-1.05,0) ellipse (1.35 and 0.95);
  \fill[diagamber!12] (1.05,0) ellipse (1.35 and 0.95);
  \begin{scope}
    \clip (-1.05,0) ellipse (1.35 and 0.95);
    \fill[diagteal!22] (1.05,0) ellipse (1.35 and 0.95);
  \end{scope}
  \draw[diagblue,thick] (-1.05,0) ellipse (1.35 and 0.95);
  \draw[diagamber,thick] (1.05,0) ellipse (1.35 and 0.95);
  \node[text=diagblue,font=\footnotesize,align=center] at (-1.45,0.12) {$x^{|\delta_u|}=1$};
  \node[text=diagamber,font=\footnotesize,align=center] at (1.45,0.12) {$x^{|\delta_v|}=1$};
  \node[ddot=diagteal] at (0,0) {};
  \node[text=diagteal,font=\footnotesize] at (0,-0.3) {$1$};
\end{scope}
\node[font=\footnotesize,align=center] at (12.6,-1.15) {in $Q=H/\Ncl{\varphi}{\delta_{uv}}$, the element\\
  $\bar v^{-1}\bar\delta_u\bar v=\bar\delta_v^{-1}$ lies in both sets,\\ so $\bar\delta_u=\bar\delta_v=1$};
% ================= (d) the same trick elsewhere =================
\node[dband=diagteal,minimum width=15.85cm,minimum height=1.1cm,anchor=north west] (band) at (-0.25,-2.05) {};
\node[dbandlabel=diagteal,anchor=north west] at (-0.1,-2.1) {other applications of the coprimality argument};
\node[font=\footnotesize,anchor=west] at (-0.1,-2.78) {%
  $J_{p,q}$: \ $a^2=b^{-2}$ (Prop.~\ref{prop:distinct-primes});\quad
  $K_n$: \ $a_i^{-2}=a_j^{2}$ (Cor.~\ref{cor:twist-sums});\quad
  $F\#F$: \ orders $3,5$; \ $3,4$; \ $5,6$ in $[1]_\varphi$ (Cor.~\ref{cor:selfsums})};
\end{tikzpicture}
\caption{Merging fixed chord representatives. Breaks in the drawing indicate
omitted portions of the handles in the exterior. Panels (a) and (b) show the
derived subgroups of the exterior groups for the two stabilizations. Under the
coprimality hypothesis of Lemma~\ref{thm:merge}, both are the same quotient of
$H$. Adjoining the same meridian with its induced action gives identical marked
quotients of $G(F)$, although the genera differ. In (b), the based loop
represents $(uv)^{-1}=v^{-1}u^{-1}$ as in Figure~\ref{fig:handle}. In (c), the
two solution sets meet only at $1$. By \eqref{eq:cocycle}, their intersection
contains $\bar v^{-1}\bar\delta_u\bar v=\bar\delta_v^{-1}$.}
\label{fig:merge}
\end{figure}
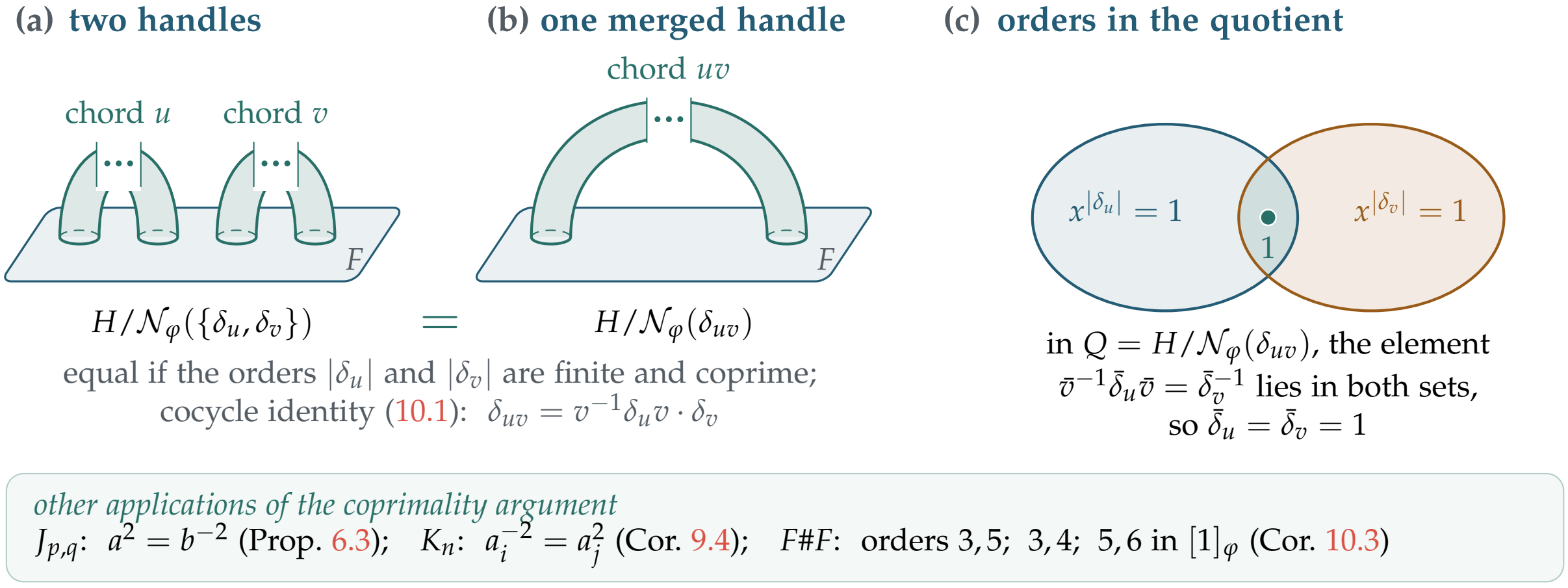

Figure~\ref{fig:merge} illustrates the two stabilizations and the role of
coprimality in the proof.

\begin{corollary}[Splitting and maximum formula]\label{cor:split}
Let $F=F_1\#F_2$, so that $H=H_1*H_2$ with $H_i=G(F_i)'$ and
$\varphi=\varphi_1*\varphi_2$. In part~\textup{(c)}, take $F=F_1\#\cdots\#F_n$
and $H=H_1*\cdots*H_n$.
\begin{enumerate}[label=\textup{(\alph*)},leftmargin=2.2em]
\item If $u_i\in H_i$ and $\delta_{u_1},\delta_{u_2}$ have finite coprime orders, then
\[
 H/\Ncl{\varphi}{\delta_{u_1u_2}}\cong H_1/\Ncl{\varphi_1}{\delta_{u_1}}*H_2/\Ncl{\varphi_2}{\delta_{u_2}},
\]
equivariantly for the induced actions. For several product chords, if each pair
satisfies the hypothesis, the quotient is $(H_1/N_1)*(H_2/N_2)$, where $N_i$ is
the $\varphi_i$-invariant normal closure of all the individual relators in
$H_i$.
\item For $i=1,2$, suppose that we can choose families of chords realizing
$\algst(F_i)$ such that all relators have finite order and the order of every
relator in the first family is coprime to that of every relator in the second.
Then $\algst(F_1\#F_2)=\max\{\algst(F_1),\algst(F_2)\}$. This applies in
particular if $H_1,H_2$ are finite of coprime orders.
\item If the groups $G(F_i)^{\prime}$ for $1\le i\le n$ are finite and their orders are pairwise coprime, then $\algst(F_1\#\cdots\#F_n)\le\lceil n/2\rceil$.
\end{enumerate}
\end{corollary}

\begin{proof}
(a) By Lemma~\ref{thm:merge}, each product relator has the same invariant normal closure as the corresponding pair of relators. Since $\varphi$ acts factorwise, the resulting subgroup is the ordinary normal closure in $H$ of $N_1\cup N_2$. The universal property of the free product gives the isomorphism, which intertwines the actions because both factor maps do.

(b) The meridian-preserving retractions onto the summands give the lower bound. Pair the two chosen families of chords, padding the shorter family with trivial chords. The order of the trivial relator is one, so the hypotheses of (a) hold for every pair. The resulting product chords kill both factors and hence all of $H$. This gives the opposite inequality. For finite $H_i$ of coprime orders, the stated hypothesis is automatic by Lagrange's theorem.

(c) For $H_i\ne1$, choose $u_i$ with $\Ncl{\varphi_i}{\delta_{u_i}}=H_i$ by
Theorem~\ref{thm:B}. For $H_i=1$, take $u_i=1$. In each consecutive pair, the
orders of the two \emph{individual} relators divide the orders of the
corresponding factors and are therefore coprime. Apply Lemma~\ref{thm:merge}
inside $H$ to each pair, using $u_1u_2,u_3u_4,\ldots$ and also $u_n$ if $n$ is
odd. This kills every factor with at most $\lceil n/2\rceil$ chords. We need not
repeat the construction with the merged relators. Indeed, if $u,v$ lie in
different factors and both relators are nontrivial, then
$v\delta_{uv}v^{-1}=\delta_u(v\delta_vv^{-1})$ is cyclically reduced of length
two, so $\delta_{uv}$ has infinite order.
\end{proof}

Theorem~\ref{thm:C} separates the factors by using the coprimality of the
monodromy orders. Corollary~\ref{cor:split} requires the relators to have
coprime orders, a condition that can hold even when the monodromy orders
coincide.

\begin{corollary}[Binary icosahedral self-sums]\label{cor:selfsums}
Let $F\in\{\tau^2T(3,5),\ \tau^3T(2,5),\ \tau^5T(2,3)\}$. Then
\[
 \algst(F\#F)=a(F\#F)=1,\quad 1\le\utop(F\#F)\le3,\quad d_A(F\#F)=0.
\]
For twist indices three and five, $\utop(F\#F)\le\ust(F\#F)\le2$ by
\cite[Corollary~6.6, single-summand case]{JKRS21} and subadditivity. By
\cite{Conway26}, we obtain $\utop(F\#F)=1$ in all three cases. For
$F=\tau^2T(3,5)$, we also have $\algcw(F\#F)=2$.
\end{corollary}

\begin{proof}
By \cite[Section~6]{Zeeman65} and \cite[Lemma~1.1]{Milnor75}, all three
commutator subgroups are isomorphic to the fundamental group of the same
Brieskorn manifold, up to permuting the parameters $2,3,5$. In the spherical
case, Milnor identifies this group with the derived subgroup of the binary
triangle group \cite[Remark~2.1 and Theorem~4.5]{Milnor75}. Here the binary
group is $I^*\cong\mathrm{SL}(2,5)$ and its abelianization has order
$|15+10+6-30|=1$ by \cite[Corollary~3.2]{Milnor75}. Thus $G(F)'\cong I^*$. By
\cite[Lemma~15.10 and Theorem~15.12]{Hil02}, $\varphi$ is conjugation by a
noncentral $g$. For the respective twist indices $p=2,3,5$, the power $t^p$ is
central \cite[Section~14.4]{Hil02}. Hence $\varphi$ has order exactly $p$, as
does the image of $g$ in $I^*/Z(I^*)\cong A_5$. We use two elementary facts
about $\mathrm{SL}(2,5)$.

(1) A noncentral $x\in\mathrm{SL}(2,5)$ satisfies
$x^2-(\operatorname{tr}x)\,x+1=0$ by the Cayley--Hamilton theorem. Hence
$x^2=-1$ if $\operatorname{tr}x=0$. We have $x^3=1$ if $\operatorname{tr}x=-1$,
since $x^3-1=(x-1)(x^2+x+1)$. Applying the same identity to $-x$ gives $x^3=-1$
if $\operatorname{tr}x=1$. If $\operatorname{tr}x=2$, then $(x-1)^2=0$, so
$x^5=1$ because $x^5=(1+(x-1))^5=1$ in characteristic five. Finally, $x^5=-1$ if
$\operatorname{tr}x=-2$. Thus $x$ has order $4$, $3$, $6$, $5$, or $10$
according as $\operatorname{tr}x=0,-1,1,2$ or $-2$.

(2) The orders of the elements of
$[1]_\varphi=\{u^{-1}gug^{-1}:u\in\mathrm{SL}(2,5)\}$ depend only on the order
of the image of $g$ in $A_5$. Indeed, $g$ and $-g$ define the same $\varphi$,
and by~(1) two elements whose images in $A_5$ have the same order have traces
that agree up to sign. Two noncentral elements of $\mathrm{SL}(2,5)$ with the
same trace have the same characteristic polynomial. Since they are nonscalar,
their minimal polynomials have degree two and coincide with their characteristic
polynomials. Thus the two elements have the same rational canonical form and are
conjugate by some $c\in\mathrm{GL}(2,5)$. Conjugation by $c$ preserves
$\mathrm{SL}(2,5)$ and carries the set $[1]_\varphi$ defined by $g$ onto the one
defined by $cgc^{-1}$.

Table~\ref{tab:sl25-witnesses} gives two elements $\delta_u=u^{-1}gug^{-1}$ of
$[1]_\varphi$ for each representative $g$. We read off their orders from their
traces using~(1). The first pair has orders $3$ and $5$, the second $3$ and $4$,
and the third $5$ and $6$. We obtain the entries by multiplying $2\times2$
matrices modulo $5$. For example, the first row gives
\[
 \begin{pmatrix}0&1\\-1&0\end{pmatrix}^{-1}
 \begin{pmatrix}2&0\\1&-2\end{pmatrix}
 \begin{pmatrix}0&1\\-1&0\end{pmatrix}
 \begin{pmatrix}2&0\\1&-2\end{pmatrix}^{-1}
 =\begin{pmatrix}0&-2\\-2&-1\end{pmatrix}.
\]
The resulting matrix is noncentral and has trace $-1$, so it has order three
by~(1). Since all six matrices $\delta_u$ are nonscalar, we can apply~(1) to the
remaining rows as well. The orders in each pair are coprime.

Every noncentral element of $I^*$ normally generates $I^*$. Its normal closure
maps onto the simple group $A_5$, leaving a quotient generated by the image of
the center. This quotient is abelian and perfect, hence trivial. By~(2), we can
choose coordinates independently on the two free factors so that the same $g$
gives both actions. Use the first chord of the corresponding pair in
Table~\ref{tab:sl25-witnesses} as $u$ in the first factor and the second as $v$
in the other. Corollary~\ref{cor:split}(a) shows that $uv$ kills the whole
commutator subgroup. The group is noncyclic, so $1\le a\le\algst\le1$. As both
factors are perfect, $A(F\#F)=0$ and $d_A(F\#F)=0$. Proposition~\ref{thm:A}
gives $1\le\utop(F\#F)\le3$. The genus-one case of \cite[Theorem~1.1]{Conway26}
gives $\utop(F\#F)=1$. The smooth stabilization number remains undetermined.

For $F=\tau^2T(3,5)$, we have $P_2(F\#F)\cong I^**I^*$ by
Lemma~\ref{lem:branched}(b,c). By Theorem~\ref{thm:weight}, if a single
commutativity relation sufficed, some square would normally generate this group.
Its image would normally generate $A_5*A_5$ under the quotient by the centers of
the two factors. Here ordinary normal generation suffices, so no choice of
action on the target is needed. Cyclically reduce the root by conjugation. If it
is trivial or lies in one factor, the other factor survives by projection.
Otherwise, the Freiheitssatz for proper powers of cyclically reduced mixed words
\cite[p.~78, immediately before Question~ORP2]{FineRosenberger01} shows that
both factors embed in the quotient by the square of this word. Indeed, $A_5$
embeds by icosahedral rotations in
$\mathrm{SO}(3)\cong\mathrm{PSU}(2)\subset\mathrm{PSL}_2(\mathbb C)$. This
contradiction gives $\algcw(F\#F)\ge2$. Theorem~\ref{thm:B} and subadditivity
\cite[Proposition~5.3]{JKRS21} give equality.
\end{proof}

\begin{table}[htbp]
\centering
\small
\renewcommand{\arraystretch}{1.55}
\resizebox{0.8\linewidth}{!}{%
\begin{tabular}{@{}lccccc@{}}
\toprule
$2$-knot & $g$ & $u$ & $u^{-1}gu$ & $\delta_u=u^{-1}gug^{-1}$ & $\operatorname{tr}\delta_u$, order\\
\midrule
$\tau^2T(3,5)$ & $\left(\begin{smallmatrix}2&0\\1&-2\end{smallmatrix}\right)$
 & $\left(\begin{smallmatrix}0&1\\-1&0\end{smallmatrix}\right)$ & $\left(\begin{smallmatrix}-2&-1\\0&2\end{smallmatrix}\right)$ & $\left(\begin{smallmatrix}0&-2\\-2&-1\end{smallmatrix}\right)$ & $-1$, \ $3$\\
 & & $\left(\begin{smallmatrix}1&0\\1&1\end{smallmatrix}\right)$ & $\left(\begin{smallmatrix}2&0\\2&-2\end{smallmatrix}\right)$ & $\left(\begin{smallmatrix}1&0\\-2&1\end{smallmatrix}\right)$ & $2$, \ $5$\\
$\tau^3T(2,5)$ & $\left(\begin{smallmatrix}0&2\\2&1\end{smallmatrix}\right)$
 & $\left(\begin{smallmatrix}0&1\\-1&0\end{smallmatrix}\right)$ & $\left(\begin{smallmatrix}1&-2\\-2&0\end{smallmatrix}\right)$ & $\left(\begin{smallmatrix}0&-2\\-2&-1\end{smallmatrix}\right)$ & $-1$, \ $3$\\
 & & $\left(\begin{smallmatrix}0&1\\-1&1\end{smallmatrix}\right)$ & $\left(\begin{smallmatrix}-1&-1\\-2&2\end{smallmatrix}\right)$ & $\left(\begin{smallmatrix}1&2\\-1&-1\end{smallmatrix}\right)$ & $0$, \ $4$\\
$\tau^5T(2,3)$ & $\left(\begin{smallmatrix}0&1\\-1&2\end{smallmatrix}\right)$
 & $\left(\begin{smallmatrix}0&2\\2&0\end{smallmatrix}\right)$ & $\left(\begin{smallmatrix}2&-1\\1&0\end{smallmatrix}\right)$ & $\left(\begin{smallmatrix}-2&-2\\2&-1\end{smallmatrix}\right)$ & $2$, \ $5$\\
 & & $\left(\begin{smallmatrix}0&1\\-1&0\end{smallmatrix}\right)$ & $\left(\begin{smallmatrix}2&1\\-1&0\end{smallmatrix}\right)$ & $\left(\begin{smallmatrix}0&-2\\-2&1\end{smallmatrix}\right)$ & $1$, \ $6$\\
\bottomrule
\end{tabular}}
\caption{Witnesses for Corollary~\ref{cor:selfsums}. Matrices are over $\mathbb
F_5$, with entries written in $\{-2,\dots,2\}$. The three representatives $g$
have traces $0$, $1$, and $2$, so their orders are $4$, $6$, and $5$,
respectively. Their images have orders $2$, $3$, and $5$ in $A_5$. Part~(1) of
the proof gives the orders of the elements $\delta_u\in[1]_\varphi$ in terms of
their traces.}
\label{tab:sl25-witnesses}
\end{table}

\begin{example}\label{ex:T34T25}
Let $F=\tau^2T(3,4)\#\tau^2T(2,5)$. For the first summand,
\cite[Section~6]{Zeeman65} and \cite[Lemma~1.1, Remark~2.1 and
Theorem~4.5]{Milnor75} identify the commutator subgroup with the derived
subgroup of the binary octahedral group of order $48$. This derived subgroup has
index $|12+8+6-24|=2$ by \cite[Corollary~3.2]{Milnor75} and projects onto
$S_4'=A_4$. It is therefore the full inverse image of $A_4$, namely the binary
tetrahedral group $T_1^*$. Hence $G(F)'=T_1^**C_5$ by Example~\ref{ex:tau2}. The
orders $24,5$ are coprime, so Theorem~\ref{thm:B} and
Corollary~\ref{cor:split}(b) give $\algst(F)=1$. Proposition~\ref{thm:A} gives
$1\le\utop(F)\le3$, with $\utop(F)=1$ using \cite{Conway26}.

The binary group of type $(2,3,3)$ has an abelianization of order $|9+6+6-18|=3$
by the same formula. On both $C_3$ and $C_5$, $(t-1)(t+1)=0$ and $t-1$ is
invertible by Lemma~\ref{lem:typeK}. Thus $t$ acts by inversion on each. In
particular, both monodromies have order exactly two. It follows that
\[
 A(F)\cong\Lambda/(3,t+1)\oplus\Lambda/(5,t+1)
 \cong\Lambda/(15,t+1).
\]
In particular, $d_A(F)=1$, and the two summands have determinants three and five. Corollary~\ref{cor:two-cw} gives the algebraic lower bound $\algcw(F)\ge2$. Conversely, Theorem~\ref{thm:B} and subadditivity of $\algcw$ \cite[Proposition~5.3]{JKRS21} give $\algcw(F)\le2$. Thus $d_A(F)=a(F)=\algst(F)=1<2=\algcw(F)$, and $\mu(F)=\beta(F)=4$ by Proposition~\ref{prop:sum-ranks}.
\end{example}

\begin{remark}\label{rem:merge}
\begin{enumerate}[label=\textup{(\alph*)},leftmargin=2.2em]
\item The coprime-order criterion fails for commutativity relations.
For $J_{p,q}$, $\delta_a=a^{-2}$ and $\delta_b=b^{-2}$ have
orders $p$ and $q$. The relators $\kappa_a=a^4$ and $\kappa_b=b^4$
also have these orders and together kill both factors. Yet
$\algcw(J_{p,q})=2$ by Proposition~\ref{prop:distinct-primes}.
Indeed, $\delta_{ab}=b^{-1}a^{-2}b^{-1}$ is conjugate to
$a^{-2}b^{-2}$. Since $\varphi^2=\mathrm{id}$, we have
$\kappa_{ab}=\delta_{ab}^{-2}$ and
$\varphi(\delta_{ab})=\delta_{ab}^{-1}$, so the ordinary normal
closure of $\kappa_{ab}$ is already invariant. Hence
\[
 H/\Ncl{\varphi}{\kappa_{ab}}\cong
 \langle a,b\mid a^p=b^q=(a^{-2}b^{-2})^2=1\rangle.
\]
When $(p,q)=(3,5)$, the generators $a^{-2},b^{-2}$ present the
orientation-preserving triangle group of type $(3,5,2)$, which is isomorphic to
$A_5$ by \cite[Remark~2.1 and Corollary~2.5]{Milnor75}.
\item In a family of chords realizing $\algst(F)\ge2$, no two relators can have finite coprime orders, since merging them would reduce the number of chords.
\item In fact, the two \emph{ordinary} normal closures in $H$ agree under the
hypotheses of Lemma~\ref{thm:merge}. Modulo the ordinary normal closure of
$\delta_{uv}$, the same coprime-order argument kills both $\delta_u$ and
$\delta_v$. The reverse inclusion follows from \eqref{eq:cocycle}. Applying
$H\twoheadrightarrow P_2(F)$ therefore gives equal ordinary normal closures
there as well.
\end{enumerate}
\end{remark}

We can determine the meridional ranks and bridge numbers of the connected sums
in this section exactly. When $t^2$ or $t^3$ is central,
Corollary~\ref{cor:rank-bound} gives the lower bound. For the connected sum of
two copies of the $5$-twist-spun trefoil, we use the following lemma.

\begin{lemma}[Two meridians and a prime period]\label{lem:two-meridians}
Let $F_1$ and $F_2$ be $2$-knots with noncyclic groups, and suppose that $t^p$ is central in $G(F_1\#F_2)$ for some prime $p$. Then $\mu(F_1\#F_2)\ge3$.
\end{lemma}

\begin{proof}
Write $H_i=G(F_i)'\ne1$. Since $t^p$ is central,
\[
 \Gamma=G(F_1\#F_2)/\langle t^p\rangle
 =(H_1\rtimes C_p)*_{C_p}(H_2\rtimes C_p),
 \qquad \Gamma_{\rm ab}=C_p .
\]
Indeed, $\langle t^p\rangle$ meets $H_1*H_2$ trivially, so
$\Gamma=(H_1*H_2)\rtimes C_p$. Abelianizing the original quotient gives
$\Z/p\Z$.

Suppose that two meridians generate the knot group. Their images $a,b$ then
generate $\Gamma$. Each has order $p$ and fixes an edge of the Bass--Serre tree,
being conjugate to a generator of the edge group \cite[Chapter~I, Section~4.1,
Theorem~7]{Serre80}. Their fixed subtrees are disjoint, since a common fixed
point would give a global fixed vertex in this action without inversions. Both
vertex groups are proper because $H_1,H_2\ne1$.

Join the subtrees by a shortest segment $[x,y]$, with $a$ fixing $x$ and $b$
fixing $y$. Remove the first open edge at $x$ and let $X$ be the component
containing $x$. Define $Y$ similarly at $y$. Then $X,Y$ are disjoint, and every
$z\in(x,y)$ lies outside both sets, even when the segment consists of a single
edge. Since $p$ is prime, each nonidentity power of $a$ generates $\langle
a\rangle$ and hence moves the first edge at $x$ by minimality. It sends
$Y\cup\{z\}$ into $X$. Similarly, each nonidentity power of $b$ sends
$X\cup\{z\}$ into $Y$. Reading syllables from right to left shows that every
nonempty reduced word moves $z$. This forces $\Gamma\cong C_p*C_p$, whose
abelianization $C_p\oplus C_p$ gives a contradiction.
\end{proof}

The conclusion can fail for composite periods. In Example~\ref{ex:E0}, the two
monodromies have orders two and three, so $t^6$ is central, yet $\mu(E_0)=2$.

\begin{proposition}[Meridional rank and bridge number of the sums]\label{prop:sum-ranks}
\begin{enumerate}[label=\textup{(\alph*)},leftmargin=2.2em]
\item $\mu(F\#F)=\beta(F\#F)=5$ for $F=\tau^2T(3,5)$.
\item $\mu(F\#F)=\beta(F\#F)=3$ for $F\in\{\tau^3T(2,5),\ \tau^5T(2,3)\}$.
\item $\mu(F)=\beta(F)=4$ for $F=\tau^2T(3,4)\#\tau^2T(2,5)$.
\end{enumerate}
In particular, $\mu$ and $\beta$ are $(-1)$-additive on these connected sums.
\end{proposition}

\begin{proof}
The standard closed braids for $T(3,4),T(3,5)$ give at most three bridges, and
those for $T(2,5),T(2,3)$ give at most two. By \cite[Propositions~4.1 and~4.2 of
arXiv v2]{JP25} and Lemma~\ref{lem:bridge}, $\mu\le\beta\le R$ with $R=5,3,4$ in
(a), (b), and (c), respectively.

In (a) and (c), $t^2$ is central and Corollary~\ref{cor:rank-bound}
gives $\mu\ge1+\operatorname{rk}G'$. The noncyclic groups $T_1^*$
and $I^*$ have presentations
$\langle x,y,z\mid x^2=y^3=z^r=xyz\rangle$ for $r=3$ and $5$,
respectively \cite[Lemma~3.1]{Milnor75}. Since $z=y^{-1}x$,
each has rank two. Grushko's theorem \cite{Grushko40} gives
\[
 \operatorname{rk}(I^**I^*)=4,\qquad
 \operatorname{rk}(T_1^**C_5)=3.
\]
Thus $\mu\ge5$ in (a) and $\mu\ge4$ in (c). In (b), the commutator subgroup of
each summand is $I^*$, and $t^p$ is central for $p=3$ or $5$.
Lemma~\ref{lem:two-meridians} gives $\mu\ge3$ in both cases.
Corollary~\ref{cor:rank-bound} alone gives only $\mu\ge2$ for $p=5$. This proves
$\mu=\beta=R$ in all three cases. Identifying one meridian from each generating
set as in \cite[Proposition~4.5 of arXiv v2]{JP25}, we obtain
\[
 R=\mu(F_1\#F_2)\le\mu(F_1)+\mu(F_2)-1
 \le\beta(F_1)+\beta(F_2)-1\le R .
\]
The last inequality uses the individual bridge bounds above.
Thus both invariants are $(-1)$-additive on these sums.
\end{proof}

\subsection{Geometric bounds for the examples}
For a classical $b$-bridge knot $k$, we use Satoh's estimate $\ust(\tau^n k)\le
b-1$ in the smooth formulation of \cite[conventions on p.~2, paragraph before
Theorem~4.7 and Remark~4.9 of arXiv v2]{JKRS21}. Satoh's original statement
\cite[Theorem~1(ii), p.~71]{Satoh04} is in the locally flat PL category.

\begin{lemma}[Crossing-change bound, from {\cite[Lemma~4.5 and Theorem~4.7]{JKRS21}}]\label{lem:crossing-distance}
If two classical knots $k,k'$ differ by $d$ crossing changes, then for every
integer $n$,
\[
 \ucw(\tau^n k)\le d+\ucw(\tau^n k').
\]
In particular, if $k'$ is a two-bridge knot, the right side is at most $d+1$.
\end{lemma}

Insert the full twist $\sigma^{-2\epsilon}$ next to a crossing $\sigma^\epsilon$
to change it to $\sigma^{-\epsilon}$, where $\epsilon=\pm1$. By
\cite[Lemma~4.5]{JKRS21}, the corresponding twist spins with the same index $n$
are related by a regular homotopy of length one. Concatenating the $d$
homotopies with a minimal unknotting homotopy of $\tau^n k'$ uses $d+\ucw(\tau^n
k')$ Whitney moves. Taking the unknot as the target recovers
\cite[Corollary~4.6]{JKRS21}. For a two-bridge target, the last term is at most
one by \cite[Theorem~4.7]{JKRS21} and the definition of the invariant for the
unknot.

In the three-strand braid group, put $a=\sigma_1$, $b=\sigma_2$, and
$\Delta=aba=bab$. Since $\Delta a=b\Delta$ and $\Delta b=a\Delta$,
$\Delta^2=(ab)^3$ is central. We have
\[
 aba^3ba=\Delta a^2ba=b^2ab\Delta=b\Delta^2,\qquad
 a^mba^3b\sim a^{m-2}(aba^3ba)=a^{m-2}b\Delta^2,
\]
where $\sim$ denotes conjugacy. The indicated conjugation moves
the first $a$ to the end. Thus
$a^mba^3b$ is conjugate to $(ab)^4$ for $m=3$ and to $(ab)^5$
for $m=5$, since $a^3b\sim a^2ba=(ab)^2$. The closures are
$T(3,4)$ and $T(3,5)$, respectively.
A single crossing change in the final $\sigma_1^3$ block, followed by cancellation, replaces this block by $\sigma_1$. For $m=3,5$, the resulting braid is
\[
 \sigma_1^m\sigma_2\sigma_1\sigma_2
 =\sigma_1^{m+1}\sigma_2\sigma_1
 \sim\sigma_1^{m+2}\sigma_2,
\]
where $\sim$ denotes conjugacy. Positive Markov destabilization of the last braid gives the two-strand braid $\sigma_1^{m+2}$, whose closure is $T(2,m+2)$. Thus a single crossing change takes $T(3,4)$ to $T(2,5)$ and $T(3,5)$ to $T(2,7)$. Lemma~\ref{lem:crossing-distance} gives $\ucw(\tau^nT(3,4))\le2$ and $\ucw(\tau^nT(3,5))\le2$ for every integer $n$.

\begin{corollary}[Geometric upper bounds]\label{cor:geom-bounds}
For $F=\tau^2T(3,5)$, we have $\ust(F\#F)\le3$ and $\ucw(F\#F)\le4$. For
$E=\tau^2T(3,4)\#\tau^2T(2,5)$, we have $\ust(E)\le3$ and $\ucw(E)\le3$.
\end{corollary}
\begin{proof}
The individual bridge bounds give $\ust\le2$ for both three-strand examples, and
the crossing changes above give $\ucw\le2$ for each. For $F=\tau^2T(3,5)$,
\cite[Lemma~6.5]{JKRS21} with $c=2$ and Corollary~\ref{cor:selfsums} give
$\ust(F\#F)\le2+\algst(F\#F)=3$. Subadditivity gives $\ucw(F\#F)\le2+2=4$. For
$E$, both smooth invariants of the second summand equal one by
\cite[Corollary~6.6, single-summand case]{JKRS21}. Thus subadditivity gives the
upper bound $2+1=3$ for each invariant.
\end{proof}

\section{Square weights and the Casson--Whitney gap}\label{sec:gap}

Joseph, Klug, Ruppik, and Schwartz asked whether some $2$-knot satisfies
$\ucw-\ust>1$~\cite[Section~7, Question~(4)]{JKRS21}. We give a sufficient
group-theoretic condition for an affirmative answer. For $n\ge1$ and odd primes
$q_1,\dots,q_n$, not necessarily distinct, write
\[
 P(q_1,\dots,q_n)=C_{q_1}*\cdots*C_{q_n}=\langle a_1\rangle*\cdots*\langle a_n\rangle,
\]
and let $\psi$ be the automorphism determined by $\psi(a_i)=a_i^{-1}$ for every
$i$. Thus $\psi^2=\mathrm{id}$. This automorphism inverts each factor separately
and preserves the order of the factors in a word.

Suppose that $q_i\mid D(F_i)$ for the $2$-knots $F_i$. By
Lemma~\ref{lem:branched}(d), $B_i=P_2(F_i)_{\rm ab}$ has order $D(F_i)$, and the
meridian acts by $-1$. A nonzero linear functional on $B_i/q_iB_i\ne0$ gives an
equivariant surjection onto $C_{q_i}$ with inversion. The free product of these
maps, preceded by abelianization on each factor, gives
$P_2(F_1\#\cdots\#F_n)\twoheadrightarrow P(q_1,\dots,q_n)$ by
Lemma~\ref{lem:branched}(b). This epimorphism preserves the form of the squared
twisted relators and sends a normal generating family to one of at most the same
size, even when the primes repeat. Thus Theorem~\ref{thm:weight} gives
\begin{equation}\label{eq:cw-lower}
 \algcw(F_1\#\cdots\#F_n)\ \ge\ \wt_{\delta^2}\bigl(P(q_1,\dots,q_n),\psi\bigr).
\end{equation}

If $e_\ell$ counts the occurrences of a prime $\ell$ among the $q_i$, then
\[
 \max_\ell e_\ell\le\wt_{\delta^2}(P(q_1,\dots,q_n),\psi)\le n.
\]
Indeed, the abelianization is $\bigoplus_i C_{q_i}$, whose minimum number of
generators is $\max_\ell e_\ell$. Indeed, its $\ell$-primary component has
dimension $e_\ell$ over $\mathbb F_\ell$, and the Chinese remainder theorem
allows us to combine generators of distinct primary components. The image of
$(x^{-1}\psi(x))^2$ in the abelianization is $-4[x]$. The images of any normal
generating family must generate the abelianization. This proves the lower bound.
For the upper bound, the chords $a_i$ give squared relators $a_i^{-4}$, which
kill the respective factors because $q_i$ is odd.

For a connected sum of $2$-twist spins of $2$-bridge knots with determinants
$q_i$, we have $G'=P(q_1,\dots,q_n)$ with this meridional action, and
Theorem~\ref{thm:weight} identifies $\algcw$ with
$\wt_{\delta^2}(P(q_1,\dots,q_n),\psi)$. Since $T(2,q_i)$ realizes each $q_i$,
the following conjecture is equivalent to $\algcw=n$ for all such sums.

\begin{conjecture}[Square-weight conjecture]\label{conj:square}
For all odd primes $q_1,\dots,q_n$,
$\ \wt_{\delta^2}\bigl(P(q_1,\dots,q_n),\psi\bigr)=n$.
\end{conjecture}

The conjecture holds for $n=1$. For $n=2$, it follows from Boyer's theorem that
$C_s*C_t$ cannot be normally generated by a single proper power $w^r$ when
$r,s,t>1$~\cite{Boyer88} (see also the alternative proof in \cite[Theorem~5.9,
p.~23 of arXiv v5]{Mannan13}). If the squared relator is trivial, it cannot
normally generate a nontrivial free product either. The authors of \cite[proof
of Theorem~1.5]{JKRS21} applied the two-factor obstruction to the
Casson--Whitney number using the Freiheitssatz of Fine, Howie, and
Rosenberger~\cite{FHR88}. Killing all but two factors gives an equivariant
epimorphism, so for every $n\ge2$ we obtain the unconditional bounds
\[
 \max\{2,\max_\ell e_\ell\}\le\wt_{\delta^2}(P(q_1,\dots,q_n),\psi)\le n.
\]
In particular, the conjecture holds when all the $q_i$ are equal. For
$P(3,5,3,5)$, the bounds are $2$ and $4$. Neither the two-factor obstruction nor
Howie's theorem establishes the proposed lower bound $n$ in general. The
conjecture is a restricted proper-power analogue of the normal-generation
problem discussed in Remark~\ref{rem:conjectures}.

The remaining cases relevant to Theorem~\ref{thm:gap} involve at least three
factors and more than one prime. For $P(3,5,7)$, the bounds are two and three.
For $P(3,5,\ldots,3,5)$ with $2k$ factors and $k\ge2$, they are $k$ and $2k$.

\begin{remark}[Coxeter formulation]\label{rem:coxeter-square}
Put $P=P(q_1,\ldots,q_n)$ and $W=P\rtimes_\psi\langle t\rangle$ with $t^2=1$.
Substituting $a_i=s_it$ gives the Coxeter presentation with
$t^2=s_i^2=(ts_i)^{q_i}=1$ and no finite exponent for $s_is_j$ when $i\ne j$.
Since $t^{a_i^{(q_i-1)/2}}=a_it=s_i$, all generating reflections are conjugate.
As $W=\langle t\rangle P$, each reflection is $r=x^{-1}tx$ for some $x\in P$.
Thus $rt=x^{-1}\psi(x)=\delta_x$ and $[r,t]=(rt)^2=\delta_x^2$.

For each pair of reflections, conjugate both reflections so that the second
becomes $t$. This preserves the normal closure of the commutators in $W$. The
ordinary normal closure $N$ of the resulting squares in $P$ is already normal in
$W$, since $t\delta_x^2t^{-1}=\delta_x^{-2}$. Hence $W/N=(P/N)\rtimes C_2$ is
$C_2$ exactly when $N=P$. Every allowed square arises this way, so the
restricted square weight is the least number of commutativity relations between
reflections needed to obtain $C_2$. Compare \cite{BBK21}.
\end{remark}

\begin{remark}[Short palindromes in $P(3,5,7)$]\label{rem:short-palindromes}
Two squared twisted relators cannot normally generate $P(3,5,7)$ if
\emph{either} root has reduced syllable length at most three. If the short root
lies in a single factor, kill that factor by projection. If the root is trivial,
we may kill any factor. The two remaining factors cannot be normally generated
by one square \cite{Boyer88}.

Otherwise, by Lemma~\ref{prop:odd-length} and factorwise inversion, the short
root has the form $bab$, where $a,b$ are nonidentity elements of distinct
factors of orders $p,q$, respectively. Conjugating by $b$ gives
$b^{-1}(bab)b=ab^2$. Both $a$ and $b^2$ generate their factors. Thus killing the
square of the short root gives
\[
 \langle A,B\mid A^p=B^q=(AB)^2=1\rangle * C_r,
 \qquad \{p,q,r\}=\{3,5,7\}.
\]
The first factor is the orientation-preserving triangle group of
type $(p,q,2)$ \cite[Section~2, especially Corollary~2.5]{Milnor75}.
It acts faithfully on the sphere for $\{p,q\}=\{3,5\}$ and on the
hyperbolic plane otherwise. Thus it embeds in
$\mathrm{PSL}_2(\mathbb C)$ via $\mathrm{PSU}(2)$ or
$\mathrm{PSL}_2(\mathbb R)$, as does $C_r$. Cyclically reduce the
image of the other root in this free product. If it lies in one
factor, the other survives by projection. If it is mixed, both
factors survive by the Freiheitssatz
\cite[p.~78, before Question~ORP2]{FineRosenberger01}.
\end{remark}

The conjecture for factors of prime order implies the corresponding statement
for all nontrivial finite cyclic factors of odd order. In fact, for odd $d_i>1$
and primes $q_i\mid d_i$, the factorwise quotient maps give an equivariant
epimorphism
\[
 C_{d_1}*\cdots*C_{d_n}\twoheadrightarrow P(q_1,\dots,q_n).
\]
The source has restricted square weight at most $n$, since $a_i^{-4}$ generates
$C_{d_i}$. The epimorphism therefore extends the conjectural equality for primes
to all odd $d_i>1$. The converse follows by specialization. For a $2$-twist spin
of a nontrivial two-bridge knot of determinant $d$, the commutator subgroup is
$C_d$ with inversion by Example~\ref{ex:tau2}, so $\algcw=1$. For a connected
sum of such twist spins, Theorem~\ref{thm:weight} identifies $\algcw$ with the
restricted square weight of the free product. Since $T(2,d)$ realizes every such
$d$, the conjecture is equivalent to additivity of $\algcw$ on these sums.

For a reduced word $u$, let $\operatorname{rev}(u)$ denote the same syllables in
reverse order. By uniqueness of normal form, $\psi(g)=g^{-1}$ holds precisely
for syllable palindromes, including the empty word. Every $\delta_x$ satisfies
this identity. Conversely, a nonempty reduced palindrome has odd length.
Otherwise, its two middle syllables would be equal, contrary to the assumption
that the word is reduced. Write it as $u b\operatorname{rev}(u)$ with middle
syllable $b$. For $v=u^{-1}$, we have $\psi(v)=\operatorname{rev}(u)$. Choose
$c$ in the factor containing $b$ so that $c^{-2}=b$. This is possible because
the factor has odd order. Then
\[
 u b\operatorname{rev}(u)=v^{-1}b\psi(v)=(cv)^{-1}\psi(cv).
\]
Thus $[1]_\psi$ consists of all reduced syllable palindromes, including the
empty word $1$.

For the stabilization number of the repeated sum below, see \cite[Section~6,
p.~23, crediting Kanenobu]{JKRS21} and \cite[Proposition~7,
p.~535]{KanenobuMarumoto97}. The new assertion is the implication from the
square-weight conjecture to the stated Casson--Whitney gap.

\begin{theorem}[Conditional answer to Question~(4) of~\cite{JKRS21}]\label{thm:gap}
Let $K_{3,5}=S(T(2,3)\#T(2,5))$ and $k\ge1$. Then
\[
 \begin{gathered}
 d_A(K_{3,5}^{\#k})=a(K_{3,5}^{\#k})=\algst(K_{3,5}^{\#k})=\utop(K_{3,5}^{\#k})=\ust(K_{3,5}^{\#k})=k,\\
 \max\{k,2\}\le\algcw(K_{3,5}^{\#k})\le\ucw(K_{3,5}^{\#k})\le2k.
 \end{gathered}
\]
If Conjecture~\ref{conj:square} holds for $P(3,5,\dots,3,5)$ with $2k$ factors, then
\[
 \algcw(K_{3,5}^{\#k})=\ucw(K_{3,5}^{\#k})=2k,
 \qquad \ucw(K_{3,5}^{\#k})-\ust(K_{3,5}^{\#k})=k.
\]
In particular, the case $k=2$ would answer Question~(4) of~\cite[Section~7]{JKRS21} affirmatively. Separately, the case $n=3$ of the conjecture would give $\algcw(S)=\ucw(S)=3>2=\ust(S)$ for every three-summand spun knot $S$ in the first assertion of Corollary~\ref{cor:spun}.
\end{theorem}

\begin{proof}
As in \cite[proof of Proposition~7, p.~535]{KanenobuMarumoto97} and the
calculation in Corollary~\ref{cor:spun}, the Alexander module is
$(\Lambda/(\Delta_3\Delta_5))^k$, where $\Delta_p=(t^p+1)/(t+1)$. The displayed
decomposition gives $k$ generators. Reduction modulo $(3,t+1)$ gives $\mathbb
F_3^k$ because $\Delta_3(-1)=3$. Hence $d_A=k$. The smooth upper bound follows
from $\ust(K_{3,5})=1$ as in \cite[Section~5.2, p.~23 of arXiv v2]{JKRS21} and
from subadditivity. By \eqref{eq:known} and Proposition~\ref{thm:A}, $k=d_A\le
a\le\algst\le\utop\le\ust\le k$.

By \cite[Corollary~5.6 and the following discussion]{JKRS21}, $\ucw(K_{3,5})=2$.
Hence $\ucw(K_{3,5}^{\#k})\le2k$. Spinning commutes with connected sum, so
\eqref{eq:cw-lower} applies with $k$ occurrences of each of $3$ and $5$.
Abelianization gives the lower bound $k$, and projection to two factors gives
the lower bound $2$. Thus $\algcw\ge\max\{k,2\}$, which already settles $k=1$.
For any $k\ge2$ for which the specified instance of Conjecture~\ref{conj:square}
holds, the lower bound rises to $2k$. Then $\algcw=\ucw=2k$ and $\ucw-\ust=k>1$.

For the last assertion, write $S=S(T(2,p)\#T(2,q)\#T(2,r))$ as in
Corollary~\ref{cor:spun}. Choose odd primes $\ell_1\mid p$, $\ell_2\mid q$, and
$\ell_3\mid r$, allowing repetitions. Applying the conjecture to these three
factors in \eqref{eq:cw-lower} would give $\algcw(S)\ge3$. The claim then
follows from $\ucw(S)\le3$ and $\ust(S)=2$ in Corollary~\ref{cor:spun}.
\end{proof}

\begin{corollary}\label{cor:rank-repeated}
For $k\ge1$, $\mu(K_{3,5}^{\#k})=\beta(K_{3,5}^{\#k})=2k+1$.
\end{corollary}
\begin{proof}
By Lemma~\ref{lem:branched}(b,c),
$P_2(K_{3,5}^{\#k})\cong\mathop{*}_{j=1}^k(C_3*C_5)$.
Its rank is $2k$ by Grushko's theorem \cite{Grushko40}.
Since $K_{3,5}\cong S(T(2,3))\#S(T(2,5))$, we can write
$K_{3,5}^{\#k}$ as a connected sum of $2k$ individual spins,
each of bridge number at most two
\cite[Proposition~4.2 of arXiv v2]{JP25}. Thus
\eqref{eq:branched-rank-bound} and Lemma~\ref{lem:bridge} give
\[
 2k+1\le\mu(K_{3,5}^{\#k})\le\beta(K_{3,5}^{\#k})
 \le 2(2k)-(2k-1)=2k+1 .
\]
This calculation allows repeated determinants.
\end{proof}

The two-sided bounds on the Casson--Whitney numbers hold for every $k$. The
proposed geometric gap would follow from Conjecture~\ref{conj:square}, but a
counterexample to the conjecture would not by itself rule out that gap.

\section{The Ma--Qiu index and open problems}\label{sec:open}

Theorem~\ref{thm:separation-main} shows that the Alexander module
and the Ma--Qiu index together do not determine the topological
stabilization number. We now show that the Nakanishi and Ma--Qiu
indices can differ even for a fibered classical knot and its spin.

\subsection{Quaternionic word maps and degree}

We adapt the quaternionic word maps of \cite[Sections~2--4]{Howie02}. We use
coplanar axes to realize simultaneous inversion and then compare the degrees of
maps from two-dimensional tori to the sphere. Write $\mathbb T=\mathbb
R/(2\pi\Z)$. Identify $\mathrm{SU}(2)$ with the unit quaternions and
$\mathrm{SO}(3)$ with their quotient by $\{\pm1\}$. Write $\mathbf i,\mathbf
j,\mathbf k$ for the standard imaginary units, $S^2$ for the sphere of unit
imaginary quaternions, and $E(u,s)=\cos s+u\sin s$ for $u\in S^2$.

\begin{lemma}\label{lem:mq-parity}
Suppose that $f\colon\mathbb T^2\to S^2$ is smooth and satisfies $f(-v)=\mathbf
i f(v)\mathbf i^{-1}$. Then
\[
 \deg f\equiv
 \#\{v\in\{0,\pi\}^2:f(v)=\mathbf i\}\pmod 2 .
\]
\end{lemma}
\begin{proof}
Put $s(v)=(\sin v_1,\sin v_2)$. Perturb $f$ by adding $As(v)$ and normalizing,
where $A\colon\mathbb R^2\to\mathbf i^\perp$ is a sufficiently small real linear
map. This preserves equivariance, the values at the four fixed points, and the
homotopy class. At a fixed point mapping to $\mathbf i$, the new derivative is
$Df+A\,Ds$. It is invertible for generic $A$ since $Ds$ is invertible there.

Away from the fixed points, varying $A$ gives all tangent directions at every
preimage of $\mathbf i$ because $s(v)\ne0$. The incidence set of such pairs
$(v,A)$ is therefore a smooth manifold. By Sard's theorem applied to its
projection onto the parameter space, $\mathbf i$ is a regular value there for
almost every $A$. Choose a perturbation for which it is regular everywhere. By
equivariance, nonfixed preimages occur in pairs. Counting modulo two proves the
formula.
\end{proof}

For $r=3,4$, let $P=P(p_1,\ldots,p_r)$ and $\psi$ be as in
Section~\ref{sec:gap}, with odd primes $p_i$. Write $W=P\rtimes_\psi\langle
\tau\rangle$, where $\tau$ has order two. Then $W'=P$, since each
$[\tau,a_i]=a_i^{-2}$ generates its cyclic factor. If $w\in P$ normally
generates $P$ in $W$, then $w,\psi(w)$ normally generate $P$ in $P$. Projecting
onto each cyclic factor shows that in any word representing $w$, the exponent
sums $e_i$ of the $a_i$ are nonzero modulo the corresponding primes $p_i$.

To construct the representations, suppose that the primes are distinct and fix a
word as above. Choose angles $0<\alpha_i<\pi$ with $\alpha_i/\pi$ a multiple of
$1/p_i$. For each index, choose an odd integer $b_i$ with $0<b_i<p_i$ and a sign
$\sigma_i$ such that
\[
 \gamma_i=b_i\pi/p_i,\qquad
 \sigma_i e_i\gamma_i\equiv\alpha_i\pmod\pi .
\]
This is possible because the two choices of sign give opposite nonzero residues
for $b_i$, and their least positive representatives have opposite parity. Set
$\phi_1=0$ and let $\phi_2,\ldots,\phi_r$ vary in $\mathbb T$. Put
\[
 u_i=\sigma_i(\mathbf i\cos\phi_i+\mathbf j\sin\phi_i),
 \qquad Z_i=E(u_i,\gamma_i).
\]
Sending $\tau,a_i$ to the respective classes of $\mathbf k,Z_i$ defines a
representation of $W$ in $\mathrm{SO}(3)$, since $Z_i^{p_i}=-1$ and $\mathbf k$
conjugates $Z_i$ to $Z_i^{-1}$.

Evaluating the chosen word for $w$ at the $Z_i$ gives a continuous lift
$Q(\phi)$ of its projective image. We keep the word fixed because $Z_i^{p_i}=-1$
in the unit quaternions. Wherever $Q\ne\pm1$, write
$f=\operatorname{Im}Q/|\operatorname{Im}Q|$. Negating all angles $\phi_i$
conjugates $Q$ by $\mathbf i$. At the vertices, where $\phi_i\in\{0,\pi\}$ for
all indices, the $Z_i$ commute. Hence, whenever the sine below is nonzero,
\begin{equation}\label{eq:mq-sign}
 f(\phi)=\eta\,\mathbf i\,\operatorname{sgn}
 \sin\Bigl(\alpha_1+\sum_{i=2}^{r}\epsilon_i\alpha_i\Bigr),
 \qquad \epsilon_i=\cos\phi_i .
\end{equation}
The sign $\eta$ is independent of the vertex. Indeed, replacing
$\sigma_i e_i\gamma_i$ by $\alpha_i$ changes the angle by an
integer multiple of $\pi$, and negating that integer preserves
its parity.

\subsection{Four summands and three torus knots}

\begin{proposition}\label{prop:mq-four}
If at least four summands in a connected sum of $2$-knots have determinant
greater than one, then the Ma--Qiu index of the sum is at least two.
\end{proposition}
\begin{proof}
Choose four such summands $F_i$ and an odd prime $p_i\mid D(F_i)$ for each. As
in the proof of \eqref{eq:cw-lower}, pass to the group of the double branched
cover, kill the other factors, and take cyclic quotients of the chosen four.
This gives an equivariant epimorphism onto $P(p_1,p_2,p_3,p_4)$. It extends to
an epimorphism onto $W$ by sending the meridian to $\tau$. If two primes
coincide, consider the quotient $C_p\oplus C_p$ of $P$ given by the
corresponding coordinates. The meridian acts by $-1$, so no single element and
its translates generate this quotient.

Now suppose that the primes are distinct and list them in increasing order. If a
single normal generator sufficed, its image $w$ would normally generate $P$ in
$W$. Each representation constructed above is nontrivial on $P$, so $Q$ avoids
$\pm1$ throughout $\mathbb T^3$. Choose
\[
 2/7\le\alpha_1/\pi\le2/5,\qquad
 1/7\le\alpha_i/\pi\le1/5\quad(2\le i\le4).
\]
For $p_1=3,5,7$, take the numerators $1,2,2$, respectively. For $i\ge2$ and
$p_i=5,7,11,13,17$, take $1,1,2,2,3$, respectively. In all other cases, the
prescribed interval has length greater than $1/p_i$. The sum of all angles is
strictly less than $\pi$, since equality would require every prime to be five.

In \eqref{eq:mq-sign}, the angle divided by $\pi$ is at most $2/5-3/7<0$ when
all three signs are negative. For any other choice of signs, the angle divided
by $\pi$ is at least $2/7+1/7-2/5>0$. All eight angles lie in $(-\pi,\pi)$, so
an odd number of vertices map to $\mathbf i$. Yet the restrictions to $\phi_4=0$
and $\phi_4=\pi$ are homotopic through the intermediate slices. By
Lemma~\ref{lem:mq-parity}, the two counts have the same parity, so their sum is
even, a contradiction.
\end{proof}

\begin{proposition}\label{prop:mq-three}
For pairwise coprime odd integers $m_1,m_2,m_3>1$, put
\[
 k=T(2,m_1)\#T(2,m_2)\#T(2,m_3).
\]
Then $d_A(k)=d_A(S(k))=1$ and $a(k)=a(S(k))=2$.
\end{proposition}
\begin{proof}
Artin spinning preserves the meridian-marked group \cite{Artin25}. The cyclicity
calculation in the proof of Corollary~\ref{cor:spun} uses only pairwise
coprimality. Each summand contributes a nonzero module, so $d_A(k)=1$. The
connected sum of the first two summands has Ma--Qiu index one by
\cite[Theorem~1.3]{KadokamiYang10}. The last summand also has Ma--Qiu index one
because two meridians generate its noncyclic group and identifying them makes
the group cyclic. Thus $a(k)\le2$ by \cite[Lemma~4.2]{KadokamiYang10}.

Put $l_i=(m_i-1)/2$. With $t$ as the common meridian, the group has the
presentation
\[
 G=\langle t,z_1,z_2,z_3\mid (t z_i^{l_i})^2=z_i^{m_i}
                  \ (1\le i\le3)\rangle .
\]
Indeed, the presentation of each factor in \cite[Lemma~4.1 and
pp.~969--970]{KadokamiYang10} gives $X^2Y^{m_i}=1$ and $t=XY^{l_i+1}$. Thus
$tY^{l_i}=X^{-1}$, so we can eliminate $X$ and put $z_i=Y$. Choose primes
$p_i\mid m_i$. The assignments $t\mapsto\tau$ and $z_i\mapsto a_i$ define an
epimorphism $G\to W$ for $r=3$, since $(\tau a_i^{l_i})^2=1=a_i^{m_i}$. In
particular, $G'$ maps onto $P$.

Suppose that $h\in G'$ normally generates $G'$ in $G$. Then its image $w$
normally generates $P$ in $W$. In the preceding construction, take
$\alpha_i=\lfloor p_i/3\rfloor\pi/p_i$. Each ratio $\alpha_i/\pi$ lies in
$[1/5,1/3]$, so the three angles satisfy the strict triangle inequalities. Their
sum is less than $\pi$ because the primes are distinct. The ratios of the
$\gamma_i$ to $\pi$ have distinct prime denominators in lowest terms. Before
fixing $\phi_1=0$, order the factors so that $\gamma_3$ is largest.

Of the four angles in \eqref{eq:mq-sign}, only $\alpha_1-\alpha_2-\alpha_3$ is
negative. Since $w$ normally generates $P$ in $W$ and each $a_i$ has nontrivial
image, $Q$ avoids $\pm1$. Thus the number of fixed points mapping to $\mathbf i$
is either one or three. By Lemma~\ref{lem:mq-parity}, $f$ has odd degree.

We now vary the image of the meridian. For $\gamma_3/2\le\theta\le\pi/2$, put
\[
 c_i=\cot\theta\,\tan(\gamma_i/2),\qquad
 n_i=c_i\mathbf k+\sqrt{1-c_i^2}\,u_i,\qquad
 t\longmapsto E(\mathbf k,\theta),\quad z_i\longmapsto E(n_i,\gamma_i).
\]
Here $0\le c_i\le1$. These assignments define representations of $G$ in the unit
quaternions. Indeed, $z_i^{m_i}$ maps to $-1$ because $b_i$ and $m_i/p_i$ are
odd. The image of $t z_i^{l_i}$ has real part
\[
 \cos\theta\cos(l_i\gamma_i)-c_i\sin\theta\sin(l_i\gamma_i)
 =\cos\theta\,\frac{\cos(m_i\gamma_i/2)}{\cos(\gamma_i/2)}=0 .
\]
The square of this image is therefore $-1$.

The projective image remains nonabelian throughout the deformation. Indeed,
$c_1<1$, so the images of $t$ and $z_1$ have distinct axes. Their lifts cannot
commute, and conjugation cannot take the lift of $z_1$ to its negative because
its real part $\cos\gamma_1$ is nonzero. Thus the image of $h$ never equals
$\pm1$. Otherwise the projective representation would kill $h$ and hence all of
$G'$.

Taking the normalized imaginary part of the image of $h$ now gives a homotopy of
maps $\mathbb T^2\to S^2$. At $\theta=\pi/2$, the generators map to $\mathbf
k,Z_i$, respectively. The corresponding projective representation is the
composite $G\to W\to\mathrm{SO}(3)$ constructed above. Since the torus is
connected, the quaternionic image of $h$ and $Q(\phi)$ differ by a constant
sign. Thus the map at this endpoint has odd degree. At $\theta=\gamma_3/2$, we
have $c_3=1$, so the map is independent of $\phi_3$. It therefore factors
through a circle and has degree zero. This contradicts the homotopy invariance
of degree.
\end{proof}

\begin{theorem}\label{thm:mq-examples}
Both $S$ and $S'$ in Corollary~\ref{cor:spun} have Ma--Qiu index two. For the
family in Corollary~\ref{cor:twist-sums}, we have
\[
 2\le a(K_n)\le\lceil n/3\rceil\quad(n\ge4),
 \qquad a(K_4)=a(K_5)=a(K_6)=2.
\]
Residual solvability of $G(F)'$ does not imply $a(F)=d_A(F)$.
\end{theorem}
\begin{proof}
Proposition~\ref{prop:mq-four} gives the lower bound for $S'$ and $K_n$. For
$S'$, the upper bound follows from $a(S')\le\algst(S')=2$ by \eqref{eq:known}
and Corollary~\ref{cor:spun}. For $K_n$, use the upper bound in
Corollary~\ref{cor:twist-sums}.

For $S$, apply Proposition~\ref{prop:mq-three} when the three parameters are
pairwise coprime. Otherwise, some prime $p$ divides two of them. Reduction of
the Alexander module modulo $(p,t+1)$ then gives dimension at least two by the
formula in the proof of Corollary~\ref{cor:spun}, so $2\le d_A(S)\le
a(S)\le\algst(S)=2$.

For example, $K_4$ has $d_A=1$ and $a=2$. Its commutator subgroup
$H$ is a free product of cyclic groups. Each factor embeds in
$H_{\rm ab}$, so $H'$ is free and $H$ is residually solvable as
in Remark~\ref{rem:omega}.
\end{proof}

In particular, the classical knot $k=T(2,3)\#T(2,5)\#T(2,7)$ and its spin
$S_{3,5,7}$ have $d_A=1<a=2$. The classical knot is fibered. The fibrations of
the torus knot exteriors glue along meridional annuli, and the pages combine by
boundary connected sum. The infinite cyclic cover is homotopy equivalent to a
fiber, so the commutator subgroup is free and hence residually solvable
\cite{Magnus35}. Thus $k$ gives an example of the kind sought in
\cite[Question~5.1]{KadokamiYang10} and answers
\cite[Question~5.7]{KadokamiYang10} in the negative. It also contradicts the
equality asserted in \cite[Corollary~1.2 of arXiv v2]{Kadokami23}. This proof is
independent of the general argument about pairs of groups discussed in
Remark~\ref{rem:omega}. For this knot, the Ma--Qiu index equals two, in
agreement with the lower bound proposed in \cite[Question~5.5]{KadokamiYang10}.

\subsection{Summary and remaining questions}

Table~\ref{tab:summary} gives exact values and inclusive bounds independent of
\cite{Conway26} and Conjecture~\ref{conj:square}. The Ma--Qiu indices in the
first two rows and the row for $K_4$ follow from Theorem~\ref{thm:mq-examples}.
Each row must satisfy both \eqref{eq:known} and Proposition~\ref{thm:A}. An
interval gives bounds without implying that every integer in it occurs. For
$k=1$, both Casson--Whitney numbers in the third row equal two. For self-sums of
odd twist spins, the two smooth upper bounds follow from \cite[Corollary~6.6,
single-summand case]{JKRS21} applied to each summand and from subadditivity.

\begin{table}[htbp]
\centering
\small
\renewcommand{\arraystretch}{1.15}
\resizebox{\linewidth}{!}{%
\begin{tabular}{@{}lcccccccc@{}}
\toprule
$2$-knot & $d_A$ & $a$ & $\algst$ & $\utop$ & $\ust$ & $\algcw$ & $\ucw$ & $\mu=\beta$\\
\midrule
$S_{p,q,r}$ (Cor.~\ref{cor:spun}, coprime) & $1$ & $2$ & $2$ & $2$ & $2$ & $2$--$3$ & $2$--$3$ & $4$\\
Two Miyazaki pairs, coprime & $1$ & $2$ & $2$ & $2$ & $2$ & $2$--$4$ & $2$--$4$ & $5$\\
$K_{3,5}^{\#k}$ (Thm.~\ref{thm:gap}) & $k$ & $k$ & $k$ & $k$ & $k$ & $\max\{k,2\}$--$2k$ & $\max\{k,2\}$--$2k$ & $2k+1$\\
$K_3$ (Cor.~\ref{cor:twist-sums}) & $1$ & $1$ & $2$ & $2$--$3$ & $2$--$3$ & $2$--$3$ & $2$--$3$ & $4$\\
$K_4$ (Cor.~\ref{cor:twist-sums}) & $1$ & $2$ & $2$ & $2$--$3$ & $2$--$3$ & $2$--$4$ & $2$--$4$ & $5$\\
$F\#F$, $F\in\{\tau^5T(2,3),\tau^3T(2,5)\}$ & $0$ & $1$ & $1$ & $1$--$2$ & $1$--$2$ & $1$--$2$ & $1$--$2$ & $3$\\
$\tau^2T(3,5)\#\tau^2T(3,5)$ & $0$ & $1$ & $1$ & $1$--$3$ & $1$--$3$ & $2$ & $2$--$4$ & $5$\\
$\tau^2T(3,4)\#\tau^2T(2,5)$ & $1$ & $1$ & $1$ & $1$--$3$ & $1$--$3$ & $2$ & $2$--$3$ & $4$\\
\bottomrule
\end{tabular}}
\caption{Exact values and bounds. The first two rows refer to
$S_{p,q,r}=S(T(2,p)\#T(2,q)\#T(2,r))$ and $S'$ in Corollary~\ref{cor:spun}.
The parameters are pairwise coprime within each of these two rows. In the first
row, $(p,q)$ is a Miyazaki pair and $r\ge3$ is odd. In the third row, $k\ge1$
and $\mu=\beta=2k+1$ by Corollary~\ref{cor:rank-repeated}. The symbols
$K_3,K_4$ refer to the families with pairwise coprime determinants in
Corollary~\ref{cor:twist-sums}. For the last three rows, see
Corollary~\ref{cor:selfsums}, Example~\ref{ex:T34T25},
Proposition~\ref{prop:sum-ranks}, and Corollary~\ref{cor:geom-bounds}.
With \cite{Conway26}, we have $\utop=\algst$ in every row.}
\label{tab:summary}
\end{table}

These results suggest the following problems.
\begin{enumerate}[label=\textup{(\arabic*)},leftmargin=2.2em]
\item Determine $\ust(E_0)$ and $\ucw(E_0)$. The first problem is a variant of
Kanenobu's question about his examples \cite{Kan96}, \cite[Question~6.1,
Remark~6.3 and Corollary~6.6]{JKRS21}. The second asks which alternative in
Corollary~\ref{cor:dichotomy} holds. Is the torus $T_w$ in Example~\ref{ex:E0}
smoothly unknotted? An affirmative answer would give $\ust(E_0)=1$. To prove
$\ust(E_0)=2$, one would have to show that every member of $\mathcal S_1(E_0)$
is smoothly knotted.
\item Is $\ust(F)\le\algst(F)+1$ for every $2$-knot $F$? This holds for
connected sums of $2$-knots with $\ust\le1$ by \cite[Lemma~6.5]{JKRS21}. In
general, it would follow if every smooth closed connected orientable surface in
$S^4$ with group $\Z$ became smoothly unknotted after a single trivial
stabilization. Compare Remark~\ref{rem:stable}(b).
\item By Proposition~\ref{prop:rank-finite}, $\mu(F)\in\{2,3\}$ if $G(F)'$ is
finite and nontrivial. Is $\beta(F)=\mu(F)$ for all such $F$? If a twist spin of
a two-bridge knot has a noncyclic group, then $2\le\mu\le\beta\le2$ by
\cite[Propositions~4.1 and~4.2 of arXiv v2]{JP25}. For $\tau^2T(3,4)$ and
$\tau^2T(3,5)$, see Remark~\ref{rem:torus-twist}.
\item Does the maximum formula of Corollary~\ref{thm:D} extend to smooth
stabilization? More precisely, if the two monodromy orders are finite and
coprime, does $\ust(F_1\#F_2)=\max\{\ust(F_1),\ust(F_2)\}$ hold? For twist spins
of nontrivial two-bridge knots with pairwise coprime twist indices at least two,
each summand has smooth stabilization number one. The monodromy of a partial sum
acts factorwise, so its order is the least common multiple of the individual
orders. It divides the product of the corresponding twist indices and is
therefore coprime to the next index. An affirmative answer would give smooth
stabilization number one for the entire sum by induction. Compare
\cite[Question~6.1, Remark~6.3 and Corollary~6.6]{JKRS21}.
\item Can either or both inequalities in Question~\ref{q:main} hold for a
$2$-knot with a noncyclic group?
\item Prove Conjecture~\ref{conj:square} for $P(3,5,3,5)$. By
Theorem~\ref{thm:gap}, this would give an explicit example $K_{3,5}^{\#2}$ with
$\ucw-\ust=2$. Proving the conjecture for $P(3,5,7)$ would give
$\algcw(S_{3,5,7})=\ucw(S_{3,5,7})=3$, whereas $\ust(S_{3,5,7})=2$.
\item How large can $a(F)-d_A(F)$ be when $G(F)'$ is residually
solvable? Theorem~\ref{thm:mq-examples} gives a difference of one.
Can this difference be arbitrarily large for spins of fibered
classical knots?
\item Determine $a(K_n)$ for $n\ge7$ in the family of
Corollary~\ref{cor:twist-sums}. By Theorem~\ref{thm:mq-examples}, $2\le
a(K_n)\le\lceil n/3\rceil$. For $n=7,8,9$, the only possibilities are two and
three.
\item Determine $\algst(K_5)$ for the knots in Corollary~\ref{cor:twist-sums}. The possibilities are $2$ and $3$. Short's conjecture (Remark~\ref{rem:conjectures}) predicts $3$.
\item Is $\algcw(F\#F)=1$ for $F=\tau^5T(2,3)$? The group of each summand has
commutator subgroup $I^*$, and $\ucw(F)=1$ by \cite[Corollary~6.6,
single-summand case]{JKRS21}. Thus $1\le\algcw(F\#F)\le\ucw(F\#F)\le2$. If the
algebraic Casson--Whitney number is one, then either the smooth Casson--Whitney
number is two or the sum is an algebraically composite knot with Casson--Whitney
number one, as in Corollary~\ref{cor:dichotomy}.
\item Is $\ust(K_3)=2$ throughout the family in Corollary~\ref{cor:twist-sums}?
For $J_p\#J_q\#J_r$ with distinct odd primes, $\ust(J_{p,q})=1$ would give
$2\le\ust(K_3)\le\ust(J_{p,q})+\ust(J_r)=2$ by Theorem~\ref{thm:SW} and
subadditivity. Whether the two-summand knot has stabilization number one remains
open (Section~\ref{sec:sums}).
\item Is $\algst\bigl((\tau^2T(3,5))^{\#3}\bigr)=2$? Gordon's conjecture
predicts this equality (Remark~\ref{rem:conjectures}).
\end{enumerate}

\section*{Statements and Declarations}

\paragraph{Funding.} No external funding supported this work.

\paragraph{Competing interests.} The author has no competing interests to declare.

\paragraph{Declaration on the use of AI.}

The section \emph{Methodology and use of AI tools} describes how
the author used generative AI in conducting the research and
preparing this article. The author takes full responsibility for
its mathematical claims and presentation.

\paragraph{Data availability.}
No datasets were generated or analyzed. The code used to explore examples is
available from the author on request.

\end{document}